\documentclass{amsart}
\usepackage{amsmath}
\usepackage{amssymb}
\usepackage{amsthm}
\usepackage{graphicx} 

\usepackage{graphicx} 
\usepackage{comment}
\usepackage{xcolor}
\usepackage{bbm}

\usepackage{enumitem}
\usepackage{hyperref}
\usepackage{cleveref}

\usepackage{aliascnt}

\DeclareMathOperator{\Gr}{Gr}
\DeclareMathOperator{\On}{On}
\DeclareMathOperator{\id}{Id}
\DeclareMathOperator{\inj}{inj}
\DeclareMathOperator{\diam}{diam}

\newcommand{\storecondname}[2]{%
  \expandafter\gdef\csname #1name\endcsname{#2}%
}

\makeatletter
\newcommand{\condlabel}[2]{%
  \label{#1}%
  \storecondname{#1}{#2}%
  \protected@write\@auxout{}{%
    \string\storecondname{#1}{#2}%
  }%
}
\makeatother

\numberwithin{equation}{section}

\newtheorem{theorem}{Theorem}[section]

\newtheorem*{acknowledgements}{Acknowledgments}
\newtheorem*{disclosure}{Disclosure}

\newaliascnt{lemma}{theorem}
\newtheorem{lemma}[lemma]{Lemma}
\aliascntresetthe{lemma}

\newaliascnt{sublemma}{theorem}
\newtheorem{sublemma}[sublemma]{Sublemma}
\aliascntresetthe{sublemma}

\newaliascnt{proposition}{theorem}
\newtheorem{proposition}[proposition]{Proposition}
\aliascntresetthe{proposition}

\newaliascnt{corollary}{theorem}

\aliascntresetthe{corollary}

\newaliascnt{definition}{theorem}
\newtheorem{definition}[definition]{Definition}
\aliascntresetthe{definition}

\newaliascnt{remark}{theorem}
\newtheorem{remark}[remark]{Remark}
\aliascntresetthe{remark}

\newaliascnt{Question}{theorem}
\newtheorem{Question}[Question]{Question}
\aliascntresetthe{Question}

\crefname{enumi}{condition}{conditions}

\crefname{lemma}{Lemma}{Lemmas}
\crefname{definition}{Definition}{Definitions}
\crefname{corollary}{Corollary}{Corollaries}
\crefname{theorem}{Theorem}{Theorems}

\makeatletter
\renewcommand{\condlabel}[2]{%
  \begingroup
  \phantomsection
  \def\@currentlabel{#2}%
  \label{#1}%
  \endgroup
}
\makeatother

\newcommand{\condref}[1]{\textup{(\ref{#1})}}

\usepackage[
backend=biber,
style=alphabetic,
]{biblatex}
\title[Exponential mixing implies exponential mixing of all orders]{Exponentially mixing SRB measures with exponential Pesin tails are exponentially mixing of all orders}

\author{Amadeus Maldonado and Thomas Aloysius O'Hare}

\begin{document}

\begin{abstract}
    We show that exponentially mixing SRB measures satisfying an exponential tails assumption on Pesin sets are exponentially mixing of all orders. We do not assume that the measure is hyperbolic, nor do we require any information on the mechanism behind exponential mixing.
    Our proof is geometric and uses quantified constructions in Pesin theory to first show exponential equidistribution of unstable manifolds, before passing to higher order equidistribution and finally higher order exponential mixing. 
\end{abstract}

\maketitle

\section{Introduction}
\label{sec: Introduction}

For measure preserving dynamical systems, the relationship between different qualitative and quantitative statistical properties has been extensively studied. On the purely qualitative side, some of the most commonly studied properties fit into the following hierarchy
\begin{equation*}
    \text{Bernoulli}\subset\text{K-property}\subset\text{Mixing of all orders}\subset\text{Mixing}\subset\text{Weak mixing}\subset\text{Ergodic}.
\end{equation*}
It had long been known that most of the above inclusions are strict \cite{Orn73,Rok67,Hal44,Rok48,Cha69}, even in the smooth category \cite{Kat80,Gur61,Mar78,Shk67,Kat67}, except for the inclusion
\begin{equation*}
    \text{Mixing of all orders}\subset\text{Mixing}.
\end{equation*}
The question of whether mixing automatically implied mixing of all orders was known as the \emph{Rokhlin multiple mixing problem} \cite{Rokhlin_Mixing49}, and remained open until it was very recently answered affirmatively by OpenAI \cite{OpenAI_Rokhlin}:
\begin{equation*}
    \text{Mixing}=\text{Mixing of all orders}.
\end{equation*}

The relationship between the various quantitative properties of a dynamical system is more delicate. From now on suppose that $f:M\to M$ is a $C^{1+\alpha_0}$ ($0<\alpha_0\le1$) diffeomorphism of a closed $d$-dimensional manifold $M$, preserving a probability measure $\mu$. The most important quantitative property of a mixing system $(f,\mu)$ is the quantitative rate of mixing.
\begin{definition}
    \label{def: Exponential Mixing}
    Let $f \colon M \to M$ be a $C^{1+\alpha_0}$ diffeomorphism preserving a measure $\mu$. We say that $(f,\mu)$ is \emph{exponentially mixing} if there exist $\beta>0$, $C>0$ such that for all $\varphi_0,\varphi_1 \in \text{Lip}(M)$ and for all $n >0$,
    \begin{equation}
    \label{eqn: Exponential Mixing}
        \left|\int \varphi_0 (\varphi_1\circ f^n)\ d\mu - \int \varphi_0\ d\mu \int \varphi_1\ d\mu \right|
        \leq C \|\varphi_0\|_{\mathrm{Lip}} \|\varphi_1\|_{\mathrm{Lip}} e^{-\beta n}.
    \end{equation}
\end{definition}
Intuitively, exponential mixing, or exponential decay of correlations as it is also called, allows us to treat the observables $\varphi_0$ and $\varphi_1\circ f^n$ as \emph{asymptotically independent} random variables exponentially fast. Indeed, \eqref{eqn: Exponential Mixing} precisely means that the covariance between $\varphi_0$ and $\varphi_1\circ f^n$ decays exponentially.
Thus, although our system is deterministic, it exhibits behavior reminiscent of a sequence of independent random variables.

Establishing exponential mixing has been a central problem in smooth ergodic theory for several decades. Beginning with the classical results of Sinai, Ruelle and Bowen for uniformly hyperbolic systems preserving a Gibbs measure \cite{Sin72,Rue76,Bow75}, exponential mixing has since been established in a variety of settings, including non-uniformly hyperbolic systems admitting Young towers with exponential tails \cite{You98}, contact Anosov flows \cite{Dol98,Liv04}, partially hyperbolic systems \cite{Dol00} and in various algebraic settings including toral automorphisms \cite{Lind82}, ergodic nilmanifold automorphisms \cite{GS14} and certain homogeneous systems \cite{Rat87,Moo87,KS94,KM96}. For surveys on exponential mixing and the decay of correlations in smooth dynamical systems, we refer the reader to \cite{Baladi01,Pollicott19, Kanigowski26} and the references therein.

Recently, there has been considerable interest in understanding the connection between exponential mixing and other statistical properties.
Kanigowski uses exponential mixing to show the Bernoulli property of certain homogeneous systems in \cite{KanigBern}.
A recent breakthrough in this direction due to Dolgopyat, Kanigowski, and Rodriguez Hertz \cite{ExpMix} showed that if a $C^{1+\alpha_0}$ diffeomorphism $f\colon M\to M$ is exponentially mixing with respect to a smooth probability measure, then the system $(f,\mu)$ is Bernoulli. This result was extended to the case where $\mu$ is an SRB measure (see definition \ref{def: SRB Measure}) by the first author \cite{ExpMixSRB}. Intuitively, SRB measures are the most geometrically relevant invariant measures when volume is not preserved. In particular, when volume is preserved and has positive Lyapunov exponents, it is an SRB measure.
Thus, for these important classes of measures, exponential mixing implies the strongest qualitative property.

We therefore turn our attention to the connection between exponential mixing and other quantitative properties. In particular, we are primarily interested in the connection with exponential mixing of all orders.

\begin{definition}
    \label{def: Exponential Mixing of All Orders}
    Let $f \colon M \to M$ be a $C^{1+\alpha_0}$ diffeomorphism preserving a measure $\mu$.
    We say that $(f,\mu)$ is \emph{exponentially mixing of order $k\geq2$} if there exist constants $C_k,\beta_k>0$ such that for every $\varphi_0,\cdots,\varphi_{k-1}\in \mathrm{Lip}(M)$ and every sequence of integers $n_1<\cdots<n_{k-1}$ we have
\begin{align}
    &\left|\int_M\varphi_0\cdot(\varphi_1\circ f^{n_1})    \cdots(\varphi_{k-1}\circ f^{n_{k-1}})\,d\mu-\prod_{i=0}^{k-1}\int_M\varphi_i\,d\mu\right|\notag\\
    &\qquad\leq C_k\left(\prod_{i=0}^{k-1}
    \|\varphi_i\|_{\mathrm{Lip}}\right)
    e^{-\beta_k\min\{n_1,\ n_2-n_1,\cdots, n_{k-1}-n_{k-2}\}}.
    \label{eqn: Exponential Mixing of order k}
\end{align}
\end{definition}
When $k=2$, we recover standard exponential mixing. We say that $(f,\mu)$ is \emph{exponentially mixing of all orders} if it is exponentially mixing of order $k$ for every $k\ge2$. In \cite[Question 1.5]{ExpMix}, the authors pose the natural quantitative variant of the Rokhlin problem:
\begin{Question}
\label{que: Exp Mixing of All Orders General}
    Suppose that $f:M\to M$ is a $C^{1+\alpha_0}$ diffeomorphism of a closed manifold $M$ preserving a probability measure $\mu$. Suppose that $(f,\mu)$ is exponentially mixing of order $k$. Does it follow that $(f,\mu)$ is exponentially mixing of order $k+1$? In particular, does exponential mixing imply exponential mixing of all orders?
\end{Question}
Note that as a consequence of \cite{ExpMix,ExpMixSRB}, exponential mixing implies mixing of all orders for volume and, more generally, SRB measures. Moreover, by the positive resolution of the Rokhlin problem \cite{OpenAI_Rokhlin}, it is also true for any probability measure. The problem therefore is to understand what can be deduced about the rates of higher order mixing.

Closely related is the relation between exponential mixing and the dynamical central limit theorem. We say that \emph{$(f,\mu)$ satisfies the central limit theorem} if for every real-valued $\varphi\in \mathrm{Lip}(M)$, there exists $\sigma_\varphi^2\geq0$ such that
\begin{equation}
    \label{eqn: CLT}
    \frac{1}{\sqrt{n}}\left(S_n\varphi-n\int_M\varphi\ d\mu\right)\xrightarrow{n\to\infty}_d\mathcal{N}(0,\sigma_\varphi^2),
\end{equation}
where $S_n\varphi$ denotes the ergodic sum of $\varphi$, $\mathcal{N}(0,\sigma_\varphi^2)$ denotes the normal distribution with variance $\sigma_\varphi^2$, and the convergence is in distribution with respect to $\mu$.

It is natural to ask about the relationships between exponential mixing and the central limit theorem. Bj\"orklund and Gorodnik \cite{BG20} proved that $(f,\mu)$ satisfies the central limit theorem if it is exponentially mixing of all orders. It is natural to ask whether this can be improved to some finite order of exponential mixing:

\begin{Question}
\label{que: Exp Mixing and CLT General}
    Suppose that $f:M\to M$ is a $C^{1+\alpha_0}$ diffeomorphism of a closed manifold $M$ preserving a probability measure $\mu$. Suppose that $(f,\mu)$ is exponentially mixing of order $k$. Does $(f,\mu)$ satisfy the central limit theorem?
\end{Question}
If the answer to Question \ref{que: Exp Mixing of All Orders General} were affirmative for every $k$, then so too would be the answer to Question \ref{que: Exp Mixing and CLT General}. However, it was recently shown by Bassols Cornudella and Castro \cite{Finite_Order_ExpMix} that the answer to both questions is negative for general measures: for any $k\geq 2$, they construct a smooth system $(M,f,\mu)$ such that $(f,\mu)$ is exponentially mixing of order $k$, but not of order $2k+2$, and the central limit theorem fails in a very strong sense. In fact, they are able to produce counterexamples where $f:\mathbb{T}^2\to\mathbb{T}^2$ is a linear Anosov diffeomorphism (and hence analytic), and $\mu$ is singular with respect to Lebesgue, or with $M$ closed surface and $(f,\mu)$ chosen so that $\mu$ is a physical measure for $f$. Even more recently, Castro extended it for unique equilibrium states in \cite{Cas26a} and answered Question \ref{que: Exp Mixing and CLT General} in \cite{Cas26b} affirmatively for SRB measures without establishing higher order exponential mixing.

We are therefore interested in finding conditions on $(f,\mu)$ so that the answer to Question \ref{que: Exp Mixing of All Orders General} is affirmative.
Given that these counterexamples hold for the nicest hyperbolic diffeomorphisms possible, we restrict our attention to determining sufficient conditions for the invariant measure $\mu$. In view of the results of \cite{ExpMix,ExpMixSRB}, we will restrict our attention to the case when $\mu$ is an SRB measure. In this case, we obtain a positive answer under an additional assumption.
\begin{theorem}
\label{thm: Main Theorem}
    Let $f\colon M\rightarrow M$ be a $C^{1+\alpha_0}$ diffeomorphism preserving an exponentially mixing SRB measure $\mu$ (in particular, volume if it is invariant).
    If $(f,\mu)$ satisfies the exponential tails hypothesis (see definition \ref{def:exp tail}), then $(f,\mu)$ is exponentially mixing of all orders.
\end{theorem}
To motivate the exponential tails hypothesis, we begin by reviewing the approaches of \cite{ExpMix,ExpMixSRB} and highlighting the difficulties in recovering rates of higher order mixing. Both proofs rely on treating the system $(f,\mu)$ as non-uniformly partially hyperbolic in order to pass from exponential mixing to equidistribution of ``most" unstable manifolds. Here the geometric properties of the measure are crucial. Unfortunately, the nonconstructive nature of the multiplicative ergodic theorem \cite{Ose68} means we lose too much of our quantitative information in the process. 
In particular, while Pesin theory allows us to construct sets of arbitrarily large measure on which we have uniform control over the hyperbolicity of the system, it provides no quantitative relationship between the measure of these sets and the quality of the hyperbolicity estimates.
The exponential tails hypothesis provides precisely such a relationship, and allow us to obtain exponential equidistribution of ``most'' unstable manifolds. Indeed, the possibility of recovering quantitative bounds on higher-order mixing by imposing quantitative assumptions on the Multiplicative Ergodic Theorem was already suggested in the discussion following \cite[Question~1.5]{ExpMix}.
For related results on quantitative Pesin theory, see \cite{GS19}.

To put Theorem \ref{thm: Main Theorem} into perspective, we briefly discuss the existing approaches to establishing exponential mixing of all orders.
Most well established methods of proving exponential mixing (spectral gap, Young towers with exponential tails, coupling arguments and exponential equidistribution of unstable leaves) immediately extend to prove exponential mixing of all orders. Indeed, these methods often yield considerably more quantitative information about the system than is contained in the correlation estimate in \eqref{eqn: Exponential Mixing}.
In fact, we are not aware of any example of a diffeomorphism with an exponentially mixing SRB measure for which exponential mixing of all orders is not known. The main novelty of Theorem \ref{thm: Main Theorem} is that it is blind to the mechanism responsible for exponential mixing. In particular, our argument requires no knowledge of how exponential mixing was established, and we impose neither the hyperbolicity of the measure nor the existence of a dominated splitting.

\subsection{Outline of the Proof}
\label{sec: Outline}
We now outline the main steps of the proof of Theorem \ref{thm: Main Theorem}. 
By definition, an SRB measure $\mu$ has at least one positive Lyapunov exponent. This allows us to use Pesin theory in order to regard our diffeomorphism $f:M\to M$ as a non-uniformly partially hyperbolic dynamical system, as we may have zero exponents. Even in the case where $f$ is a uniformly partially hyperbolic system, we will see that it is often preferable to regard $f$ as non-uniformly partially hyperbolic; see Remark \ref{rmk: NuPh}. The exponential tails hypothesis, which essentially states that our Pesin constants are in some quantitative sense optimal, allows us to bound the measure of the complement of the Pesin set as a polynomial power of the hyperbolicity parameter. Simultaneously, our proof relies on dynamically defined geometric objects which are, loosely speaking, H\"older continuous when restricted to Pesin sets, with H\"older constant bounded polynomially by the hyperbolicity parameter.

Next, for every $n\in\mathbb{N}$, we construct an almost covering of our manifold $M$ by ``good boxes", in the sense that these boxes play well with our dynamics at time $n$. More precisely, we show that we can construct disjoint boxes which cover all but an exponentially small amount of $M$ (in terms of $n$) with respect to the measure $\mu$. The main property of these boxes is that we can define a fake center-stable foliation on them, which enjoys a strong quantitative absolute continuity property. Since the set not covered by the good boxes has exponentially small measure with respect to $\mu$ and $n$, it will suffice to show $(f,\mu)$ has strong quantitative mixing properties on each box.

The next step is to go from exponential mixing to exponential equidistribution of unstable leaves; that is, that ``most" unstable leaves evenly fill up the manifold under iterations of $f^n$, exponentially fast in terms of $n$ (Lemma \ref{lem: Exp Mixing Implies Exp Equidistribution}). Once again, by ``most" we mean a set of measure exponentially close to $1$ has the desired equidistribution property. From there, a standard argument due to Dolgopyat \cite{Dolgopyat_Limit_Laws} allows us to pass from exponential equidistribution of unstable leaves to higher order exponential equidistribution of unstable leaves for ``most" unstable manifolds (\cref{thm: Exp Equidistribution of All Orders}). Finally, since the SRB measure restricted to good boxes has a local product structure with respect to the unstable and fake center-stable foliations, we can pass from higher order exponential equidistribution to higher order exponential mixing, finishing the proof.

\begin{disclosure}
    This project began in May 2024 after discussions at a workshop at the University of Maryland. The main steps of the proof were established by April 2025 without the use of AI. In the late stages of this project AI (ChatGPT 6.3 Astra) was used to speed up the writing process, particularly in Section \ref{sec: Construction of fake center stable manifolds}.
    The authors believe it is useful to make the present version of this manuscript available at this stage. The authors are continuing to improve the exposition and presentation.
    The authors take full responsibility for the mathematical content of this manuscript.
\end{disclosure}

\begin{acknowledgements}
    The authors would like to thank Snir Ben Ovadia, the first author's PhD advisor Aaron Brown, Dmitry Dolgopyat, Adam Kanigowski and Federico Rodriguez Hertz for many helpful discussions. In particular, we would like to thank Adam Kanigowski for suggesting that we use the exponential tail hypothesis.

    This material is based upon work supported by the National Science Foundation under Grant No. DMS-2020013 and DMS-2400191.
    The first author was supported in part by grants from the NSF (DMS-2235451) and Simons Foundation (MPS-NITMB-00005320) to the NSF-Simons National Institute for Theory and Mathematics in Biology (NITMB).
    The second author was supported by the National Science Foundation under the NSF award No.\ DMS-2136217.
\end{acknowledgements}

\section{Notation}
\label{sec: Notation}

\begin{itemize}
    \item $d$ dimension of $M$;
    \item $\tau$ number parameterizing the Pesin sets $\mathcal{P}_{\tau}$;
    \item $\alpha_i$ H\"older exponent:
    \begin{itemize}
        \item $\alpha_0$ H\"older exponent of $Df$;
        \item $\alpha_1$ H\"older exponent of $E^u$ and $E^{cs}$;
        \item $\alpha_2$ H\"older exponent of $x\to L_{x,\delta}$ in Lemma \ref{Lem: LyapCharts};
        \item $\alpha_3$ H\"older exponent of $D\eta^u$, where $\eta^u$ parametrizes an unstable manifold in charts;
        \item $\alpha_4$ H\"older exponent in the Jacobian distortion estimate of Sublemma \ref{lem: Verify F3};
        \item $\alpha_5$ H\"older exponent of Lyapunov metric;
        \item $\alpha_6$ Intermediate H\"older exponent in Proposition \ref{prop: Non Uniform Lyapunov Metric regularity};
        \end{itemize}
    \item $C_{\alpha_1}(\tau)=C_{\alpha_1}\tau^{-2}$, $C_{\alpha_1}>0$, maximum of the H\"older constants for $x\mapsto E^i(x)$ on $\mathcal{P}_{\tau}$, $i=u,\ cs$;
    \item $C_{\alpha_2}(\tau)=C_{\alpha_2}\tau^{-c_1}$ H\"older constant of $x\mapsto L_{x,\delta}$, $C_{\alpha_2},c_1>0$;
    \item $\hat C_{\alpha_2}\tau^{-c_2}$ the H\"older constant of coordinate change map in Lemma \ref{lem: changecoordinates}, $\hat C_{\alpha_2},c_2>0$;
    \item $C_{\alpha_5}(\tau)=C_{\alpha_5}\tau^{-c_3}$ H\"older constant of Lyapunov metric, $C_{\alpha_5},c_3>0$;
    \item $\mu(\mathcal{P}_\tau^c)\leq \tau^{b_0}$, bound on the Pesin set tail in definition \ref{def:exp tail}, $b_0>0$; 
    \item $ \upsilon(\tau)=\tau^{b_1}$, $b_1>0$, radius on which $L_{x,\delta}$ vary H\"older continuously;
    
    \item $\tau(n)=e^{-\tau n},\ \tau>0$, Pesin hyperbolicity parameter used to construct boxes at time $n$;
    \item $r(n)=e^{-rn},\ r>0$, length of boxes along center stable direction at time $n$;
    \item $\xi(n)=e^{-\xi n},\ \xi>0$, length of boxes along unstable direction at time $n$;
    \item $\ell(n)=e^{-\ell n},\ \ell>0$, size of the neighborhood of the boundary of our boxes on which we have good control at time $n$;
    \item $\varepsilon(n)=e^{-\varepsilon n},\ \varepsilon>0$, permissible error parameter for the boxes at time $n$;
    \item $a(n) \ll b(n)$ means $\underset{n \rightarrow \infty}{\lim
    }\frac{a(n)}{b(n)} = 0$
    \item $\beta$ rate of exponential mixing for Lipschitz observables;
    \item $\beta_k$ rate of $k$-order exponential mixing for Lipschitz observables
    \item $\gamma_k$ rate of $k$-order exponential equidistribution for Lipschitz observables.
\end{itemize}

\section{Preliminaries}
\label{sec: Preliminaries}

\subsection{Measure theory}
\label{sec: Measure Theory}

For a probability space $(X,\mathcal{B},\mu)$ and a measurable set $A\in\mathcal{B}$ such that $\mu(A)>0$, we will denote by $\mu|_A$ the restriction measure $\mu|_A(E)=\mu(E\cap A)$, and by $\mu_A$ the normalized restriction measure
\begin{equation*}
    \mu_A(E)=\frac{\mu(E\cap A)}{\mu(A)}.
\end{equation*}
Recall that Markov's inequality says that for a non-negative measurable function $f\colon X\to[0,\infty)$ and any $a>0$,
\begin{equation*}
    \mu(\{x\in X\ |\ f(x)\geq a\})\leq \frac{1}{a}\int f\ d\mu.
\end{equation*}

The following is a consequence of Markov's inequality and is Lemma 2.5 of \cite{ExpMixSRB}
\begin{lemma}
\label{lem:partitiongood}
    Let $(X,\mathcal{B},\mu)$ be a probability space,
    $\varepsilon_A,\varepsilon_B >0$ and $A,B \in \mathcal{B}$ satisfying
    \begin{equation*}
        \mu(A) < \varepsilon_A \ \text{and} \ \mu(B) > 1- \varepsilon_B.
    \end{equation*}
    Let $\{B_i\}_{i \in I}$ be a measurable partition of $B$ and $\{\mu_{B_i}\}_{i \in I} \cup \{\mu_{B^c}\}$ be a disintegration of $\mu$ subordinate to the measurable partition $\{B_i\}_{i \in I} \cup \{B^c\}$.
    Given $\varepsilon>0$, let
    \begin{equation*}
        I'= \{ i \in I \ | \ \mu_{B_i}(A) < \varepsilon \}.
    \end{equation*}
    Then,
    \begin{equation*}
        1- \varepsilon_B - \frac{\varepsilon_A}{\varepsilon} \leq \mu \left(\bigcup_{i \in I'} B_i \right).
    \end{equation*}
\end{lemma}
\subsection{Pesin Theory}
For $x \in M$ and $v \in T_xM\setminus \{0\}$, the \emph{Lyapunov exponent at $x$ along $v$} is given by the formula
	\begin{equation}
	\label{def:Lyapexp}
	\chi(x,v) = \lim_{n \rightarrow \infty} \frac{1}{n}\log \|D_xf^nv\|,
	\end{equation}
	whenever it exists.
	By the Multiplicative Ergodic Theorem (see for instance \cite[Theorem 5.4.1]{BarPes}), if $\mu$ is an $f$-invariant ergodic probability measure on $M$, then there exist finitely many numbers $\lambda_1 > \cdots > \lambda_k$ such that, for $\mu$-almost every $x \in M$, the limit in \eqref{def:Lyapexp} exists for every $v \in T_xM \setminus \{0\}$ and $\{\lambda_1,\cdots,\lambda_k\}$ is the set of its possible values.
	We say that the system $(M,f,\mu)$ \emph{has positive Lyapunov exponents} if $\lambda_1 > 0$.

\label{sec: Pesin Theory}
    	\begin{definition}
	\label{def: Lyapunov regular}
		Let $\lambda,\delta>0$. A point $x \in M$ is \emph{$(\lambda,\delta)$-Lyapunov regular} if for $k \in \mathbb{Z}$, there exists a splitting
		\begin{equation*}
			T_{f^kx}M =E^u(f^kx) \oplus E^{cs}(f^kx)
		\end{equation*}
		and numbers $\mathfrak{R}_{\delta}(f^kx)$ satisfying for $n \in \mathbb{Z}$,
		\begin{enumerate}
			\item $\mathfrak{R}_{\delta}(f^{k+n}x) \leq e^{\delta |k|} \mathfrak{R}_{\delta}(f^nx)$;
			\item $Df^kE^i(x) = E^i(f^kx)$, for $i \in \{cs,u\}$;
			\item if $v \in E^{cs}(f^kx)$ and $n\geq0$, then
				\begin{equation*}
					\|Df^nv\| \leq e^{\delta n}\mathfrak{R}_{\delta}(f^{k+n}x) \|v\|;
				\end{equation*}
			\item if $v \in E^u(f^kx)$ and $n \geq 0$, then
				\begin{equation*}
					\|Df^{-n}v\| \leq \mathfrak{R}_{\delta}(f^{k-n}x) e^{(-\lambda+\delta) n}\|v\|;
				\end{equation*}
			\item $\angle(E^{cs}(f^kx),E^u(f^kx)) \geq \mathfrak{R}_{\delta}(f^kx)^{-1}$.
		\end{enumerate}
	\end{definition}
    We note that $E^u$ is the direct sum of \emph{all} Oseledets subspaces corresponding to positive Lyapunov exponents. 
	Let $\mu$ be an ergodic $f$ invariant Borel probability measure on $M$. The following theorem is stated as Theorem 2.2 in \cite{ExpMix}.
	\begin{theorem}
    \label{thm: Lyapunov Regularity}
		Suppose that the system $(M,f,\mu)$ has positive Lyapunov exponents and let $\lambda>0$ be the smallest positive Lyapunov exponent.
		For any $\delta>0$, the set of $(\lambda,\delta)$-Lyapunov regular points has full $\mu$ measure.
		Moreover, $\mathfrak{R}_{\delta}$ defined on that set can be chosen to be measurable.
	\end{theorem}	
    We denote the set of points which are $(\lambda,\delta)$-Lyapunov regular by $LyapReg(\delta)$.
    \begin{remark}
    \label{rmk: NuPh}
        Theorem \ref{thm: Lyapunov Regularity} allows us to consider our system $(f,\mu)$ as a \emph{non-uniformly partially hyperbolic diffeomorphism}. Indeed, in addition to having unstable and center-stable subbundles, we will construct \emph{fake} center-stable foliations in Section \ref{sec: Construction of fake center stable manifolds}. We note that even if $f:M\to M$ is uniformly partially hyperbolic and dynamically coherent (so there exists a foliation tangent to $E^{cs}$ everywhere), we still regard our system as non-uniformly partially hyperbolic and construct fake center-stable foliations. This is because our argument relies on absolute continuity of our fake center-stable foliations, a property which does not hold in general for genuine center stable foliations.
    \end{remark}
    Throughout the remainder of the paper, for each fixed $\delta>0$, we work on an invariant set of full $\mu$-measure consisting of points which are both $(\lambda,\delta)$- and $(\lambda,\alpha_0\delta/4)$-Lyapunov regular.
	Following \cite[equation 2.3]{ExpMix}, for $p \in LyapReg(\delta)$, let
	\begin{equation}
    \label{eqn: Pesin Regularity Formula}
		\mathfrak{r}_{\delta}(p) = \left( (\alpha_0\delta)^{-1} \frac{(\mathfrak{R}_{\alpha_0\frac{\delta}{4}}(p))^2}{\sqrt{1-e^{-\alpha_0\delta}}}2^{\frac{1+\alpha_0}{2}}C\right)^{\frac{-2}{\alpha_0}},
	\end{equation}
    where $C>0$ is a uniform constant depending only on $f:M\to M$.
	We may assume that $\mathfrak{r}_{\delta}$ is bounded above by $\frac{1}{C}$ (see Lemma A.2 in \cite{ExpMix} and the comment below it).
    The precise definition of \eqref{eqn: Pesin Regularity Formula} is not particularly important. The key property that $\mathfrak{r}_\delta$ satisfies is the following tempering condition:
	For $x \in LyapReg(\delta)$,
	\begin{equation}
	\label{eqn: SlowExp}
		e^{-\delta} \mathfrak{r}_{\delta}(x) \leq \mathfrak{r}_{\delta}(fx) \leq e^{\delta} \mathfrak{r}_{\delta}(x).
	\end{equation}
\begin{definition}
    We set $\mathcal{P}_\tau:=\{x\in LyapReg(\delta)\ |\ \mathfrak{r}_{\delta}(x)\geq\tau\}$. We call $\mathcal{P}_\tau$ a \emph{Pesin set}.
\end{definition}
We think of the $\mathcal{P}_\tau$ as the (non-invariant) sets on which we have some good hyperbolicity (determined by the parameter $\tau>0$). It is well known that $\mu(\mathcal{P}_\tau)\to1$ as $\tau\to0$. The key assumption in Theorem \ref{thm: Main Theorem} is that we have effective control over the measure of Pesin sets in terms of the parameter $\tau$, in the sense of the following definition:
\begin{definition}
        \label{def:exp tail}
        We have \emph{exponential tails} if for all sufficiently small $\delta>0$, there exists a measurable choice of the regularity function $\mathfrak{R}_{\alpha_0\frac{\delta}{4}}$ satisfying Definition \ref{def: Lyapunov regular} and $\gamma >0$, such that      
        \begin{equation}
        \label{eqn: exptaileq}
            \mu(\{x \in LyapReg(\delta) \ | \ \mathfrak{R}_{\alpha_0\frac{\delta}{4}}(x) \geq
            n\})
            = O(n^{-\gamma}).
        \end{equation}
    \end{definition}
    Notice that exponential tails hypothesis implies that for any $\tau>0$,
    \begin{equation*}
    	\mu(\{x \in LyapReg(\delta) \ | \ 
    	\mathfrak{r}_{\delta}(x) \leq e^{-\tau n} \})
    	\leq O(e^{-\frac{\tau\gamma\alpha_0}{4}n}).
    \end{equation*}
In the course of the proof of Theorem \ref{thm: Main Theorem}, we will fix a $\delta>0$ sufficiently small.
We then take $\tau(n):=e^{-\tau n}$, where $\tau>0$ will be carefully chosen relative to $\delta,\lambda,\beta>0$. We then can write
\begin{equation}
    \label{eqn: Quantitative Bound on Pesin Set Complement}
    \mu(\mathcal{P}_{\tau(n)}^c)\leq\tau(n)^{b_0},
\end{equation}
where $b_0>0$ depends on $\delta>0$.

Loosely speaking, dynamically defined functions are H\"older continuous when restricted to Pesin sets, with H\"older constant bounded polynomially by $\tau$. In particular, we have such continuity for the unstable and center-stable bundles:
\begin{lemma}
\label{lem: Bound on Holder norm of distributions}
There exists $0<\alpha_1<1$ and $C_{\alpha_1}>0$ such that for every $\tau>0$,
    \begin{equation}
    \|E^\sigma|_{P_\tau}\|_{\alpha_1}\leq C_{\alpha_1}\tau^{-2},\ \sigma=u, cs.
\end{equation}
\end{lemma}
See for instance \cite[Corollary 5.3]{BK87}

\subsubsection{Lyapunov Charts}
    Throughout the proof it will be useful to work in charts that are well adapted to the dynamics. For convenience, let $u=\dim(E^u)$ and $cs=\dim(E^{cs})$. We will often write $\mathbb{R}^d$ as $\mathbb{R}^u\times\mathbb{R}^{cs}$. With respect to this decomposition of $\mathbb{R}^d$, we denote a box of side lengths $t^u,t^{cs}>0$ centered at $a=(a^u,a^{cs})\in\mathbb{R}^u\times\mathbb{R}^{cs}$ by
    \begin{equation*}
        B_{t^u,t^{cs}}(a)=B^u_{t^u}(a^u)\times B^{cs}_{t^{cs}}(a^{cs})=\{b=(b^u,b^{cs})\in\mathbb{R}^u\times\mathbb{R}^{cs}\ \big|\ \|a^u-b^u\|_{\ell^\infty}<t^u,\ \|a^{cs}-b^{cs}\|_{\ell^\infty}<t^{cs}\}.
    \end{equation*} 
    Given $0<\ell^i<t^i$, $i=u,\ cs$, and letting $\ell=(\ell^u,\ell^{cs})$, we define the $\ell$-neighborhood of the boundary 
    \begin{equation*}
        \partial_\ell B_{t^u,t^{cs}}(a)=B_{t^u,t^{cs}}(a)\setminus B_{t^u-\ell^u,t^{cs}-\ell^{cs}}(a)
    \end{equation*}
    In general, for an arbitrary open subset $A\subset\mathbb{R}^d$ and $\ell>0$, we let $\partial_\ell A$ denote the interior boundary of size $\ell$ in the $\ell^\infty$-metric:
    \begin{equation*}
        \partial_\ell A=\{x\in A\ |\ d_{\ell^\infty}(x,\partial A)\le\ell\}.
    \end{equation*}

	The following statement is the same as Lemma 2.4 of \cite{ExpMix}, except for \condref{cond:L2} for which we need more quantitative control in terms of the hyperbolicity parameter $\tau>0$. We defer the proof of \condref{cond:L2} to the appendix.
	\begin{lemma}
		\label{Lem: LyapCharts}
		There exists $\delta_0>0$ such that for every $\delta<\delta_0$ there exists $0<\alpha_2\le1$ such that for every $x \in LyapReg(\delta)$,
		there exists a linear map $L_{x,\delta} \colon \mathbb{R}^d \to T_xM$ satisfying
		\begin{enumerate}
			\item[(L1)]\condlabel{cond:L1}{L1} $L_{x,\delta}$ is an isometry between the standard metric on $\mathbb{R}^d$ and $T_xM$ with the Lyapunov norm $\| \cdot \|_{\mathrm{Ly},x}$.
            Moreover, $L_{x,\delta}(\mathbb{R}^i) = E^i(x)$, for $i=u,cs$;
            \item[(L2)]\condlabel{cond:L2}{L2} There exists $b_1>0$ such that setting $\upsilon(\tau):=\tau^{b_1}$, the following holds:
            For $X \subset \mathcal{P}_{\tau}$ with $\text{diam}(X) < \upsilon(\tau)$, for $\tau>0$ small enough, the map $x \mapsto L_{x,\delta}$ can be chosen to be $(\alpha_2,C_{\alpha_2}(\tau))$-H\"older continuous on $X$ with $C_{\alpha_2}(\tau)=C_{\alpha_2}\tau^{-c_1}$, for $C_{\alpha_2},c_1>0$ uniform;
			\item[(L3)]\condlabel{cond:L3}{L3} $\max\{\|L_{x,\delta}\|,\|L^{-1}_{x,\delta}\|\} \leq \mathfrak{r}_{\delta}^{-1}(x)$.
		\end{enumerate}
		Define the Lyapunov chart at $x$ by
		\begin{equation*}
			h_x = h_{x,\delta} = \exp_x \circ L_{x,\delta}
		\end{equation*}
		and let
		\begin{equation*}
		 \tilde{f}_x = \tilde{f}_{x,\delta} = h^{-1}_{fx} \circ f \circ h_x.
		\end{equation*}
		Then,
		\begin{enumerate}
			\item\condlabel{cond: LyapCharts1}{1} $h_{x}(0) = x$;
			\item\condlabel{cond: LyapCharts2}{2} $\max\{\text{Lip}(h_{x}),\text{Lip}(h_x^{-1})\} \leq \mathfrak{r}_{\delta}^{-1}(x)$;
			\item\condlabel{cond: LyapCharts3}{3} $\mathcal{N}_{\mathfrak{r}_{\delta}(x)}(0) \subset domain(\tilde{f}_x)$ 
				and $\mathcal{N}_{\mathfrak{r}_{\delta}(x)}(0) \subset domain(\tilde{f}^{-1}_x)$;
			\item\condlabel{cond: LyapCharts4}{4} $e^{\lambda - \delta}|v| \leq |D_0 \tilde{f}_{x,\delta}v|$ for $v \in \mathbb{R}^u$ 
				and $|D_0\tilde{f}_{x,\delta}v| \leq e^{\delta} |v|$ for $v \in \mathbb{R}^{cs}$;
			\item\condlabel{cond: LyapCharts5}{5} $\text{H\"ol}_{\alpha_2}(D\tilde{f}_{x,\delta}) \leq \delta$,
				$\mathrm{Lip}(\tilde{f}_{x,\delta} - D_0\tilde{f}_{x,\delta}) \leq \delta$
				and $\mathrm{Lip}(\tilde{f}^{-1}_{x, \delta} - D_0 \tilde{f}^{-1}_{x,\delta}) \leq \delta$.
		\end{enumerate}
	\end{lemma}
Following \cite{ExpMix}, we extend each $\tilde f_{x,\delta}$ to be linear outside of the ball of radius $2\mathfrak{r}_\delta(x)$, with the same bounds (after possibly decreasing $\alpha_2$). We use the same notation for $\tilde{f}_{x,\delta}$ and its extension to $\mathbb{R}^n$.

Lyapunov charts allow us to view certain submanifolds as the graphs of smooth functions in dynamical coordinates. In particular, there are two types of submanifolds which will play an important role in the proof of Theorem \ref{thm: Main Theorem}.
\begin{definition}\label{def: Mostly horizontal}
    Let $z \in \mathcal{P}_{\tau}$, $C=h_z\left(B^u_\xi(c^u)\times B^{cs}_r(c^{cs})\right)\subset M$, with $B^u_\xi(c^u)\times B^{cs}_r(c^{cs})\subset B_\tau(0)$. Let $W\subset C$ be a submanifold and $\Tilde{W}:=h_z^{-1}(W)$. For $A>0$, we say that $W$ is an $A$-\emph{mostly horizontal submanifold} at $z$ if $\Tilde{W}$ is the graph of a $C^1$ function $\eta:B_\xi^u(c^u)\rightarrow B_r^{cs}(c^{cs})$ satisfying 
    \begin{equation*}
        \|D\eta\|_{C^0}\leq A.
    \end{equation*}
    Similarly, we say that $W$ is an $A$-\emph{mostly vertical submanifold} if $\Tilde{W}$ is the graph of a $C^{1}$ function $\eta:B_r^{cs}(c^{cs})\rightarrow B_\xi^{u}(c^{u})$ satisfying 
    \begin{equation*}
        \|D\eta\|_{C^0}\leq A.
    \end{equation*}
\end{definition}
As the notation suggests, unstable manifolds (which we define precisely next) will be mostly horizontal and our (fake) center-stable manifolds (which we construct in Section \ref{sec: Construction of fake center stable manifolds}) will be mostly vertical.

For $n>0$, denote by
\begin{equation*}
    \Tilde{f}_{x,\delta}^{(n)}:=\Tilde{f}_{f^{n-1}(x),\delta}\circ\cdots\circ\Tilde{f}_{x,\delta}\ \ \text{and}\ \ \Tilde{f}_{x,\delta}^{(-n)}=(\Tilde{f}_{f^{-n}(x),\delta})^{-1}\circ\cdots\circ(\Tilde{f}_{f^{-1}(x),\delta})^{-1}.
\end{equation*}
This allows us to construct the unstable foliation on Lyapunov charts.
\begin{definition}
    Given $x\in \text{LyapReg}(\delta)$, define
    \begin{equation*}
        \Tilde{W}^u(x)=\left\{y\in\mathbb{R}^d \ |\limsup_{n\to+\infty}\frac{1}{n}\log\left|\Tilde{f}_{x,\delta}^{(-n)}(y)\right|<0\right\}.
    \end{equation*}
\end{definition}
\begin{theorem}[Unstable Manifold Theorem]
    \label{thm: Unstable Manifold Theorem}
    There are constants $0<\alpha_3<1$, $C_{\alpha_3}>0$ such that, for $x\in LyapReg(\delta)$, $\Tilde{W}^u(x)$ is the graph of a $C^{1+\alpha_3}$ function $\eta^u=\eta^u_x:\mathbb{R}^u\to\mathbb{R}^{cs}$ such that
    \begin{enumerate}
        \item $\eta^u(0)=0$;
        \item $D_0\eta^u=0$;
        \item $\|D\eta^u\|_{C^{\alpha_3}}\leq C_{\alpha_3}$.
    \end{enumerate}
    Moreover, for $z_1,z_2\in\Tilde{W}^u(x)$ and $n>0$,
    \begin{equation*}
        \left|\Tilde{f}_{x,\delta}^{(-n)}(z_1)-\Tilde{f}_{x,\delta}^{(-n)}(z_2) \right|\leq e^{(-\lambda+\sqrt{\delta})n}|z_1-z_2|.
    \end{equation*}
\end{theorem}
Note here that our constants are uniform over $LyapReg(\delta)$ and do not depend on $\tau$.

Given $R>0$, we define
\begin{equation*}
    \Tilde{W}^u_R(x):=\Gr(\eta^u_x|_{B^u_R(0)})\ \ \text{and}\ \ W^u_R(x):=h_x\left(  \Tilde{W}^u_R(x)\right).
\end{equation*}
We define the \emph{unstable manifold at $x$} by
\begin{equation*}
    W^u(x):=W^u_{\mathfrak{r}_\delta(x)}(x).
\end{equation*}
Note that the size of the unstable manifold is uniform for all $x$ in a given Pesin set $\mathcal{P}_\tau$. For $x\in LyapReg(\delta), y\in W^u(x)$, and $n\geq 0$, we have
\begin{equation}
\label{eqn: Backwards Contraction}
    d(f^{-n}(x),f^{-n}(y))\leq \mathfrak{r}_\delta(x)^{-1}e^{(-\lambda+\sqrt{\delta})n}d(x,y).
\end{equation}
See \cite{ExpMix} for details.
\subsubsection{Change of Coordinates}

    \begin{lemma}
    \label{lem: changecoordinates}
    There exist uniform constants $\hat C_{\alpha_2},c_2>0$ such that for all $\tau>0$ sufficiently small, the following holds:
    For every $p,q \in \mathcal{P}_{\tau}$ with $d(p,q)<\upsilon(\tau)$, choose $h_p,h_q$ jointly according to \condref{cond:L2}. Then the coordinate change $h_q^{-1}\circ h_p$ is well defined on $B_{\tau}(0)$. Furthermore, for every $z \in B_{\tau}(0)$,
		\begin{equation}
			\label{eqn: changecoordinateseq}
			\|D_z(h_q^{-1} \circ h_p) - Id\| \leq \hat C_{\alpha_2}\tau^{-c_2}d(p,q)^{\alpha_2}
		\end{equation}	
\end{lemma}

\begin{proof}
    The map $h_q^{-1}\circ h_p$ is given by the following composition of maps:
    \begin{equation*}
        \mathbb{R}^d\xrightarrow{L_p}T_pM\xrightarrow{\exp_p}M\xrightarrow{\exp_q^{-1}}T_qM\xrightarrow{L_q^{-1}}\mathbb{R}^d.
    \end{equation*}
    Note that the middle composition 
    \begin{equation*}
        T_pM\xrightarrow{\exp_p}M\xrightarrow{\exp_q^{-1}}T_qM
    \end{equation*}
    is uniformly smooth over $p,q\in M$ sufficiently close (not depending on $\tau$).
    Differentiating we get
    \begin{equation}
    \label{eqn: Derivative of Coordinate Change}
        D_z(h_q^{-1}\circ h_p)=L_q^{-1}\circ\left(D_{\exp_q^{-1}\circ\exp_p\circ L_p(z)}\exp_q \right)^{-1}\circ D_{L_p(z)}\exp_p\circ L_p.
    \end{equation}
    We fix a smooth orthonormal frame (with respect to the Riemannian metric) in a uniformly normal neighborhood $U$ of $p$ so that
    \begin{align*}
        U\times\mathbb{R}^d&\to Gl_d(\mathbb{R})\\
        (x,v)&\mapsto D_v\exp_x,
    \end{align*}
    is a well-defined map, which we remark is uniformly smooth. Since $Gl_d(\mathbb{R})$ is a smooth Lie group, we have that the map
    \begin{align*}
        U\times\mathbb{R}^d\times  U\times\mathbb{R}^d&\to Gl_d(\mathbb{R})\\
        (x,v,y,u)&\mapsto(D_u\exp_y)^{-1}\circ D_v\exp_x
    \end{align*}
    is also smooth. Since the above map is equal to the identity when $x=y$ and $v=u$, there exists a uniform $C_{1}>0$ such that 
    \begin{equation}
    \label{eqn: Lie Group Bound on exp}
        \|(D_u\exp_y)^{-1}\circ D_v\exp_x-\id\|\leq C_1\left(d(x,y)+|v-u| \right),
    \end{equation}
    for all $x,y \in U$ and $u,v \in \overline{B_2(0)} \subset \mathbb{R}^d$.
    If we set $v=L_p(z)$, $u=\exp_q^{-1}\circ\exp_p\circ L_p(z)$, and set
    \begin{equation*}
        E(p,q,z):=\left(D_{\exp_q^{-1}\circ\exp_p\circ L_p(z)}\exp_q \right)^{-1}\circ D_{L_p(z)}\exp_p-\id,
    \end{equation*}
    then (\ref{eqn: Derivative of Coordinate Change}) can be rewritten as
    \begin{equation*}
        \label{eqn: Derivative of Coordinate Change2}
        L_q^{-1}\circ(\id+E(p,q,z))\circ L_p=L_q^{-1}\circ L_p+L_q^{-1}\circ E(p,q,z)\circ L_p.
    \end{equation*}
    Recall that $z \in B_{\tau}(0) \subset \mathbb{R}^d$.
    By \condref{cond:L3} of \cref{Lem: LyapCharts},
    \begin{equation*}
        |v| = |L_p(z)| \leq \tau^{-1}|z| \leq 1.
    \end{equation*}
    Moreover,
    since $M$ is a compact smooth Riemannian manifold, there exists $C_{exp} >0$ satisfying
    \begin{equation*}
        |(\exp_q^{-1} \circ \exp_p-\text{Id}) (w)| \leq C_{exp} d(p,q),
    \end{equation*}
    for all $|w| \leq 1$.
    This implies
    \begin{equation*}
        |u| = |\exp_q^{-1}\circ\exp_p(v)| \leq
        |(\exp_q^{-1}\circ\exp_p-\text{Id})(v)|+|v|
        \leq C_{exp}d(p,q)+1 \leq 2,
    \end{equation*}
    where we now impose that $\tau$ is sufficiently small so that $\upsilon(\tau)\leq\frac{1}{C_{exp}}$.
    Therefore, since $u,v \in \overline{B_2(0)}$, $E(p,q,z)$ satisfies
    $$\|E(p,q,z) \|\leq C_1\left(d(p,q)+|v-u| \right)$$ by (\ref{eqn: Lie Group Bound on exp}). We have
    \begin{equation*}
        \|L_q^{-1}\circ L_p-\id\|=\|L_q^{-1}\circ\left(L_p-L_q\right)\|\leq\|L_q^{-1}\|\cdot\|L_p-L_q\|.
    \end{equation*}
    If $p,q\in P_\tau$, then we use Lemma \ref{Lem: LyapCharts} \condref{cond:L2} and \condref{cond:L3} to get
    \begin{equation*}
        \|L_q^{-1}\|\cdot\|L_p-L_q\|\leq \tau^{-1}C_{\alpha_2}(\tau)d(p,q)^{\alpha_2}=C_{\alpha_2}\tau^{-(c_1+1)}d(p,q)^{\alpha_2}.
    \end{equation*}
    Also by \condref{cond:L3} of Lemma \ref{Lem: LyapCharts}, we have 
    \begin{equation*}
        |v|\leq\tau^{-1}|z| \leq 1.
    \end{equation*}
     Therefore,
    \begin{equation*}
        |v-u| = |(\exp_q^{-1}\circ\exp_p-\text{Id})(L_p(z))| \leq C_{exp}d(p,q),
    \end{equation*}
    which implies
    \begin{equation*}
        \|E(p,q,z)\| \leq C_1(1+C_{exp})d(p,q).
    \end{equation*}
    Putting together these estimates gives
    \begin{align}
        \label{eqn: Derivative of Coordinate Change3}
        \nonumber&\|D_z(h_q^{-1}\circ h_p)-\id\|\leq C_{\alpha_2}\tau^{-(c_1+1)}d(p,q)^{\alpha_2}+\|L_q^{-1}\|\cdot\|E(p,q,z)\|\cdot\|L_p\|\\
        \nonumber&\leq C_{\alpha_2}\tau^{-(c_1+1)}d(p,q)^{\alpha_2}+\tau^{-2}C_1(1+C_{exp})d(p,q)\\
        &\leq \hat C_{\alpha_2}(\tau)d(p,q)^{\alpha_2},
    \end{align}
    where $\hat C_{\alpha_2}(\tau)=\hat C_{\alpha_2}\tau^{-\max\{c_1+1,2\}}=\hat C_{\alpha_2}\tau^{-c_2}$, $c_2:=\max\{c_1+1,2\}$. 
\end{proof}
    Note that we can increase $b_1$ without changing $c_2$ since doing so only decreases the radius $\upsilon(\tau)$ on which our Lyapunov charts vary H\"older continuously. It will be convenient to therefore increase $b_1$ to ensure that $b_1>c_2/\alpha_2$.

    Using Lemma \ref{lem: changecoordinates}, we can show that for $p,q\in\mathcal{P}_\tau$ sufficiently close, a mostly horizontal submanifold at $p$ is also mostly horizontal in the Lyapunov chart at $q$ (and the same of course is true of mostly vertical submanifolds). Let $\pi^u$ and $\pi^{cs}$ denote the coordinate projections of $\mathbb{R}^d$ onto $\mathbb{R}^u$ and $\mathbb{R}^{cs}$ respectively.
\begin{proposition}
\label{prop: Change of Coordinates for Horizontal manifolds}
Let $\tau>0$ be sufficiently small and let $p,q\in\mathcal P_\tau$ satisfy $d(p,q)<\upsilon(\tau)$. Choose $h_p$ and $h_q$ as in \condref{cond:L2}. If $W$ is $A$-mostly horizontal in the chart $h_p$, with $A\leq 1$, then $h_q^{-1}(W)$ is $A'$-mostly horizontal (in particular it is a $C^1$ graph over $\pi^u(h_q^{-1}(W))$) with
\[
 A'\leq A+C\tau^{-c_2}d(p,q)^{\alpha_2},
\]
where $C>0$ is uniform. The analogous statement holds for mostly vertical submanifolds.
\end{proposition}
\begin{proof}
        Write $h_p^{-1}(W)=\operatorname{Gr}(\eta_p)$ over $B^u_\xi(c^u)$ and set
\[
 \varphi=h_q^{-1}\circ h_p,\qquad
 (g(t),k(t))=\varphi(t,\eta_p(t)).
\]
By definition \ref{def: Mostly horizontal}, the graph lies in $B_\tau(0)$. Since $d(p,q)<\tau^{b_1}$ and $b_1\alpha_2>c_2$, Lemma \ref{lem: changecoordinates} gives
\[
 \|D\varphi-\mathrm{Id}\|_{C^0(B_\tau(0))}
 \leq \hat C_{\alpha_2}\tau^{-c_2}d(p,q)^{\alpha_2}
 \leq\hat C_{\alpha_2}\tau^{b_1\alpha_2-c_2}=o(1).
\]
As $\|D\eta_p\|_{C^0}\leq A\leq 1$, the chain rule gives
\[
 \|D_tg-\mathrm{Id}\|\leq 2\hat C_{\alpha_2}\tau^{-c_2}d(p,q)^{\alpha_2},\qquad
 \|D_tk-D_t\eta_p\|\leq 2\hat C_{\alpha_2}\tau^{-c_2}d(p,q)^{\alpha_2}.
\]
Applying the mean value theorem to $g-\mathrm{Id}$ on the convex base yields
$|g(t)-g(t')|\geq(1-2\hat C_{\alpha_2}\tau^{-c_2}d(p,q)^{\alpha_2})|t-t'|$. Thus $g$ is injective with invertible derivative, so it is a $C^1$ diffeomorphism onto its image
\begin{equation*}
   g(B^u_\xi(c^u))= \pi^u(h_q^{-1}(W))
\end{equation*}
Consequently, $h_q^{-1}(W)$ is the graph of the $C^1$ function $\eta_q=k\circ g^{-1}$ over $g(B^u_\xi(c^u))$. If $\tau>0$ is sufficiently small so that $\hat C_{\alpha_2}\tau^{-c_2}d(p,q)^{\alpha_2}\leq 1/4$,
\[
 \|D_{g(t)}\eta_q\|
 \leq \|D_tk\|\,\|(D_tg)^{-1}\|
 \leq \frac{\|D_t\eta_p\|+2\hat C_{\alpha_2}\tau^{-c_2}d(p,q)^{\alpha_2}}{1-2\hat C_{\alpha_2}\tau^{-c_2}d(p,q)^{\alpha_2}}
 \leq \|D_t\eta_p\|+8\hat C_{\alpha_2}\tau^{-c_2}d(p,q)^{\alpha_2}.
\]
Taking the supremum over $t$ gives the claimed bound. Interchanging $u$ and $cs$ gives the vertical case.
\end{proof}

Together with the unstable manifold theorem \ref{thm: Unstable Manifold Theorem}, this allows us to fix a reference point $x\in\mathcal{P}_\tau$ and view the unstable manifolds of all $y\in\mathcal{P}_\tau$ sufficiently close to $x$ as mostly horizontal in the Lyapunov chart centered at $x$.

\begin{proposition}
\label{prop: Unstables Horizontal in nearby charts}
Let $\tau>0$ be sufficiently small and let $x,y\in\mathcal P_\tau$ satisfy $d(x,y)<\upsilon(\tau)$. Choose $h_x$ and $h_y$ as in \condref{cond:L2}. Then
\[
 h_x^{-1}(W^u(y))\cap B_{\tau/2,\tau/2}(0)
\]
is the graph of a $C^1$ function $\eta^u_{x,y}\colon B^u_{\tau/2}(0)\to B^{cs}_{\tau/2}(0)$. For $(a,b)=h_x^{-1}(y)$, we have $\eta^u_{x,y}(a)=b$ and
\[
 \|D_v\eta^u_{x,y}\|
 \leq C\bigl(|v-a|^{\alpha_3}+\tau^{-c_2}d(x,y)^{\alpha_2}\bigr),
 \qquad v\in B^u_{\tau/2}(0),
\]
where $C>0$ is uniform.
\end{proposition}
    \begin{proof}
Take $p=y$ and $q=x$ in the preceding proof, so $\varphi=h_x^{-1}\circ h_y$.
Since $b_1>c_2/\alpha_2\geq 2$, Lemma~\ref{Lem: LyapCharts}\condref{cond: LyapCharts2} bounds both
$|\varphi(0)|=|h_x^{-1}(y)-h_x^{-1}(x)|$ and $|\varphi^{-1}(0)|=|h_y^{-1}(x)-h_y^{-1}(y)|$ by $\tau^{-1}d(x,y)=o(\tau)$.
Applying the mean value theorem to $\varphi^{\pm1}-\mathrm{Id}$ and using Lemma \ref{lem: changecoordinates} in both directions, we obtain
\begin{align*}
 \sup_{w\in B_\tau(0)}|\varphi^{\pm1}(w)-w|
 &\leq \sup_{w\in B_\tau(0)}|\varphi^{\pm1}(0)|+|\varphi^{\pm1}(w)-w-\varphi^{\pm1}(0)|\\
 &\leq \tau^{-1}d(x,y)+\tau\hat C_{\alpha_2}\tau^{-c_2}d(x,y)^{\alpha_2}=o(\tau).
\end{align*}
By Theorem \ref{thm: Unstable Manifold Theorem}, $\eta_y^u(0)=0$ and
$\|D_t\eta_y^u\|\leq C_{\alpha_3}|t|^{\alpha_3}$.
Since $\mathfrak r_\delta(y)\geq\tau$, the graph of $\eta_y^u$ over
$\overline B^u_{3\tau/4}(0)$ parametrizes a piece of $W^u(y)$ in $h_y$.
By the preceding derivative estimate and the mean value theorem, the slope of $\eta^u_y$ is $O(\tau^{\alpha_3})$ and its height is $O(\tau^{1+\alpha_3})$,
so for $\tau$ sufficiently small it lies in $B_\tau(0)$ and has slope less than one.
We can therefore use the preceding proof with
$(g(t),k(t))=\varphi(t,\eta_y^u(t))$. The bound on $\varphi-\mathrm{Id}$ gives
\[
 \sup_{t\in\overline B^u_{3\tau/4}(0)}\bigl(|g(t)-t|+|k(t)|\bigr)=o(\tau).
\]
Thus, for $\tau$ sufficiently small and for $v\in B^u_{\tau/2}(0)$ the map $t\mapsto v+t-g(t)$ sends $\overline B^u_{3\tau/4}(0)$ into its interior and has Lipschitz constant at most  $\sup_{t\in\overline B^u_{3\tau/4}(0)}\|D_tg-\mathrm{Id}\|\leq2\hat C_{\alpha_2}\tau^{-c_2}d(x,y)^{\alpha_2}<1$. Its unique $t_0\in\overline B^u_{3\tau/4}(0) $ fixed point solves $g(t_0)=v$ and satisfies $|k(t_0)|<\tau/2$.
Consequently, for every $v\in B^u_{\tau/2}(0)$, we have some $t_0\in\overline B^u_{3\tau/4}(0)$ such that $\varphi(t_0,\eta^u_y(t_0))=(v,k(t_0))\in B_{\tau/2,\tau/2}(0)$. In other words, the graph of $k\circ g^{-1}$ over $B^u_{\tau/2}(0)$ is contained in $h_x^{-1}(W^u(y))\cap  B_{\tau/2,\tau/2}(0)$.
Conversely, if $w\in h_x^{-1}(W^u(y))\cap B_{\tau/2,\tau/2}(0)$, the unstable coordinate of $\varphi^{-1}(w)$ has norm at most $\tau/2+o(\tau)<3\tau/4$.
Thus the intersection is exactly the graph of
$\eta^u_{x,y}=k\circ g^{-1}$ over $B^u_{\tau/2}(0)$.

Since $(g(0),k(0))=h_x^{-1}(y)=(a,b)$, we have $\eta^u_{x,y}(a)=b$. For $t=g^{-1}(v)$ the lower bound on $g$ gives $|t|\leq 2|v-a|$. The pointwise estimate in the proof of Proposition \ref{prop: Change of Coordinates for Horizontal manifolds} now yields
\[
 \|D_v\eta^u_{x,y}\|
 \leq C_{\alpha_3}|t|^{\alpha_3}+8\hat C_{\alpha_2}\tau^{-c_2}d(x,y)^{\alpha_2}
 \leq C\bigl(|v-a|^{\alpha_3}+\tau^{-c_2}d(x,y)^{\alpha_2}\bigr).
 \qedhere
\]
    \end{proof}
\subsubsection{SRB measures}
\label{sec: Conditional Measures}
We now turn our attention to the measures considered in the main theorem.
Suppose that $f \colon M \to M$ is a $C^{1+\alpha_0}$ diffeomorphism preserving a probability measure $\mu$ with some positive Lyapunov exponent.
As we have seen in \cref{thm: Unstable Manifold Theorem}, at $\mu$-almost every point $x \in M$ there exists an immersed disk $W^u_{\text{global}}(x)$.
A measurable partition $\mathcal{W}$ of $M$ is \emph{u-subordinate} if for $\mu$-almost every $x \in M$, the atom $\mathcal{W}(x) \subset W^u_{\text{global}}(x)$ is a neighborhood of $x$ in the intrinsic topology of $W^u_{\text{global}}(x)$.
The existence of $u$-subordinate partitions for the global unstable manifolds is due to Ledrappier and Strelcyn~\cite[Proposition~3.1]{LS82}.
Since $\mathcal{W}$ is a measurable partition, by Rokhlin's disintegration theorem, there exists $\{\mu_{\mathcal{W}(x)}\}_{x \in M}$ a disintegration of $\mu$ along the atoms of $\mathcal{W}$.
\begin{definition}
\label{def: SRB Measure}
	An $f$-invariant probability measure $\mu$ is an \emph{SRB measure} if it has positive Lyapunov exponents at almost every point and, for any u-subordinate partition $\mathcal{W}$ of $M$, $\mu$-almost every $x \in M$ satisfies
	\[
	\mu_{\mathcal{W}(x)} \ll m_{\mathcal W(x)},
	\]
	where $m_{\mathcal W(x)}$ is the restriction to $\mathcal W(x)$ of the Riemannian volume on $W^u_{\text{global}}(x)$.
\end{definition}

Let $\mathcal W$ be a $u$-subordinate partition of $M$ and suppose that
$\mu$ is an ergodic SRB measure. By the SRB property, for almost every
atom $W$ there exists a Radon-Nikodym derivative
\[
\rho_W = \frac{d\mu_W}{dm_W}
\]
 such that
\begin{equation}\label{eq:plaque-density}
 \int_W\rho_W\,dm_W=1.
\end{equation}

We take $0<\alpha_3\leq\alpha_0$ in \cref{thm: Unstable Manifold Theorem}, decreasing it if necessary. This exponent can be fixed uniformly for all sufficiently small $\delta$ by \cite[Lemma A.8]{ExpMix}. For the following lemma, we denote by $d_u$ the intrinsic distance on a global unstable manifold defined by restricting the Riemannian metric on it and compute $\diam (W)$ with respect to this metric.
\begin{lemma}\label{SRBprop}
Fix $\delta>0$ small enough that
$\lambda-\sqrt\delta>\max\{1,\alpha_0/(2\alpha_3)\}\delta$.
For every sufficiently small $\tau>0$,
the following holds for almost every atom $W$ of $\mathcal W$.
If $W=\mathcal W(x)$ for some $x\in\mathcal P_\tau$ and
$\diam(W)\leq\tau^2/4$, then
\begin{equation}\label{eq:plaque-log-holder}
 \left|\log\frac{\rho_W(p)}{\rho_W(x)}\right|
 \leq C\tau^{-\alpha_3-\frac{\alpha_0}{2}}d_u(p,x)^{\alpha_3},\qquad p\in W.
\end{equation}
If in addition $\tau^{-\alpha_3-\frac{\alpha_0}{2}}\diam(W)^{\alpha_3}\leq1$,
then for every nonnegative $g\in L^1(m_W)$,
\begin{equation}\label{eq:plaque-integral}
 \int_W g\,d\mu_W
 =\left(1+O\!\left(\tau^{-\alpha_3-\frac{\alpha_0}{2}}\diam(W)^{\alpha_3}\right)\right)
 \frac{1}{m_W(W)}\int_W g\,dm_W .
\end{equation}
\end{lemma}

\begin{proof}
By the SRB density formula of Ledrappier and Young
\cite[Corollary~6.1.4]{LY85a} (see also \cite[\S9.1 and (D.6)]{BrownNotes}), we may take $\rho_W$ continuous satisfying
\begin{equation}\label{eq:plaque-product}
 \frac{\rho_W(p)}{\rho_W(x)}
 =\prod_{j=1}^\infty
 \frac{\operatorname{Jac}(D_{x_j}f|_{E^u(x_j)})}
      {\operatorname{Jac}(D_{p_j}f|_{E^u(p_j)})},
 \qquad x_j=f^{-j}x,\quad p_j=f^{-j}p.
\end{equation}
Here $E^u(p_j)$ denotes the tangent plane to the unstable manifold
through $x_j$ at $p_j$, and $\operatorname{Jac}$ is computed with
respect to Riemannian volume.

By \eqref{eqn: SlowExp}, $x_j\in\mathcal P_{\tau e^{-\delta j}}$.
Since leaving the
local graph through $x$ requires traveling at least $\tau$ in chart
coordinates, \cref{Lem: LyapCharts} and $\diam(W)\leq\tau^2/4$ give
$W\subset W^u(x)$. Write $v_j=h_{x_j}^{-1}(p_j)=(z_j,\eta^u_{x_j}(z_j))$.
By \cref{thm: Unstable Manifold Theorem},
\begin{equation}\label{eq:plaque-contraction}
 |v_j|\leq e^{-(\lambda-\sqrt\delta)j}|v_0|
 \leq \tau^{-1}e^{-(\lambda-\sqrt\delta)j}d_u(p,x)
 \leq \tfrac14\tau e^{-\delta j}.
\end{equation}
The same theorem gives
\begin{equation*}
 \|D_{z_j}\eta^u_{x_j}\|
 =\|D_{z_j}\eta^u_{x_j}-D_0\eta^u_{x_j}\|
 \leq C_{\alpha_3}|z_j|^{\alpha_3}
 \leq C_{\alpha_3}|v_j|^{\alpha_3}.
\end{equation*}
By \condref{cond:L1} of \cref{Lem: LyapCharts}, the definition of the
Lyapunov norm in Section~\ref{sec: Appendix} and \eqref{eq:comparison},
\[
 \|L_{x_j}\|\leq\sqrt2,\qquad
 \|L_{x_j}^{-1}\|\leq C(\tau e^{-\delta j})^{-\frac{\alpha_0}{2}}.
\]
Thus $Dh_{x_j}$ is uniformly Lipschitz and its least singular value
is at least $c(\tau e^{-\delta j})^{\frac{\alpha_0}{2}}$. Applying $Dh_{x_j}$
to the tangent planes at $0$ and $v_j$ gives, in smooth orthonormal frames,
\begin{equation}\label{eq:plaque-bundle}
 \begin{aligned}
 \operatorname{dist}(E^u(x_j),E^u(p_j))
 &\leq C(\tau e^{-\delta j})^{-\frac{\alpha_0}{2}}
       \bigl(|v_j|+\|D_{z_j}\eta^u_{x_j}\|\bigr)\\
 &\leq C(\tau e^{-\delta j})^{-\frac{\alpha_0}{2}}|v_j|^{\alpha_3}.
 \end{aligned}
\end{equation}

Put $K=\max\{\|Df\|_\infty,\|Df^{-1}\|_\infty\}$.
The smooth map $(A,E)\mapsto\log\operatorname{Jac}(A|_E)$ is Lipschitz
on the compact set of pairs $(A,E)$ with $\|A\|,\|A^{-1}\|\leq K$
and $E\in\operatorname{Gr}_u(\mathbb R^d)$, where $u=\dim E^u$
(see also \cite[Lemma 2.7]{ExpMix}).
Thus, in the above orthonormal frames,
\begin{equation}\label{eq:plaque-jacobian}
 \begin{aligned}
 &\left|\log
 \frac{\operatorname{Jac}(D_{x_j}f|_{E^u(x_j)})}
      {\operatorname{Jac}(D_{p_j}f|_{E^u(p_j)})}\right|\\
 &\quad\leq C(K)\bigl(\|D_{x_j}f-D_{p_j}f\|
        +\operatorname{dist}(E^u(x_j),E^u(p_j))\bigr)\\
 &\quad\leq C\bigl(d(x_j,p_j)^{\alpha_0}
        +(\tau e^{-\delta j})^{-\frac{\alpha_0}{2}}|v_j|^{\alpha_3}\bigr)\\
 &\quad\leq C\tau^{-\alpha_3-\frac{\alpha_0}{2}}
 e^{-(\alpha_3(\lambda-\sqrt\delta)-\alpha_0\delta/2)j}d_u(p,x)^{\alpha_3}.
 \end{aligned}
\end{equation}
Here we used the H\"older continuity of $Df$, \eqref{eq:plaque-bundle},
$d(x_j,p_j)\leq\sqrt2\,|v_j|$ and \eqref{eq:plaque-contraction}.
Taking logarithms in \eqref{eq:plaque-product} and applying
\eqref{eq:plaque-jacobian}, we obtain
\begin{align*}
 \left|\log\frac{\rho_W(p)}{\rho_W(x)}\right|
 &\leq \sum_{j=1}^\infty
 \left|\log\frac{\operatorname{Jac}(D_{x_j}f|_{E^u(x_j)})}
                 {\operatorname{Jac}(D_{p_j}f|_{E^u(p_j)})}\right|\\
 &\leq C\tau^{-\alpha_3-\frac{\alpha_0}{2}}d_u(p,x)^{\alpha_3}
 \sum_{j=1}^\infty e^{-(\alpha_3(\lambda-\sqrt\delta)-\alpha_0\delta/2)j}\\
 &=\frac{C\tau^{-\alpha_3-\frac{\alpha_0}{2}}d_u(p,x)^{\alpha_3}}
         {e^{\alpha_3(\lambda-\sqrt\delta)-\alpha_0\delta/2}-1}.
\end{align*}
This proves \eqref{eq:plaque-log-holder} since
$\alpha_3(\lambda-\sqrt\delta)>\alpha_0\delta/2$.

Finally, by \eqref{eq:plaque-log-holder}, uniformly in $p\in W$,
\[
 \frac{\rho_W(p)}{\rho_W(x)}
 =\exp\!\left(O\!\left(\tau^{-\alpha_3-\frac{\alpha_0}{2}}\diam(W)^{\alpha_3}\right)\right).
\]
Integrating over $W$ and using \eqref{eq:plaque-density}, we obtain
\[
 1=\int_W\rho_W(p)\,dm_W(p)
 =\rho_W(x)m_W(W)
 \exp\!\left(O\!\left(\tau^{-\alpha_3-\frac{\alpha_0}{2}}\diam(W)^{\alpha_3}\right)\right).
\]
Since $\tau^{-\alpha_3-\frac{\alpha_0}{2}}\diam(W)^{\alpha_3}\leq1$, it follows that
\[
 \rho_W(x)=\frac{1+O\!\left(\tau^{-\alpha_3-\frac{\alpha_0}{2}}\diam(W)^{\alpha_3}\right)}{m_W(W)}.
\]
Hence, uniformly in $p\in W$,
\begin{equation}
\label{eqn: Conditional Density Distortion}
 \rho_W(p)=\rho_W(x)\frac{\rho_W(p)}{\rho_W(x)}
 =\frac{1+O\!\left(\tau^{-\alpha_3-\frac{\alpha_0}{2}}\diam(W)^{\alpha_3}\right)}{m_W(W)}.
\end{equation}
Thus, for $g\geq0$,
\begin{align*}
 \int_W g\,d\mu_W
 &=\int_W g(p)\rho_W(p)\,dm_W(p)\\
 &=\frac{1+O\!\left(\tau^{-\alpha_3-\frac{\alpha_0}{2}}\diam(W)^{\alpha_3}\right)}{m_W(W)}
   \int_W g\,dm_W. \qedhere
\end{align*}
\end{proof}

\section{Good boxes}
\label{sec: Good boxes}

The main goal of this section is to construct for all sufficiently large $n\in\mathbb{N}$, a finite collection of disjoint boxes $\{C^{(n)}_i\}$ which, roughly speaking, cover exponentially most of $M$, and behave well after $n$-iterates of the dynamics. We begin by stating the precise properties of the boxes we construct (Theorem \ref{thm: Good Boxes}). In Section \ref{sec: Constructing Good Boxes} we detail the construction of our boxes and verify the stated properties \condref{cond:C1}-\condref{cond:C3} and \condref{cond:U1}-\condref{cond:U2} of Theorem \ref{thm: Good Boxes}. In Section \ref{sec: Construction of fake center stable manifolds}, we will construct the fake center stable manifolds satisfying properties \ref{cond:F1}-\ref{cond:F3} and \ref{cond:M1}. This will require us to modify the boxes constructed in Section \ref{sec: Constructing Good Boxes}.

\subsection{Parameter Choices}
\label{sec: Parameter Choices}
The construction of our boxes will depend on a choice of several parameters satisfying a complex chain of relations. In this section, we explain how we choose our parameters once and for all. To begin, let $\lambda,\beta>0$ be the smallest positive Lyapunov exponent and the rate of exponential mixing (against Lipschitz functions) of $f\colon M\to M$, respectively, and let $d=\dim(M)$. Notice that $\lambda,\beta,$ and $d$ are all fixed and we have no freedom in choosing these parameters. The first parameter we choose is $\delta>0$ in Definition \ref{def: Lyapunov regular}. We first choose  $0<\delta<\delta_0$ sufficiently small so that our exponential tails hypothesis \eqref{eqn: exptaileq} holds, the conclusions of Lemma \ref{Lem: LyapCharts}, Theorem \ref{thm: Unstable Manifold Theorem} and Proposition \ref{prop: Unstables Horizontal in nearby charts} hold, and the graph transform estimates of \cite[Lemmas 2.17–2.20]{ExpMixSRB} and \cite[Lemma A.10]{ExpMix} apply. We additionally choose $\delta>0$ to satisfy
\begin{align}
\label{eqn: Choice of delta}
    64\sqrt\delta&<\min\left\{1,\alpha_0\lambda,\frac{\beta}{d+2}\right\}\\ 
    \lambda-\sqrt{\delta}&>\delta\\
    \alpha_3(\lambda-\sqrt{\delta})&>\alpha_0\delta/2,
\end{align}
where we recall that we can fix $\alpha_3\le\alpha_0$ uniformly for all sufficiently small $\delta>0$.
Note that once we fix $\delta>0$, the constant $b_0>0$ in \eqref{eqn: Quantitative Bound on Pesin Set Complement} is fixed as well. 

Write
\[
 \tau(n)=e^{-\tau n},\quad \xi(n)=e^{-\xi n},\quad
 r(n)=e^{-rn},\quad \ell(n)=e^{-\ell n},\quad
 \varepsilon(n)=e^{-\varepsilon n},
\]
where $\tau,\xi,r,\ell,\varepsilon>0$. We next specify our choice of $\tau$, which corresponds to the hyperbolicity of the Pesin set. With $\delta$ fixed as above, let $b_0$ be as in \eqref{eqn: Quantitative Bound on Pesin Set Complement}, $b_1,\alpha_2$ be as in Lemma \ref{Lem: LyapCharts}, $\alpha_3$ be as in Theorem \ref{thm: Unstable Manifold Theorem}, and $c_2$ be as in Lemma \ref{lem: changecoordinates}. We set
\begin{equation}
    \label{eqn: Choice of tau}
    \tau=\frac{\min\{\alpha_0,\alpha_2,\alpha_3\}}{16(1+d+b_1+c_2)}\sqrt\delta.
\end{equation}

We can now choose the parameters that will appear in our box construction:
\begin{equation}
    \label{eqn: Choice of box parameters}
    \xi=8\sqrt\delta,\  r=\xi+4d\tau,\  \ell=\xi+8d\tau,\
 \varepsilon=\frac{\tau}{16}\min\{1,b_0\}.
\end{equation}
\begin{lemma}
    \label{lem: Parameter Relations}
    With the choices in \eqref{eqn: Choice of delta}-\eqref{eqn: Choice of box parameters}, the following relations hold:
    \begin{align}
        \label{eqn: Quantitative Smallness of Pesin Complement}&\mu(\mathcal{P}^c_{\tau(n)}) \ll \varepsilon(n)^{12},\\
        \label{eqn: Radius Lyapunov Bound}&\sqrt{\xi(n)}\ll\upsilon(\tau(n)),\\
        \label{eqn: Exact Ratio}&\frac{\ell(n)}{\xi(n)}=\tau(n)^{8d},\\
        \label{eqn: Ratio Bound by Min}&\frac{\xi(n)}{\tau(n)}\ll\min\{\tau(n)^2,\upsilon(\tau(n)), \tau(n)^{c_2/\alpha_2}\}\\
        \label{eqn: Size Scale}&\xi(n)^{1+\frac{\alpha_2}{2}} \ll \ell(n)\tau(n)^{c_2} \ll \ell(n) \ll r(n) \ll \xi(n) \ll \tau(n)^4\\
        &\max\left\{\frac{\sqrt{\xi(n)}}{\tau(n)},\frac{\ell(n)}{r(n)},\xi(n)\right\} \ll \varepsilon(n)^2,\\
        \label{eqn: Needed for Density Ratio Bound}&\xi(n)^{\alpha_3}
            +\frac{\xi(n)^{\alpha_2}}{\tau(n)^{c_2+\alpha_2}}
            +\frac{\xi(n)^{\alpha_0}}{\tau(n)^{2+\alpha_0}}\ll \tau(n)^{8d}.
    \end{align}
\end{lemma}
As we will see in the next subsection, once we have such sequences satisfying the conclusions of Lemma \ref{lem: Parameter Relations}, we will be able to construct boxes with good dynamical properties. In fact, in Section \ref{sec: Construction of fake center stable manifolds} we will need to use a second sequence of parameters 
\[
 \bar\xi(n)=e^{-\bar\xi n},\quad
 \bar r(n)=e^{-\bar rn},\quad \bar \ell(n)=e^{-\bar \ell n},\quad
 \bar\varepsilon(n)=e^{-\bar\varepsilon n},
\]
$\bar\xi,\bar r,\bar \ell,\bar \varepsilon>0$. To be explicit, we will take 
\begin{equation}
    \label{eqn: Choice of Barred box parameters}
    \bar\xi=\xi/4,\  \bar r=r/4,\ \bar \ell=\ell/4,\
 \bar\varepsilon=4\varepsilon.
\end{equation}
Then $\bar\xi(n), \bar r(n), \bar \ell(n),\bar\varepsilon(n)$ satisfy the same conclusions of Lemma \ref{lem: Parameter Relations} (with the same choice of $\tau(n)$), except \eqref{eqn: Quantitative Smallness of Pesin Complement} and \eqref{eqn: Exact Ratio} are replaced by
\begin{align}
    \label{eqn: Bar smallness of Pesin complement}
    \mu(\mathcal{P}_{\tau(n)}^c)&\ll\bar\varepsilon(n)^3,\\
    \frac{\bar\ell(n)}{\bar\xi(n)}&=\tau(n)^{2d},
\end{align}
respectively, and we have the additional relationships
\begin{align}
    \label{eqn: Relationships between different pairs of parameters}
    &\bar\varepsilon(n)=\varepsilon(n)^4,\\
    \label{eq:scale-compatibility}&\xi(n)\ll e^{2\sqrt{\delta}n}\xi(n)\ll\bar\xi(n)^{1+\alpha_0}\ll \bar \ell(n).
\end{align}

\subsection{Constructing Good Boxes}
We are now ready to state the main theorem of this section. It says that we can cover all but a set of exponentially small measure (with respect to $\mu$) by boxes which have good dynamical properties.

\begin{theorem}
\label{thm: Good Boxes}
	Suppose that  $(M,f,\mu)$ be as in Theorem \ref{thm: Main Theorem}. Fix $\delta>0$ and  $(\tau(n),\xi(n),r(n),\ell(n),\varepsilon(n))$ as in Section \ref{sec: Parameter Choices} satisfying the conclusions of Lemma \ref{lem: Parameter Relations}.	
    Then there exist exponentially small $\varepsilon_H(n)=e^{-\varepsilon_H n}$ and $\varepsilon_M(n)=e^{-\varepsilon_M n}$ ($\varepsilon_H,\varepsilon_M>0$) as well as
    $n_0 \in \mathbb{N}$ such that, for each fixed $n>n_0$,
	there exists a finite indexing set $I(n)$, a collection of reference points in a Pesin set $\{z_i \in \mathcal{P}_{\tau(n)} \ | \ i \in I(n)\}$
	and a family of pairwise disjoint charts $\{h_{z_i} \colon B_{(\xi(n),r(n))}(c_i) \to C_i \subset  M \ | \ i \in I(n)\}$, where $|c_i| < 2\tau(n)^{-2}\xi(n)$, satisfying
	\begin{enumerate}[label=(C\arabic*)]
		\item \condlabel{cond:C1}{C1} $\mu\left(\underset{i \in I(n)}{\bigcup}C_i\right) > 1 -100\varepsilon(n)$;
		\item \condlabel{cond:C2}{C2} $\mu(h_{z_i}(\partial_{\ell(n)}B_{(\xi(n),r(n))}(c_i))) \leq 2\varepsilon(n) \mu(C_i)$;
		\item \condlabel{cond:C3}{C3} $\varepsilon(n)^2r(n)^d\tau(n)^d \leq \mu(C_i)$.
	\end{enumerate}
	For each $i \in I(n)$,
    there exists $\mathcal{W}_i \subset C_i$ 
	with a u-subordinate partition $\{W_i(x)\}_{x \in \mathcal{W}_i}$ satisfying
	\begin{enumerate}[label=(U\arabic*)]
		\item \condlabel{cond:U1}{U1} $\mu_{C_i}(\mathcal{W}_i) > 1 -3\varepsilon(n)$;
		\item \condlabel{cond:U2}{U2} For almost every $x \in \mathcal{W}_i$,
		$W_i(x) \subset C_i$ is a $\tau(n)^3$-mostly horizontal submanifold in the chart $h_{z_i}$. 
	\end{enumerate}
	We set $\mathcal{W}(n) = \bigcup_{i \in I(n)} \mathcal{W}_i$.

	Furthermore, there exists an open subset $\mathcal{F}_i \subset C_i$ foliated by mostly vertical submanifolds $\{F^{cs}_i(y)\}_{y \in \mathcal{F}_i}$ such that
	\begin{enumerate}[label=(F\arabic*)]
		\item \condlabel{cond:F1}{F1}$\mu_{C_i^{(n)}}\left(\mathcal{F}_i\right) > 1- 4\varepsilon(n)$;
		\item \condlabel{cond:F2}{F2} For $x\in F_i^{cs}(y)$ and $0 \leq m \leq n$,
		\begin{equation*}
			d(f^mx,f^my) \leq \frac{1}{\tau(n)^2}e^{2\sqrt{\delta}m}d(x,y);
		\end{equation*}
		\item \condlabel{cond:F3}{F3}For $W_1,W_2 \subset C_i^{(n)}$ $\tau(n)^3$-mostly horizontal submanifolds, let
		\begin{equation*}
			\pi_{W_1,W_2}^{cs} \colon W_1 \cap \mathcal{F}_i \to W_2
		\end{equation*}
		be the holonomy map along $F_i^{cs}$.
		Then for $w \in W_1 \cap \mathcal{F}_i$,
		\begin{equation*}
		(1+\varepsilon_H(n))^{-1}\leq	\text{Jac}_w(\pi_{W_1,W_2}^{cs})\leq 1+\varepsilon_H(n).
		\end{equation*}	
	\end{enumerate}
	We set $\mathcal{F}(n) = \bigcup_{i \in I(n)} \mathcal{F}_i$.
	Moreover, if $\mu$ is an SRB measure, then
	\begin{enumerate}[label=(M\arabic*)]
		\item \condlabel{cond:M1}{M1} denoting by $\bar{\mu}_x$ the quotient measure on $W(x)\cap \mathcal{F}_i$ and $\mu_{W(x)}$ the conditional measure on $W(x)$, given $\psi \colon W(x) \to \mathbb{C}$ measurable and bounded,
		\begin{equation*}
			\int_{W(x) \cap \mathcal{F}_i} \psi d\bar{\mu}_x
		= \int_{W(x)} \psi d\mu_{W(x)}
		+ O(\|\psi\|_{\infty}\varepsilon_M(n)).
		\end{equation*}
	\end{enumerate}
\end{theorem}
The proof will occupy the next two sections. In the remainder of this section, we construct the boxes $\{C_i^{(n)}\}_{i\in I(n)}$ and verify the properties \condref{cond:C1}-\condref{cond:C3} and \condref{cond:U1}-\condref{cond:U2}. In Section \ref{sec: Construction of fake center stable manifolds}, we construct the fake center-stable foliations and verify properties \condref{cond:F1}-\condref{cond:F3} and \condref{cond:M1}. This will involve discarding a subset of the boxes $\{C_i^{(n)}\}_{i\in I(n)}$; otherwise no additional modifications need to be made to the boxes constructed in this section, though we will have to reverify \condref{cond:C1}. We remark now that the same constructions works equally well if we use the sequences $(\bar\xi(n),\bar r(n),\bar \ell(n),\bar\varepsilon(n))$ defined in Section \ref{sec: Parameter Choices}; this observation will be useful in Section \ref{sec: Construction of fake center stable manifolds}.

\subsection{The Three Step Construction of the Good Boxes}
\label{sec: Constructing Good Boxes}
Before we begin our construction, we introduce the notion of a $D$-nice partition, which serves as our starting point.

\begin{definition}[D-Nice Partition]
		A nice partition $\mathcal{Q}$ is a finite collection of disjoint open sets $ \{Q_1,\cdots,Q_N\}$ such that for each $i$, $\partial Q_i$ is a finite union of embedded closed disks and $\bigcup_i \bar{Q_i} = M$. We denote by $\partial \mathcal{Q} = \bigcup_i \partial Q_i$.
		It is a \emph{$D$-Nice partition} if it also satisfies
		\[
			\mu(\partial_t \mathcal{Q}) \leq Dt
		\]
	\end{definition}
  \noindent  A consequence of the $D$-nice property is that $\mu(\partial \mathcal{Q})=0$, and hence $\mu(\bigcup_i Q_i)=1$.

    The following lemma constructs $D$-Nice partitions from perturbations of nice partitions.
    A remark following Lemma 4.1 of \cite{OW98} establishes the existence of partitions with arbitrarily small atoms satisfying the above property of boundary control in any metric space.
    However, they are constructed differently than ours,
    as they aren't realized as perturbations of existing partitions. A detailed statement and proof in their context can be found in Corollary 5.2 of \cite{CP23}.
	
\begin{lemma}[Existence of $D$-nice partitions (\cite{ExpMixSRB} Lemma 3.3)]
	\label{lem: Dnicelemma}
		Let ${\mathcal{Q}} = \{Q_1,\cdots,Q_K\}$ be a nice partition.  Given $\varepsilon>0$, we may perturb each submanifold in $\partial{\mathcal{Q}}$ inside an $\varepsilon$-neighborhood of itself such that the new collection of submanifolds form the boundary of a $D$-nice partition, for some $D>0$. Consequently, there exist $D$-nice partitions whose atoms have arbitrarily small diameters.
\end{lemma}

The following is Lemma 3.4 of \cite{ExpMixSRB}.
Given a probability measure on $\mathbb{R}^d$ supported on a set of finite volume, it constructs disjoint boxes covering most of the space in measure with prescribed side lengths and small relative measure in a neighborhood of their boundaries.

\begin{lemma}[\cite{ExpMixSRB} Lemma 3.4]
	\label{lem: shifting lemma}
		Let $\mathcal{A} \subset \mathbb{R}^d$ be an open set with finite volume, $\nu$ a probability measure supported on $\mathcal{A}$ and $S^{(1)},\cdots,S^{(d)},s>0$.
		Denote by $S_M = \max \{S^{(1)},\cdots,S^{(d)}\}$ and $S_m = \min \{S^{(1)},\cdots,S^{(d)}\}$.
		Given $\varepsilon >0$ satisfying $\sqrt{8d \frac{s}{S_m}}\leq \varepsilon$, there exist pairwise disjoint boxes $A_i = B_{S^{(1)}}(a^{(1)}_i)\times \cdots \times B_{S^{(d)}}(a^{(d)}_i) \subset \mathcal A$ satisfying
		\begin{enumerate}
			\item $1 - \nu(\partial_{3S_M} \mathcal{A}) - \varepsilon \leq \nu(\bigcup_i A_i) $;
			\item $\nu(\partial_s A_i) \leq \varepsilon\nu(A_i)$;
			\item $\frac{2^{d-1}}{\text{vol}(\mathcal{A})}\varepsilon\prod_{k=1}^dS^{(k)} \leq \nu(A_i)$.
		\end{enumerate}
	\end{lemma}

Using Lemma \ref{lem: Dnicelemma} as a starting point, we will construct our boxes in three main steps. We first construct boxes $A$ that are exponentially small, cover exponentially most of $M$ and exponentially most of it intersects the Pesin sets. But the boxes $A$ are boxes when viewed from some fixed collection of charts that have nothing to do with the dynamics.
We then construct boxes $B$ from $A$, where they have the additional property that they are boxes when viewed from Lyapunov charts. But it is not the case that each box has its own Lyapunov chart.
We finally construct boxes $C$ from $B$ such that each box comes with its own Lyapunov chart and is a box on that chart.

For the remaining of the paper, $\delta>0$ and  $(\tau(n),\xi(n),r(n),\ell(n),\varepsilon(n))$ will be as in Section \ref{sec: Parameter Choices} satisfying the conclusions of Lemma \ref{lem: Parameter Relations}.

\subsubsection{Constructing Boxes $A$}
\label{sec: Constructing boxes A}
Our goal here is to construct a finite collection of disjoint boxes $\{A_j\}_{j\in J_2(n)}$ for all sufficiently large $n\in\mathbb{N}$ which has good measure properties with respect to $\mu$, but which do not necessarily have any good behavior under any iterate of $f$. We summarize the key properties of these boxes in the following lemma:

\begin{lemma}
    \label{lem: Properties of A Boxes}
    There exist constants $D,L,c_Q>0$ independent of $n$ such that there exists a finite disjoint set of boxes $\{A_j\}_{j\in J_2(n)}$ satisfying the following properties:
    \begin{enumerate}[label=(A\arabic*)]
    \item \condlabel{cond:A1}{A1}$1-2\varepsilon(n)-3DLR(n) \leq \mu\left(\bigcup_{j \in J_2(n)}A_j\right)$;
    \item \condlabel{cond:A2}{A2}$\mu\left(\partial_{\frac{300\xi(n)}{\tau(n)}}A_j\right) \leq \varepsilon(n)\mu\left(A_j\right)$;
    \item \condlabel{cond:A3}{A3}$2^{d-1}c_QR(n)^d\varepsilon(n) \leq \mu\left(A_j\right)$ for every $j\in J_2(n)$;
    \item \condlabel{cond:A4}{A4} $\mu_{A_j}(\mathcal{P}_{\tau(n)}^c)\leq\varepsilon(n)^{-1}\mu(\mathcal{P}_{\tau(n)}^c)\ll\varepsilon(n)^2$,
    \item \condlabel{cond:A5}{A5} $\diam(\bar A_j)\leq LR(n)$,
    where $R(n)=\sqrt{\xi(n)}$.
\end{enumerate}
\end{lemma}
\begin{proof}[Proof of Lemma \ref{lem: Properties of A Boxes}]
We begin by taking a coarse partition of $M$ which is independent of $n\in\mathbb{N}$.
By Lemma \ref{lem: Dnicelemma}, there exists a finite $D$-nice partition $\mathcal{Q} = \{Q_k\}_{k\in K}$ of $M$, such that each $Q_k$ is contained in the interior of a coordinate chart $g_k \colon V_k \xrightarrow{C^\infty} U_k$, $V_k\subset \mathbb{R}^d$, $Q_k\subset U_k\subset M$. Let $L =2\sqrt{d}\cdot \max_k \{\text{Lip}(g_k),\text{Lip}(g_k^{-1})\} < \infty$, which is finite and independent of $n$, since the family $\{g_k\}$ is finite and independent of $n$, and let $Q=\bigcup Q_k$. The factor $2\sqrt{d}$ is simply to absorb dimension constants into $L$

For $k \in K$, denote by $\hat{Q}_k = g^{-1}_k(Q_k)$ and let $\nu_k = (g_k^{-1})_*\mu_{Q_k}$ be the normalized pullback measure (if $\mu(Q_k)=0$ then we simply discard this box). We set $R(n) = \sqrt{\xi(n)}$.
We will apply \cref{lem: shifting lemma} with $\mathcal{A} = \hat{Q}_k$, $S^{(1)}=\cdots=S^{(d)} = R(n)$ and $s(n) = \frac{300L\xi(n)}{\tau(n)}$. The exact form of $s(n)$ will become important in the construction of the $B$-boxes in Section \ref{sec: Constructing Boxes B}. In the current construction, what matters is that $s(n)$ decreases to zero and \eqref{eqn: Property of s(n)} below holds.
Since $\frac{\sqrt{\xi(n)}}{\tau(n)} \ll \varepsilon(n)^2$, there exists $n_1\in\mathbb{N}$ such that for $n\geq n_1$, 
\begin{equation}
    \label{eqn: Property of s(n)}
    \sqrt{8d \frac{s(n)}{R(n)}} = \sqrt{8d\frac{300L\sqrt{\xi(n)}}{\tau(n)}} < \varepsilon(n).
\end{equation}

Therefore, Lemma \ref{lem: shifting lemma} applies which gives the existence of a finite family of disjoint boxes $\hat{A}_{k,j} = B_{R(n)}(a_{k,j}) \subset \hat{Q}_k$, which we index by $j \in J_k(n)$, such that
\begin{enumerate}[label=(A\arabic*)]
    \item[(A1$^{\prime}$)] \condlabel{cond:A1'}{A1$^{\prime}$}$1-\nu_k\left(\partial_{3R(n)}\hat{Q}_k\right)-\varepsilon(n) \leq \nu_k\left(\bigcup_{j \in J_k(n)}\hat{A}_{k,j}\right)$;
    \item[(A2$^{\prime}$)] \condlabel{cond:A2'}{A2$^\prime$}$\nu_k\left(\partial_{s(n)}\hat{A}_{k,j}\right) \leq \varepsilon(n)\nu_k\left(\hat{A}_{k,j}\right)$;
    \item[(A3$^{\prime}$)] \condlabel{cond:A3'}{A3$^\prime$}$\frac{2^{d-1}}{\text{vol}(\hat{Q}_k)}R(n)^d\varepsilon(n) \leq \nu_k\left(\hat{A}_{k,j}\right) $.
\end{enumerate}
Denote by $A_{k,j} = g_k\left(\hat{A}_{k,j}\right)$.
Since $g_k^{-1}$ is $L$-Lipschitz, we have $g_k^{-1}(\partial_{\frac{300\xi(n)}{\tau(n)}}A_{k,j})\subset\partial_{s(n)}\hat A_{k,j}$. Together with \condref{cond:A2'}, this gives 
\begin{equation*}
    \mu(\partial_{\frac{300\xi(n)}{\tau(n)}}A_{k,j})\leq\varepsilon(n)\mu(A_{k,j}),
\end{equation*}
which gives \condref{cond:A2}. Note that \condref{cond:A5} follows simply by the choices of $S^{(i)}=R(n)$ and $L$.

Multiplying both sides of \condref{cond:A3'} by $\mu(Q_k)$ and letting $c_Q = \frac{\min_k \mu(Q_k)}{\max_k \text{vol}(\hat{Q}_k)}$ (which does not depend on $n$), we have 
\begin{equation}
\label{eq:Alowerbound}
    2^{d-1}c_QR(n)^d\varepsilon(n) \leq \mu(A_{k,j}), \ \text{for all} \ k,j,
\end{equation}
which gives \condref{cond:A3}.

Since $\mathcal{Q}$ is $D$-nice and the charts $g_k$ are $L$-Lipschitz,
\begin{align}
\label{eqn: Cummulative Boundary Mass}
\nonumber \sum_k\mu(Q_k)\nu_k\left(\partial_{3R(n)}\hat{Q}_k\right)&= \mu\left(\bigcup_{k=1}^K\left\{x\in Q_k\ |\ g_k^{-1}(x)\in \partial_{3R(n)}\hat Q_k \right\}\right)\\
\nonumber&\leq \mu(\partial_{3LR(n)}\mathcal Q)\\
&\leq 3DLR(n).
\end{align}
Multiplying both sides of \condref{cond:A1'} by $\mu(Q_k)$ and summing over $k \in K$ yields
\begin{equation*}
    1-\varepsilon(n) - \sum_k\mu(Q_k)\nu_k\left(\partial_{3R(n)}\hat{Q}_k\right) \leq \sum_{k,j}\mu(A_{k,j}).
\end{equation*}
Using \eqref{eqn: Cummulative Boundary Mass},
\begin{equation}
    \label{eqn: Total Mass of A Boxes}
    1-\varepsilon(n)-3DLR(n) \leq \sum_{k,j}\mu(A_{k,j}).
\end{equation}
In other words, the boxes $\{A_{k,j}\}$ cover a large measure subset of $M$ (note that the bound here is slightly stronger than \condref{cond:A1}).
We relabel the collection of boxes $\{A_{k,j}\}_{k,j}$ to simply $\{A_j\}_{j \in J_1(n)}$, where $J_1(n)$ is some finite indexing set. At this point the collection $\{A_j\}_{j \in J_1(n)}$ satisfies properties \condref{cond:A1}-\condref{cond:A3}. What remains to do is to delete boxes which have large intersection with $\mathcal{P}_{\tau(n)}^c$ and show that the surviving collection still covers a large measure subset of $M$.

Let
\begin{equation*}
\label{eqn: Refined Index Set for A}
    J_2(n) =    
    \left\{ j \in J_1(n) \ | \    
    \mu_{A_j}\left(\mathcal{P}_{\tau(n)}^c\right) \leq \frac{\varepsilon_{\mathcal{P}}(n)}{\varepsilon(n)}\right\},
\end{equation*}
where $\varepsilon_{\mathcal{P}}(n):=\mu(\mathcal{P}^c_{\tau(n)})\ll\varepsilon(n)^3$. We will assume that $\varepsilon_{\mathcal{P}}(n)>0$, otherwise we simply let $J_2(n)=J_1(n)$.
By assumption, if $j\in J_2(n)$, then $\mu_{A_j}\left(\mathcal{P}_{\tau(n)}^c\right)\leq\varepsilon(n)^{-1}\mu(\mathcal{P}_{\tau(n)}^c)\ll\varepsilon(n)^2$, and so these boxes satisfy \condref{cond:A4}.
By applying Markov's inequality to the function $g = \sum_{j \in J_1(n)} \mu_{A_j}\left(\mathcal{P}_{\tau(n)}^c\right) \mathbbm{1}_{A_j}$, we obtain
\begin{equation}
\label{eqn: J_2 sets Cover}
    \sum_{j \in J_1(n)\setminus J_2(n)} \mu(A_j)=\mu\left(\left\{x\in M\ |\ g(x)>\frac{\varepsilon_\mathcal{P}(n)}{\varepsilon(n)}\right\}\right)\leq\frac{\varepsilon(n)}{\varepsilon_\mathcal{P}(n)}\int g\ d\mu \leq \varepsilon(n).
\end{equation}
Combining \eqref{eqn: J_2 sets Cover} with \eqref{eqn: Total Mass of A Boxes} gives
\begin{equation}
    \label{J2big}
    1-2\varepsilon(n)-3DLR(n)
    \leq \sum_{j \in J_2(n)}\mu(A_j),
\end{equation}
which is now exactly \condref{cond:A1}.
\end{proof}

\subsubsection{Constructing Boxes $B$}
\label{sec: Constructing Boxes B}
When there is no risk of confusion we will write $u=\dim(E^u)$, $cs=\dim(E^{cs})$ and we will use the notation $\mathbb{R}^d=\mathbb{R}^u\times\mathbb{R}^{cs}$. Given $p=(x,y)\in \mathbb{R}^u\times \mathbb{R}^{cs}$ and $r,s>0$, recall the notation 
$B^{u,cs}_{(r,s)}(p):=B^u_r(x)\times B^{cs}_s(y)$.

The boxes $\{A_j\}_{j\in J_2(n)}$ introduced in the previous subsection have good measure properties with respect to $\mu$, but are otherwise incompatible with our dynamics. This is because each $A_j$ is only a ``box" when viewed in some arbitrary coordinate chart $g_k$. Our next goal is to subdivide (a large measure subset of) each $A_j$ into a collection of ``Lyapunov boxes", that is, boxes of the form $B_{(r,s)}^{u,cs}$ in some Lyapunov chart. The next lemma summarizes the key properties of these Lyapunov boxes.
\begin{lemma}
    \label{lem: Properties of B Boxes}
    Let $\{A_j\}_{j\in J_2(n)}$ be the collection of boxes constructed in Lemma \ref{lem: Properties of A Boxes}. For each $j\in J_2(n)$, there exists $w_j\in A_j\cap \mathcal{P}_{\tau(n)}$ and a finite disjoint collection of sets $\{B_{j,i}\}_{i\in I_2(n,j)}\subset A_j$, indexed by $I_2(n,j)$, such that
    \begin{enumerate}[label=(B\arabic*)]
    \item \condlabel{cond:B1}{B1} 
    \begin{align*}
        1-3\varepsilon(n)&\leq\mu_{A_j}\left(\bigcup_{i\in I_2(n,j)}B_{j,i}\right)\\
         (1-3\varepsilon(n))(1-2\varepsilon(n)-3DLR(n)) &\leq \sum_{j \in J_2(n)}\sum_{i \in I_2(n,j)}\mu(B_{j,i});
    \end{align*}
    \item \condlabel{cond:B2}{B2}$\mu_{B_{j,i}}\left(\partial_{4\tau(n)\ell(n)}B_{j,i}\right) \leq \varepsilon(n)$;
    \item \condlabel{cond:B3}{B3}$2^{d-2}L^{-d}c_Q\varepsilon(n)^2\tau(n)^d(\xi(n)+2\ell(n))^u(r(n)+2\ell(n))^{cs} \leq \mu\left(B_{j,i}\right)$ for every $i\in I_2(n,j)$;
    \item \condlabel{cond:B4}{B4} $\mu_{B_{j,i}}(\mathcal{P}_{\tau(n)}^c)\leq\varepsilon(n)^{-2}\mu(\mathcal{P}_{\tau(n)}^c)\ll\varepsilon(n)$;
    \item \condlabel{cond:B5}{B5} $h_{w_j}^{-1}(B_{j,i})=B^{u,cs}_{(\xi(n)+2\ell(n),\ r(n)+2\ell(n))}(b_{j,i})$, where $h_{w_j}:\mathbb{R}^u\times\mathbb{R}^{cs}\to M$ is the Lyapunov chart at $w_j$.
\end{enumerate}
\end{lemma}

\begin{proof}[Proof of Lemma \ref{lem: Properties of B Boxes}]
By \condref{cond:A5}, $\diam(A_j)\leq LR(n)=o(\upsilon(\tau(n)))$, and so we may apply \condref{cond:L2} to make a H\"older continuous choice of Lyapunov charts for every $j\in J_2(n)$. In particular, for each $j \in J_2(n)$, let $w_j \in A_j \cap \mathcal{P}_{\tau(n)}$, which exists by \condref{cond:A4}, and let $h_{w_j} \colon \mathbb{R}^u\times \mathbb{R}^{cs} \to M$ be the Lyapunov chart around $w_j$ (see Lemma \ref{Lem: LyapCharts}).

\begin{sublemma}
    \label{lem: Lyapunov Containment of A boxes}
    For the boxes $\{A_j\}_{j\in J_2(n)}$ from Lemma \ref{lem: Properties of A Boxes}, we have
    $\bar A_j\subset h_{w_j}(B_{\tau(n)/2}(0))$ for every $j\in J_2(n)$, all $w_j\in A_j\cap\mathcal{P}_{\tau(n)}$, and all sufficiently large $n$.
\end{sublemma}
\begin{proof}
     Fix $x\in\bar A_j$. Since $w_j\in A_j$, by \condref{cond:A5} $d(x,w_j)<LR(n)$. Since $R(n)$ decreases to $0$, it follows that there exists some $n_A\in\mathbb{N}$ such that for all $n\geq n_A$, $d(x,w_j)<\inj(M)$, where $\inj(M)$ is the injectivity radius of $M$, which is positive since $M$ is compact. Therefore $\exp^{-1}_{w_j}(x)\in T_{w_j}M$ is well-defined, and $\|\exp^{-1}_{w_j}(x)\|=d(x,w_j)$. Let $v_x:=\exp^{-1}_{w_j}(x)$. From the assumption $\xi(n)\ll\tau(n)^4$, it follows that $R(n)=\sqrt{\xi(n)}\ll\tau(n)^2$. Hence, after possibly increasing $n_A$, we can assume for every $n\geq n_A$ that $\|v_x\|=d(x,w_j)\leq \frac{\tau(n)^2}{2}$. Next let $u_x=L_{w_j,\delta}^{-1}v_x\in\mathbb{R}^u\times\mathbb{R}^{cs}$. By Lemma \ref{Lem: LyapCharts}, $\|L_{w_j,\delta}^{-1}\|\leq\tau(n)^{-1}$, and so $|u_x|\leq \tau(n)^{-1}\|v_x\|\leq L\tau(n)^{-1}R(n)\leq\frac{\tau(n)}{2}$. Therefore $u_x\in B_{\tau(n)/2}(0)$, and by construction
    \begin{equation*}
        h_{w_j}(u_x)=\exp_{w_j}(v_x)=x.
    \end{equation*}
\end{proof}

Denote by $\tilde{A}_j = h_{w_j}^{-1}(A_j)$ and $\tilde\nu_j = (h_{w_j}^{-1})_*\mu_{A_j}$.
Note that although $A_j\subset Q_k$ was constructed to be a box in the coordinates given by $g_k$, $\tilde A_j$ will not be a box in these Lyapunov coordinates. We will therefore apply Lemma \ref{lem: shifting lemma} for $\mathcal{A} = \tilde{A}_j$, $S^{(1)}=\cdots=S^{(u)}=\xi(n)+2\ell(n)$, $S^{(u+1)}=\cdots=S^{(d)} = r(n)+2\ell(n)$ and $s(n) = 4\ell(n)$. Here, $\xi(n)$ and $r(n)$ will be the size of the unstable and center stable side lengths for the $C$-boxes, whereas the factor of $2\ell(n)$ is to allow us extra room to modify the $B$-boxes in the next step.

Since $r(n)\ll\xi(n)$, $S_m=r(n)+2\ell(n)$, and since $\frac{\ell(n)}{r(n)}\ll \varepsilon(n)^2$, there exists $n_2\geq n_1$ such that for $n\geq n_2$ we have
\begin{equation*}
    \sqrt{8d\frac{s(n)}{S_m}}=\sqrt{8d\cdot\frac{4\ell(n)}{r(n)+2\ell(n)}}\leq\varepsilon(n),
\end{equation*} 
and hence the conditions of Lemma \ref{lem: shifting lemma} are satisfied.

Therefore, there exists a family of disjoint boxes $\hat{B}_{j,i} = B_{(\xi(n)+2\ell(n),r(n)+2\ell(n))}(b_{j,i}) \subset \tilde{A}_j$, which we index by $i \in I_1(n,j)$ such that
\begin{enumerate}[label=(B\arabic*)]
    \item[(B1$^{\prime}$)] \condlabel{cond:B1'}{B1$^\prime$}$1-\tilde\nu_j\left(\partial_{3(\xi(n)+2\ell(n))}\tilde{A}_j\right)-\varepsilon(n) \leq \tilde\nu_j\left(\bigcup_{i \in I_1(n,j)}\hat{B}_{j,i}\right)$;
    \item[(B2$^{\prime}$)]\condlabel{cond:B2'}{B2$^\prime$}$\tilde\nu_j\left(\partial_{4\ell(n)}\hat{B}_{j,i}\right) \leq \varepsilon(n)\tilde\nu_j\left(\hat{B}_{j,i}\right)$;
    \item[(B3$^{\prime}$)]\condlabel{cond:B3'}{B3$^\prime$}$\frac{2^{d-1}}{\text{vol}(\tilde{A}_j)}(\xi(n)+2\ell(n))^u(r(n)+2\ell(n))^{cs}\varepsilon(n) \leq \tilde\nu_j\left(\hat{B}_{j,i}\right)$.
\end{enumerate}
Denote by $B_{j,i} = h_{w_j}(\hat{B}_{j,i})$. By definition \condref{cond:B5} is satisfied.

Recall that $\tilde{A}_j = h_{w_j}^{-1} \circ g_k(B_{R(n)}(a_{k,j}))$ with $\text{Lip}(g_k) \leq L$ by construction and $\text{Lip}(h_{w_j}^{-1}) \leq \tau(n)^{-1}$ by \cref{Lem: LyapCharts}\condref{cond: LyapCharts2}.
Therefore, $\text{vol}(\tilde{A}_j) \leq (2L)^d\frac{R(n)^d}{\tau(n)^d}$.
Together with \condref{cond:B3'}, we have the lower bound
\begin{equation}
\label{eqn:Blowerbound}
    \frac{1}{2L^d}
    \frac{\varepsilon(n)(\xi(n)+2\ell(n))^u(r(n)+2\ell(n))^{cs}\tau(n)^d}{R(n)^d}
    \leq \tilde\nu_j(\hat{B}_{j,i})=\frac{1}{\mu(A_j)}\mu(B_{j,i}).
\end{equation}

Combining \cref{eqn:Blowerbound} with \condref{cond:A3}, we have
\begin{equation}
    \label{eqn:Blowerbound2}
    \frac{2^{d-2}c_Q}{L^d}\varepsilon(n)^2(\xi(n)+2\ell(n))^u(r(n)+2\ell(n))^{cs}\tau(n)^d \leq \mu(B_{j,i}),
\end{equation}
which is precisely \condref{cond:B3}. Note that the term $R(n)^{-d}$ from \eqref{eqn:Blowerbound} cancels due to the factor of $R(n)^d$ lower bounding $\mu(A_j)$.

For $j \in J_2(n)$, let
\begin{equation}
    \label{eq:I2def}
    I_2(n,j) = 
    \left\{i \in I_1(n,j) \ | \ 
    \mu_{B_{j,i}}(\mathcal{P}_{\tau(n)}^c) 
    \leq \frac{\varepsilon_{\mathcal{P}}(n)}{\varepsilon(n)^2}
    \right\}.
\end{equation}
By definition, \condref{cond:B4} is satisfied for $i\in I_2(n,j)$.
Applying Markov's inequality to the function $g = \sum_{i \in I_1(n,j)}\mu_{B_{j,i}}\left(\mathcal{P}_{\tau(n)}^c\right)\mathbbm{1}_{B_{j,i}}$,
we obtain
\begin{align}
\label{eqn: Total Relative Mass of Good B boxes}
   \nonumber \sum_{i \in I_1(n,j)\setminus I_2(n,j)} \mu(B_{j,i})&=\mu\left(\left\{x\in M\ |\ g(x)>\frac{\varepsilon_\mathcal{P}(n)}{\varepsilon(n)^2}\right\}\right)\\
    &\leq\frac{\varepsilon(n)^2}{\varepsilon_{\mathcal{P}}(n)}\int g\ d\mu\leq \frac{\varepsilon(n)^2}{\varepsilon_{\mathcal{P}}(n)}\mu(\mathcal{P}_{\tau(n)}^c\cap A_j)\leq \varepsilon(n)\mu(A_j),
\end{align}
where we used \condref{cond:A4} in the last inequality.

Notice that \condref{cond:B1'} is equivalent to
\begin{equation}
    \label{eq:newB1}
    1-\mu_{A_j}\left(
    h_{w_j}\left(\partial_{3(\xi(n)+2\ell(n))}\tilde{A}_j\right)\right)
    -\varepsilon(n)
    \leq \sum_{i \in I_1(n,j)}\mu_{A_j}(B_{j,i}).
\end{equation}
Since $w_j \in \mathcal{P}_{\tau(n)}$, $\text{Lip}(h_{w_j}) \leq \tau(n)^{-1}$ by \condref{cond: LyapCharts2} of \cref{Lem: LyapCharts}.
Therefore,
\begin{equation}
\label{eq:containA}
h_{w_j}\left(\partial_{3(\xi(n)+2\ell(n))}\tilde{A}_j\right)
    \subset \partial_{\frac{3(\xi(n)+2\ell(n))}{\tau(n)}}A_j.
\end{equation}
But $A_j \subset Q_k$ for some $k \in K$ and $\text{Lip}(g_k^{-1})\leq L$.
Therefore,
\begin{equation*}
    g_k^{-1}\left(\partial_{\frac{3(\xi(n)+2\ell(n))}{\tau(n)}}A_j\right) \subset \partial_{\frac{3L(\xi(n)+2\ell(n))}{\tau(n)}}\hat{A}_j.
\end{equation*}
Since $\ell(n)\ll\xi(n)$, we have (after possibly increasing $n_2$) $3L(\xi(n)+2\ell(n))\leq300L\xi(n)$ for all $n\geq n_2$. Therefore, using \condref{cond:A2},
\begin{equation*}
    \mu\left(\partial_{\frac{3(\xi(n)+2\ell(n))}{\tau(n)}}A_j\right) \leq \varepsilon(n)\mu(A_j).
\end{equation*}
By \eqref{eq:containA},
\begin{equation*}
    \mu_{A_j}\left(
    h_{w_j}\left(\partial_{3(\xi(n)+2\ell(n))}\tilde{A}_j\right)\right) \leq \varepsilon(n).
\end{equation*}
Substituting in \cref{eq:newB1} and also using \eqref{eqn: Total Relative Mass of Good B boxes},
\begin{equation*}
    (1-2\varepsilon(n))\mu(A_j)
    \leq \sum_{i \in I_1(n,j)}\mu(B_{j,i})
    \leq \sum_{i \in I_2(n,j)}\mu(B_{j,i}) + \varepsilon(n)\mu(A_j).
\end{equation*}
This means for $j \in J_2(n)$,
\begin{equation*}
    (1-3\varepsilon(n))\mu(A_j)
    \leq \sum_{i \in I_2(n,j)}\mu(B_{j,i}).
\end{equation*}
Summing over $j \in J_2(n)$ and using \condref{cond:A1}, we have
\begin{equation}
    \label{eq:Bboxbig}
    (1-3\varepsilon(n))(1-2\varepsilon(n)-3DLR(n)) \leq \sum_{j \in J_2(n)}\sum_{i \in I_2(n,j)}\mu(B_{j,i}),
\end{equation}
which is precisely \condref{cond:B1}.

Finally, \condref{cond:B2} follows from \condref{cond:B2'} and the inclusion
$h^{-1}_{w_j}(B_{j,i}\cap\partial_{4\tau(n)\ell(n)}B_{j,i})\subset \hat B_{j,i}\cap\partial_{4\ell(n)}\hat B_{j,i}$
\end{proof}

\subsubsection{Constructing Boxes $C$}
\label{sec: Constructing Boxes C}

We now pass from the boxes $\{B_{j,i}\}_{j\in J_2(n),i\in I_2(n,j)}$ constructed in the previous section to the boxes $\{C_i\}_{i\in I(n)}$ satisfying the conclusions of Theorem \ref{thm: Good Boxes}. The main issue with the $B$-boxes is that for each fixed $j\in J_2(n)$, each box $B_{j,i}$ for $i\in I_2(n,j)$ uses the same Lyapunov chart $h_{w_j}$. Our goal is to use Lemma \ref{lem: changecoordinates} to give each $B_{j,i}$ its own Lyapunov chart, at the cost of shrinking our boxes slightly.

\begin{proof}[Proof of Theorem \ref{thm: Good Boxes}]
For $j \in J_2(n)$ and $i \in I_2(n,j)$, pick $z_{j,i} \in B_{j,i}\cap\mathcal{P}_{\tau(n)}$ and let $h_{z_{j,i}} \colon \mathbb{R}^u \times \mathbb{R}^{cs} \to M$ be the Lyapunov chart around $z_{j,i}$.
We will construct a box in the coordinates $h_{z_{j,i}}$ with good control for the measure of a neighborhood of its boundary.
Consider the change of coordinates $\varphi_{j,i} = h_{z_{j,i}}^{-1}\circ h_{w_j}$ and denote by $c_{j,i} = \varphi_{j,i}(b_{j,i})$.
Note that, in general, we cannot expect $c_{j,i} = 0$.
Otherwise, $h_{w_j}(b_{j,i}) = h_{z_{j,i}}(0) = z_{j,i} \in \mathcal{P}_{\tau(n)}$. But there is no reason to expect that  $b_{j,i}$ gets mapped to Pesin sets under the Lyapunov charts.
We do, however, obtain the following bound by property \condref{cond: LyapCharts2} of \cref{Lem: LyapCharts} and the choice of $z_{j,i}$ and the diameter bound $O(\xi(n))$ on $B_{j,i}$
\begin{equation}
\label{eq:cjibdd}
    |c_{j,i}| \leq \tau(n)^{-1}d(h_{w_j}(b_{j,i}),z_{j,i})
    \leq 2\tau(n)^{-2} \xi(n).
\end{equation}
Note that since $\xi(n)=o(\tau(n)^4)$, we have $|c_{j,i}|=o(\tau(n))$. Hence $|c_{j,i}|$ lies within the domain of $h_{z_{j,i}}$. Our desired box $C_{j,i}$ will be 
\begin{equation}
    \label{eqn: Def of C Boxes}
    C_{j,i}=h_{z_{j,i}}(\hat C_{j,i}),\ \text{where}\ \hat C_{j,i}:=B_{\xi(n),r(n)}(c_{j,i}).
\end{equation}

The next sublemma gives us good control on the boundary of the box $C_{j,i}$ in terms of the boundary of $B_{j,i}$ and the coordinate change given by $\varphi$:
\begin{sublemma}
\label{lem: Boundary Inclusion and Disjointness}
    The family of boxes $\{C_{j,i}\}_{j,i}$ are pairwise disjoint and satisfy
    \begin{equation}\label{eqn:boundaryinclusion}
    \partial_{\ell(n)}\hat C_{j,i} \subset
    \varphi_{j,i}(\partial_{4\ell(n)}B_{(\xi(n)+2\ell(n),r(n)+2\ell(n))}(b_{j,i})).
\end{equation}
\end{sublemma}
\begin{proof}
    We introduce the auxiliary rectangles 
    \begin{align*}
        \hat C^+_{j,i}:= B_{(\xi(n)+\ell(n),r(n)+\ell(n))}(c_{j,i}),&\ 
        \hat C^-_{j,i}:= B_{(\xi(n)-\ell(n),r(n)-\ell(n))}(c_{j,i})\\
        \hat B^+_{j,i}:= B_{(\xi(n)+2\ell(n),r(n)+2\ell(n))}(b_{j,i}),&\ 
        \hat B^-_{j,i}:= B_{(\xi(n)-2\ell(n),r(n)-2\ell(n))}(b_{j,i}).
    \end{align*}
    Notice that $\partial_{\ell(n)}\hat C_{j,i}=\hat C_{j,i}\setminus\hat C^-_{j,i}$ and $\partial_{4\ell(n)}\hat B_{j,i}=\hat B^+_{j,i}\setminus\hat B^-_{j,i}$. It is enough to show
\begin{equation}
    \label{eqn:boundaryinclusion1}
    \varphi_{j,i}^{-1}(\hat C^+_{j,i})\subset\hat B^+_{j,i}
\end{equation}
and
\begin{equation}
    \label{eqn:boundaryinclusion2}
    \varphi_{j,i}(\hat B^-_{j,i}) \subset\hat C^-_{j,i}.
\end{equation}
Indeed, it follows from \eqref{eqn:boundaryinclusion1} and \eqref{eqn:boundaryinclusion2} that
\begin{equation*}
    \partial_{\ell(n)}\hat C_{j,i}\subset\varphi_{j,i}(\hat B^+_{j,i}\setminus\hat B^-_{j,i}).
\end{equation*}
Furthermore, applying $h_{z_{j,i}}$ to both sides of \eqref{eqn:boundaryinclusion1} we find,
\begin{equation*}
    C_{j,i}=h_{z_{j,i}}(\hat C_{j,i}) \subset h_{z_{j,i}}\left(\hat C^+_{j,i}\right)
    \subset h_{w_j}\left(\hat B^+_{j,i}\right)
    \subset B_{j,i}.
\end{equation*}
Since $\{B_{j,i}\}_{j,i}$ are pairwise disjoint, then so are $\{C_{j,i}\}_{j,i}$.

Since $\varphi_{j,i}$ and $\varphi_{j,i}^{-1}$ are both change of coordinates of Lyapunov charts around points in the Pesin set $\mathcal{P}_{\tau(n)}$, we will only show \cref{eqn:boundaryinclusion2} while \cref{eqn:boundaryinclusion1} follows by a similar argument.
Write $\varphi_{j,i} = (\varphi^u,\varphi^{cs})$, $b_{j,i} = (b^u,b^{cs})$, $c_{j,i} = (c^u,c^{cs})$ and let $x = (x^u,x^{cs}) \in B_{(\xi(n)-2\ell(n),r(n)-2\ell(n))}(b_{j,i})$.
In order to show \cref{eqn:boundaryinclusion2}, we need to verify
\begin{equation} 
\label{eqn:boundaryinclusion3}
    |\varphi^u(x)-c^u| < \xi(n)-\ell(n) \ \text{and} \ 
    |\varphi^{cs}(x)-c^{cs}| < r(n)-\ell(n).
\end{equation}
We will show the second inequality in \cref{eqn:boundaryinclusion3} while the first one follows by a similar argument. Since $c_{j,i}=\varphi_{j,i}(b_{j,i})$, $c^{cs}=\varphi^{cs}(b^{cs})$.

Recall that $\tilde A_j=h_{w_j}^{-1}(A_j)=h_{w_j}^{-1}\circ g_k(B_{R(n)}(a_{k,j}))$, where $g_k$ is a $L$-Lipschitz coordinate chart, and $R(n)=\sqrt{\xi(n)}=o(\tau(n)^2)$. By construction of the $B$-boxes, we have $B_{(\xi(n)-2\ell(n),r(n)-2\ell(n))}(b_{j,i})\subset\hat B_{j,i} \subset \tilde{A}_j$. 
Since $\tilde{A}_j = h_{w_j}^{-1}\circ g_k(B_{R(n)}(a_{k,j}))$ has diameter at most $L\tau(n)^{-1}R(n)$ and contains $0$ (equivalently $w_j\in A_j$), we have $B_{(\xi(n)-2\ell(n),r(n)-2\ell(n))}(b) \subset B_{L\tau(n)^{-1}R(n)}(0)$.
Therefore, for $x \in B_{(\xi(n)-2\ell(n),r(n)-2\ell(n))}(b)$, 
\begin{equation} \label{eq:phixphib}
    |\varphi^{cs}(x)-\varphi^{cs}(b)| \leq
    \underset{|z|\leq L\tau(n)^{-1}R(n)}{\sup}|D_z\varphi^{cs}(x-b)|,
\end{equation}
where $x-b$ is understood as a tangent vector in $\mathbb{R}^u\times\mathbb{R}^{cs}$.
For $|z| \leq L\tau(n)^{-1}R(n)$, write
\begin{equation} \label{eqn:boundaryequation4}
    D_z\varphi^{cs}(x-b) = (x^{cs}-b^{cs}) + (D_z\varphi^{cs}-\pi^{cs})(x-b).
\end{equation}
Recall that $\varphi_{j,i} = h_{z_{j,i}}^{-1} \circ h_{w_j}$ where $z_{j,i},w_j \in A_j\cap \mathcal{P}_{\tau(n)}$, and $\diam(A_j) \leq LR(n)$.
Since $\tau(n)^{-1}R(n) \ll \tau(n)$, there exists $n_3 > n_2$ such that for $n >n_3$, $L\tau(n)^{-1}R(n) < \tau(n)$.

In particular, $|z| \leq L\tau(n)^{-1}R(n) \leq \tau(n)$.
By \cref{lem: changecoordinates},
\begin{equation*}
    \|D_z\varphi^{cs}-\pi^{cs}\| \leq \hat C_{\alpha_2}(\tau(n))d(z_{j,i},w_j)^{\alpha_2}\leq
    \hat C_{\alpha_2}\tau(n)^{-c_2}(LR(n)^{\alpha_2}).
\end{equation*}
Substituting in \cref{eqn:boundaryequation4} while using the facts $|x^{cs}-b^{cs}| < r(n)-2\ell(n)$ and $|x-b_{j,i}|< \xi(n)$,
\begin{equation}
\label{eq:changesmallerthanl}
    |D_z\varphi^{cs}(x-b)| \leq
    r(n)-2\ell(n) +
    \hat C_{\alpha_2}\tau(n)^{-c_2}L^ {\alpha_2}R(n)^{\alpha_2}\xi(n).
\end{equation}
Since $\tau(n)^{-c_2}R(n)^{\alpha_2}\xi(n) = \frac{\xi(n)^{1+\frac{\alpha_2}{2}}}{\tau(n)^{c_2}} \ll \ell(n)$,
there exists $n_4>n_3$ such that for $n>n_4$,
$\hat C_{\alpha_2}\tau(n)^{-c_2}L^{\alpha_2}R(n)^{\alpha_2}\xi(n) < \ell(n)$.
Therefore, \eqref{eq:changesmallerthanl} implies \cref{eqn:boundaryinclusion3}.

\end{proof}

\begin{sublemma}
\label{lem: Verify C1}
    Condition \condref{cond:C1} holds.
\end{sublemma}
\begin{proof}
        For $j \in J_2(n)$ and $i \in I_2(n,j)$, by \eqref{eqn:boundaryinclusion2},
\begin{equation*}
    h_{w_j}\left(\hat{B}_{j,i}\setminus \partial_{4\ell(n)}\hat{B}_{j,i}\right)
    \subset h_{w_j}\left(B_{(\xi(n)-2\ell(n),r(n)-2\ell(n))}(b_{j,i})\right)
    \subset h_{z_{j,i}}\left(B_{(\xi(n)-\ell(n),r(n)-\ell(n))}(c_{j,i})\right)
    \subset C_{j,i}.
\end{equation*}

Applying $\mu_{A_j}$ above, we get
\begin{equation}
    \label{eq:Cbig1}
    \mu_{A_j}\left(h_{w_j}\left(\hat{B}_{j,i}\setminus \partial_{4\ell(n)}\hat{B}_{j,i}\right)\right) 
    \leq \mu_{A_j}(C_{j,i}).
\end{equation}
Using \condref{cond:B2'} (and recalling $\tilde\nu_j = (h_{w_j}^{-1})_{*}\mu_{A_j}$), we obtain 
$\tilde\nu_j(\hat{B}_{j,i}\setminus \partial_{4\ell(n)}\hat{B}_{j,i}) \geq \tilde\nu_j(\hat{B}_{j,i})-\tilde\nu_j(\partial_{4\ell(n)}\hat{B}_{j,i}) \geq (1-\varepsilon(n))\tilde\nu_j(\hat{B}_{j,i})$.
In terms of the measure $\mu$, this translates to
\begin{equation}
    \label{eq:Cbig2}
    (1-\varepsilon(n))\mu_{A_j}(B_{j,i}) \leq \mu_{A_j}\left(h_{w_j}\left(\hat{B}_{j,i}\setminus \partial_{4\ell(n)}\hat{B}_{j,i}\right)\right).
\end{equation}
Using \eqref{eq:Cbig2} in \eqref{eq:Cbig1} while using that $B_{j,i},C_{j,i}\subset A_j$,
\begin{equation}
    \label{eq:Cbig3}
    (1-\varepsilon(n))\mu(B_{j,i})\leq \mu(C_{j,i}).
\end{equation}
Summing \eqref{eq:Cbig3} over $i \in I_2(n,j)$ and $j \in J_2(n)$ and using \eqref{eq:Bboxbig}, we obtain
\begin{equation*}
    (1-\varepsilon(n))(1-3\varepsilon(n))(1-2\varepsilon(n)-3DLR(n)) \leq \sum_{j \in J_2(n)}\sum_{i \in I_2(n,j)} \mu(C_{j,i}).
\end{equation*}
Since $R(n) = \sqrt{\xi(n)} \ll \varepsilon(n)$, there exists $n_5>n_4$ such that for $n>n_5$,
$3DLR(n)<\varepsilon(n)$.
Therefore, for $n > n_5$,
\begin{equation}
\label{eqn: Better C1}
1-7\varepsilon(n)<
    (1-\varepsilon(n))(1-3\varepsilon(n))(1-3\varepsilon(n)) \leq \sum_{j \in J_2(n)}\sum_{i \in I_2(n,j)} \mu(C_{j,i}).
\end{equation}
which shows \condref{cond:C1} since $1-100\varepsilon(n) < 1-7\varepsilon(n)$ (though we record this better estimate for later use).
\end{proof}

\begin{sublemma}
\label{lem: Verify C2}
    Condition \condref{cond:C2} holds.
\end{sublemma}
\begin{proof}
    By \cref{eqn:boundaryinclusion}
\begin{equation}
\label{eq:proveC21}
    h_{z_{j,i}}(\partial_{\ell(n)}B_{(\xi(n),r(n))}(c_{j,i})) 
    \subset h_{w_j}(\partial_{4\ell(n)}\hat{B}_{j,i})\subset A_j.
\end{equation}

By \condref{cond:B2'},
\begin{equation}
\label{eq:B2again}
    \mu(h_{w_j}(\partial_{4\ell(n)}\hat{B}_{j,i})\cap A_j)
    \leq \varepsilon(n) \mu(B_{j,i}).
\end{equation}
Applying $\mu$ on both sides of \eqref{eq:proveC21} and using  \eqref{eq:B2again} combined with \eqref{eq:Cbig3},
\begin{equation}
\label{eq:proveC23}
    \mu(h_{z_{j,i}}(\partial_{\ell(n)}B_{(\xi(n),r(n))}(c_{j,i}))) \leq \mu(h_{w_j}(\partial_{4\ell(n)}\hat{B}_{j,i}))
    \leq \frac{\varepsilon(n)}{1-\varepsilon(n)}\mu(C_{j,i}).
\end{equation}
Since $\varepsilon(n) \rightarrow 0$, there exists $n_6>n_5$ such that for $n > n_6$, $\varepsilon(n) < \frac{1}{2}$.
In particular, for $n> n_6$, $\frac{\varepsilon(n)}{1-\varepsilon(n)} < 2\varepsilon(n)$.
Therefore, \condref{cond:C2} follows from \eqref{eq:proveC23}.
\end{proof}

\begin{sublemma}
\label{lem: Verify C3}
    Condition \condref{cond:C3} holds.
\end{sublemma}
\begin{proof}
For \condref{cond:C3}, combine \cref{eq:Cbig3} with \eqref{eqn:Blowerbound2} to obtain
\begin{equation*}
    \frac{2^{d-2}c_Q}{L^d}\varepsilon(n)^2(\xi(n)+2\ell(n))^u(r(n)+2\ell(n))^{cs}\tau(n)^d(1-\varepsilon(n)) \leq \mu(C_{j,i}).
\end{equation*}
Since $r(n) \ll \xi(n)+2\ell(n)$ and $\varepsilon(n) < \frac{1}{2}$ for $n > n_6$, there exists $n_7>n_6$ such that for $n>n_7$,
$r(n)^u < \frac{2^{d-2}c_Q}{L^d}(\xi(n)+2\ell(n))^u(1-\varepsilon(n))$.
Therefore,
\begin{equation*}
    \varepsilon(n)^2r(n)^d\tau(n)^d \leq \mu(C_{j,i}),
\end{equation*}
which shows \condref{cond:C3}.
\end{proof}

\begin{sublemma}
\label{lem: Verify U1}
    Condition \condref{cond:U1} holds.
\end{sublemma}
\begin{proof}
    For a fixed box $C_{j,i}$, recall that \condref{cond:C2} gives,
\begin{equation}
\label{eq:Dhatbig}
    \mu_{C_{j,i}}(h_{z_{j,i}}(\partial_{\ell(n)}\hat C_{j,i})) \leq 2\varepsilon(n).
\end{equation}
Recalling that $C_{j,i} \subset B_{j,i}$ and $i \in I_2(n,j)$ defined in \cref{eq:I2def} and using \eqref{eq:Cbig3}, we obtain
\begin{equation*}
    \mu(C_{j,i}\cap\mathcal{P}_{\tau(n)}^c)
    \leq \mu(B_{j,i}\cap\mathcal{P}_{\tau(n)}^c)
    \leq \frac{\varepsilon_{\mathcal{P}}(n)}{\varepsilon(n)^2}\mu(B_{j,i})
    \leq \frac{\varepsilon_{\mathcal{P}}(n)}{\varepsilon(n)^2(1-\varepsilon(n))}\mu(C_{j,i}).
\end{equation*}
Since $\varepsilon(n) < \frac{1}{2}$ for $n > n_7$, this translates to 
\begin{equation}
    \label{eq:CcapP}
    \mu_{C_{j,i}}(\mathcal{P}_{\tau(n)}^c)\leq  \frac{2\varepsilon_{\mathcal{P}}(n)}{\varepsilon(n)^2}.
\end{equation}
Since $\varepsilon_{\mathcal{P}}(n)\ll\varepsilon(n)^3$, by \eqref{eq:Dhatbig}, \eqref{eq:CcapP} and inner regularity of $\mu$, there exists $n_8>n_7$ such that for $n>n_8$ we may choose a compact set
\[
Z_i\subset h_{z_{j,i}}(\hat C^-_{j,i})\cap\mathcal P_{\tau(n)}
\quad\text{with}\quad \mu_{C_{j,i}}(Z_i)>1-3\varepsilon(n).
\]
Define
\[
\mathcal W_i=\bigcup_{z\in Z_i}\left(W^u(z)\cap C_{j,i}\right).
\]
Since the plaques of the unstable foliation vary continuously over the compact set $Z_i$, their union $\mathcal W_i$ is measurable and they form a measurable partition of it.
Moreover,
\begin{equation}
\label{eq:Wcomplementsmall}
\mu_{C_{j,i}}(\mathcal W_i^c)\leq\mu_{C_{j,i}}(Z_i^c)<3\varepsilon(n),
\end{equation}
which shows \cref{cond:U1}.
\end{proof}
We now relabel the indexing set to simply $I(n)$.

\begin{sublemma}
    \label{lem: Verify U2}
    Condition \condref{cond:U2} holds.
\end{sublemma}
\begin{proof}
Fix $z\in Z_i$ as in Sublemma \ref{lem: Verify U1}. By the unstable manifold theorem \ref{thm: Unstable Manifold Theorem}, the graph of $W^u(z)$ in $h_z$ is tangent to $\mathbb R^u\times\{0\}$ at the origin and its derivative is uniformly $\alpha_3$-H\"older. Since $z,z_i\in B_i$, \condref{cond:B5} and Lemma \ref{Lem: LyapCharts}\condref{cond: LyapCharts2} give $d(z,z_i)\leq C\xi(n)/\tau(n)$. Thus \eqref{eqn: Ratio Bound by Min} allows us to apply Proposition \ref{prop: Unstables Horizontal in nearby charts} in $h_{z_i}$, and \eqref{eq:cjibdd} and \eqref{eqn: Size Scale} place $\widehat C_i$ inside $B_{\tau(n)/2,\tau(n)/2}(0)$. Writing $h_{z_i}^{-1}(z)=(a,b)$, the unstable coordinate $a$ is within $2\xi(n)$ of every point of $B^u_{\xi(n)}(c_i^u)$, so by \eqref{eqn: Needed for Density Ratio Bound} the slope over this entire base is at most
\[
\|D_v\eta^u_{z_i,z}\|\leq C\left(|v-a|^{\alpha_3}+\tau(n)^{-c_2}d(z_i,z)^{\alpha_2}\right)
 \leq C\left(\xi(n)^{\alpha_3}
       +\frac{\xi(n)^{\alpha_2}}{\tau(n)^{c_2+\alpha_2}}\right)
 =o\bigl(\tau(n)^{8d}\bigr).
\]
The center-stable coordinate therefore varies by $|\eta^u_{z_i,z}(v)-b|=|\eta^u_{z_i,z}(v)-\eta^u_{z_i,z}(a)|=o(\xi(n)\tau(n)^{8d})=o(\ell(n))$ by \eqref{eqn: Exact Ratio}. Since $z$ lies in the inner box $h_{z_i}(\hat C_i^-)$, the graph stays inside $C_i$ over the whole base. Hence $W^u(z)\cap C_i$ satisfies \condref{cond:U2} with slope at most $\tau(n)^3$ for sufficiently large $n$. This graph is connected and relatively closed in $C_i$ and open in its global unstable leaf, so it is a connected component of the intersection of that leaf with $C_i$.
By compactness of $Z_i$ and continuous dependence of local unstable manifolds on Pesin sets, $\mathcal W_i$ is relatively closed in $C_i$ and projection along these graphs onto $\{u=c_i^u\}$ in the chart $h_{z_i}$ is continuous. Its fibers therefore form a measurable partition.
\end{proof}
\end{proof}

\section{Construction of fake center stable manifolds}
\label{sec: Construction of fake center stable manifolds}
The goal of this section is to construct fake center-stable foliations and complete the proof of Theorem \ref{thm: Good Boxes}. The construction closely follows section 4 of \cite{ExpMixSRB} while carefully tracking estimates.
Throughout this section, we assume that $\mu$ is an ergodic SRB measure. Consider the two pairs of sequences $(\xi(n),r(n),\ell(n),\varepsilon(n))$ and $(\bar\xi(n),\bar r(n),\bar\ell(n),\bar\varepsilon(n))$ defined in Section \ref{sec: Parameter Choices}. The construction in Section \ref{sec: Constructing Good Boxes} applies to both choices of parameters (with the same choice of $\tau(n)$ for each) and yields two collections of boxes $\{C_i^{(n)}\}_{i \in I(n)},\{\overline{C}_j^{(n)}\}_{j \in J(n)}$. The  compatibility condition $\xi(n)\ll\bar\ell(n)$ means that the $\overline{C}_j^{(n)}$ boxes are much larger than the $C_i^{(n)}$ boxes.

For $j \in J(n)$ and $y \in \overline{C}_j^{(n)}$, define the $cs$ leaf at $y$ by
\[
\overline{F}_j^{cs}(y) = h_{\bar z_j}\left((h_{\bar z_j}^{-1}(y)+\mathbb{R}^{cs})\cap B_{(\overline{\xi}(n),\overline{r}(n))}(\bar c_j)\right).
\]
The foliation of $\overline{C}_j^{(n)}$ by the leaves $\overline{F}_j^{cs}(y)$ has great absolute continuity properties but there is no control over its future iterates.
For $x \in C_i^{(n)}$ such that $f^nx \in \overline{C}_j^{(n)}$ for some $j \in J(n)$, we define
\[
F^{cs,n}_i(x) = \text{connected component of} \ f^{-n}\left(\overline{F}^{cs}_j(f^nx)\right)\cap C_i^{(n)} \ \text{containing} \ x.
\]
Not every choice of $x$ will result in a leaf with the desired properties.
We therefore find open sets $\mathcal{F}_i^{(n)}$ inside of $C_i^{(n)}$ from which we can choose $x$ to satisfy the properties.  

For $i \in I(n)$, decompose the following intersection into its connected components
\begin{equation}
    \label{eqn:connectedcomponents}
    \bigcup_{j \in J(n)}C_i^{(n)} \cap f^{-n}\overline{C}_j^{(n)} = \bigsqcup_{l \in L(i,n)} G_l^{(n)}.
\end{equation}

The next proposition says that, upon discarding badly behaved components $G_l^{(n)}$ and boxes in $\{C_i^{(n)}\}_{i \in I(n)}$ which are not well covered by the good components, we have our desired fake center-stable foliated region $\mathcal{F}_i^{(n)}$.

\begin{proposition}
\label{prop: Fake Foliations}
There exist $I'(n) \subset I(n)$ and $L'(i,n) \subset L(i,n)$ for $i \in I'(n)$ such that the collection $\{C_i^{(n)}\}_{i \in I'(n)}$ and the open sets defined by
\begin{equation*}
    \mathcal{F}_i^{(n)}=\bigsqcup_{l \in L'(i,n)} G_l^{(n)},
\end{equation*}
satisfy the conclusions of Theorem \ref{thm: Good Boxes}.
\end{proposition}

\begin{proof}
    We first define what it means for a component to be ``bad." For $j \in J(n)$, denote the inner part of the box $\overline{C}_j$ by
    \begin{equation*}
        \overline{C}_j' = h_{\overline{z}_j}\left(B_{(\overline{\xi}(n)-\overline{\ell}(n),\overline{r}(n)-\overline{\ell}(n))}(\overline{c}_j)\right).
    \end{equation*}
    By \condref{cond:C2} of \cref{thm: Good Boxes},
    \begin{equation*}
        (1-2\bar\varepsilon(n))\mu\left(\overline{C}_j\right) \leq \mu\left(\overline{C}_j'\right).
    \end{equation*}
    Combining it with \eqref{eqn: Better C1}, we get
    \begin{equation}
    \label{eq:measureCprime}
        1-9\bar\varepsilon(n)\leq (1-2\bar\varepsilon(n))(1-7\bar\varepsilon(n)) \leq \mu\left(\bigcup_{j \in J(n)}\overline{C}_j'\right).
    \end{equation}
    Define the following bad set by
    \begin{equation*}
        H(n) = \mathcal{P}_{\tau(n)}^c \cup f^{-n}\mathcal{P}_{\tau(n)}^c \cup f^{-n}\left(\bigcup_{j \in J(n)} \overline{C}_j'\right)^c.
    \end{equation*}
    It follows from the hypothesis and \cref{eq:measureCprime} that
    \begin{equation}
        \label{eq:measureH}
        \mu(H(n)) \leq
        2\varepsilon_{\mathcal{P}}(n) + 9 \bar\varepsilon(n).
    \end{equation}
    In the next step, we will take subsets $I(n)$ where the remaining boxes will have nice properties with respect to the vertical foliation $\mathcal{F}_i^{(n)}$ and will still cover a large portion of the space.

    Combining \eqref{eqn: Better C1} with \condref{cond:U1} gives us
    \begin{equation*}
        \sum_{i \in I(n)} \mu(\mathcal{W}_i) 
        \geq (1-3\varepsilon(n))\sum_{i \in I(n)}\mu(C_i)
        \geq (1-3\varepsilon(n))(1-7\varepsilon(n)) \geq 1 - 10\varepsilon(n)
    \end{equation*}

Let
\begin{equation}
    \label{eq:Iprime}
    I'(n) = \{ i \in I(n) \ | \ \mu_{\mathcal{W}_i}(H(n)) \leq \varepsilon(n)^2 \}
\end{equation}
We apply \cref{lem:partitiongood} taking $A = H(n)$ and $B = \{\mathcal{W}_i\}_{i \in I(n)}$ to get
\begin{equation}
\label{eqn: Unstables Still Big}
    1 - 10\varepsilon(n) - \frac{2\varepsilon_{\mathcal{P}}(n)+9\bar\varepsilon(n)}{\varepsilon(n)^2}
    \leq  \mu\left(\bigcup_{i \in I'(n)} \mathcal{W}_i\right).
\end{equation}
Since $\varepsilon_{\mathcal{P}}(n)\ll\varepsilon(n)^3$ and $\bar\varepsilon(n)=\varepsilon(n)^4$, we have the lower bound
\begin{equation}
\label{eqn: Unstables Still Big2}
    1-100\varepsilon(n)<1 -  12\varepsilon(n)-9\varepsilon(n)^2
    \leq  \mu\left(\bigcup_{i \in I'(n)} \mathcal{W}_i\right).
\end{equation}
Let
\[
\varepsilon_1(n):=\tau(n)^{2u}\varepsilon(n)^2,
\]
where $u=\dim E^u$. For each $i\in I'(n)$, set
\begin{equation}\label{eqn: Good interior points}
K_i^{(n)}
:=
\mathcal{W}_i\cap H(n)^c\cap
h_{z_i}\!\left(
B_{((1-\varepsilon_1(n))\xi(n),\,r(n))}(c_i)
\right).
\end{equation}
For the connected components $G_l^{(n)}$ indexed by $L(i,n)$ in
\eqref{eqn:connectedcomponents}, define
\begin{equation}\label{eq:selection}
L'(i,n)
:=\{l\in L(i,n):G_l^{(n)}\cap K_i^{(n)}\ne\varnothing\},
\qquad
\mathcal{F}_i^{(n)}:=\bigsqcup_{l\in L'(i,n)}G_l^{(n)}.
\end{equation}
Intuitively, $\mathcal{F}_i^{(n)}$ are those sets $G_l^{(n)}$, which intersect an unstable manifold in $C_i^{(n)}$ not too close to the $u$-boundary, and contains points which are not in the bad set $H(n)$.

\begin{sublemma}
    The collection of boxes $\{C_i^{(n)}\}_{I'(n)}$ still satisfies \condref{cond:C1}-\condref{cond:C3} and \condref{cond:U1}-\condref{cond:U2}.
\end{sublemma}
\begin{proof}
    Note that since the collection $\{C_i^{(n)}\}_{I'(n)}$ is obtained by deleting boxes in $\{C_i^{(n)}\}_{I(n)}$, properties \condref{cond:C2}-\condref{cond:C3} and \condref{cond:U1}-\condref{cond:U2} still hold, since these depend only on individual $C_i^{(n)}$. Therefore it remains to prove \condref{cond:C1}. However, this simply follows from \eqref{eqn: Unstables Still Big2}:
    \begin{equation*}1-100\varepsilon(n)<\mu\left(\bigcup_{i\in I'(n)}\mathcal{W}_i\right)\leq\mu\left(\bigcup_{i\in I'(n)}C_i^{(n)}\right).
    \end{equation*}
\end{proof}

\begin{sublemma}
\label{lem: Verify F1}
    Condition \condref{cond:F1} holds.
\end{sublemma}
\begin{proof}
        By the definition of $H(n)$, for every $x\in K_i^{(n)}$, we have $f^n(x)\in \overline{C}_j'$ for some $j\in J(n)$.
        Thus every point $x\in K_i^{(n)}$ belongs to a component
        $G_l^{(n)}$ in \eqref{eqn:connectedcomponents} and, by definition of $K_i^{(n)}$, that component is retained by
        \eqref{eq:selection}. Hence $K_i^{(n)}\subset \mathcal{F}_i^{(n)}$ and it therefore suffices to establish a lower bound on $\mu_{C_i^{(n)}}(K_i^{(n)})$.

        Fix $i\in I'(n)$ and take $n$ sufficiently large. By \condref{cond:U2}, for every $x\in \mathcal{W}_i$, the unstable manifold $W_i(x)$ is $\tau(n)^3$-mostly horizontal in the $h_{z_i}$ chart; in particular, $h_{z_i}^{-1}(W_i(x))$ is the graph of a $C^1$ function $\eta_{i,x}\colon B_{\xi(n)}^u(c_i^u)\to B^{cs}_{r(n)}(c^{cs})$, with slope at most $1$.

        Letting $\mu_{W_i(x)}$ denote the conditional measure of $\mu$ on $W_i(x)$, recall from Section \ref{sec: Conditional Measures} that $\mu_{W_i(x)}$ has a H\"older continuous density $\rho_x$ with respect to the induced Lebesgue measure on $W_i(x)$ which by \eqref{eqn: Conditional Density Distortion} satisfies 
        \begin{equation}
        \label{eqn: Density Distortion}
            \frac{\operatorname*{ess\,sup}_{W_i(x)}\rho_x}
     {\operatorname*{ess\,inf}_{W_i(x)}\rho_x}\le D_0,
        \end{equation}
        where $D_0$ is independent of $n$, $i$, and $x\in\mathcal{W}_i$.
        Indeed, since $\diam(W_i(x))\leq C\tau(n)^{-1}\xi(n)\ll\tau(n)^2$, \eqref{eqn: Density Distortion} follows from \eqref{eqn: Conditional Density Distortion} and \eqref{eqn: Needed for Density Ratio Bound}.
        Note that restriction and normalization do not change this density ratio.

Let $S_i^{(n)}$ be the removed horizontal strip:
\[
S_i^{(n)}
:=C_i^{(n)}\setminus
h_{z_i}\!\left(
B_{((1-\varepsilon_1(n))\xi(n),\,r(n))}(c_i)
\right).
\]
For such a plaque $W_i(x)$, write its parametrization as
\[
\Phi(v)=h_{z_i}(v,\eta_{i,x}(v)),
\qquad v\in B_{\xi(n)}^u(c_i^u),
\qquad \|D\eta_{i,x}\|\le1.
\]
The bound $\|Dh_{z_i}^{\pm1}\|\le\tau(n)^{-1}$ implies
\[
\tau(n)|w|\le |D\Phi(v)w|
\le\sqrt2\,\tau(n)^{-1}|w|.
\]

Taking the determinant of $D\Phi(v)$ above, its $u$-dimensional volume Jacobian satisfies
\[
\tau(n)^u\le\text{Jac}_u\Phi(v)
\le2^{u/2}\tau(n)^{-u}.
\]
In Lyapunov coordinates, the strip $S_i^{(n)}$ corresponds to the annulus
$B_{\xi(n)}^u(c_i^u)\setminus
B_{(1-\varepsilon_1(n))\xi(n)}^u(c_i^u)$.

Using the density-ratio bound and the ratio of the Jacobian bounds gives
\begin{align*}
\mu_{W_i(x)}(S_i^{(n)})
&\le D_0\,2^{u/2}\tau(n)^{-2u}
       \bigl[1-(1-\varepsilon_1(n))^u\bigr]\\
&\le D_0\,2^{u/2}u\,\tau(n)^{-2u}\varepsilon_1(n)
\le C\varepsilon(n)^2.
\end{align*}
Disintegrating $\mu_{\mathcal{W}_i}$ over its unstable leaves therefore yields
\begin{equation}\label{eq:strip}
\mu_{\mathcal{W}_i}(S_i^{(n)})\le C\varepsilon(n)^2
\qquad(i\in I'(n)).
\end{equation}
Since $\mu_{\mathcal W_i}(H(n))\le\varepsilon(n)^2$, the definition of $K_i^{(n)}$ and \eqref{eq:strip} imply
\[
\mu_{\mathcal W_i}(K_i^{(n)})
\ge1-(1+C)\varepsilon(n)^2.
\]
Condition \condref{cond:U1} now gives
\[
\mu_{C_i^{(n)}}(K_i^{(n)})
=\mu_{C_i^{(n)}}(\mathcal W_i)\mu_{\mathcal W_i}(K_i^{(n)})
\ge(1-3\varepsilon(n))
       \bigl(1-(1+C)\varepsilon(n)^2\bigr).
\]
Using the observation $K_i^{(n)}\subset\mathcal{F}_i^{(n)}$, we have
\begin{equation}\label{eq:coverage}
\mu_{C_i^{(n)}}(\mathcal{F}_i^{(n)})
\ge (1-3\varepsilon(n))
       \bigl(1-(1+C)\varepsilon(n)^2\bigr)
>1-4\varepsilon(n)
\end{equation}
for all sufficiently large $n$. 
This is precisely \condref{cond:F1}.
\end{proof}

\begin{sublemma}
\label{lem: Verify F2}
    Condition \condref{cond:F2} holds.
\end{sublemma}
\begin{proof}
Fix $i\in I'(n)$ and $l\in L'(i,n)$, and choose a reference point
\[
w\in G_l^{(n)}\cap K_i^{(n)}.
\]
Let $\bar C_j^{(n)}$, $j\in J(n)$, be the box with
$G_l^{(n)}\subset C_i^{(n)}\cap f^{-n}\bar C_j^{(n)}$.
Since $w\notin H(n)$, both $w$ and $f^n(w)$ belong to $\mathcal P_{\tau(n)}$.

Setting $w_m=f^m(w)$, the tempering estimate \eqref{eqn: SlowExp}, applied from both endpoints, gives
\begin{equation}
\label{eq:two-ended-radius}
\mathfrak{r}_\delta(w_m)\ge\tau(n) e^{-\delta\min\{m,n-m\}} =:\tau_m,
\qquad 0\le m\le n.
\end{equation}
We use the backward graph transform and slow-growth estimates of \cite[Lemmas 2.17-2.20]{ExpMixSRB}, for the globally extended Lyapunov maps used in the unstable manifold construction. 
For $\delta$ sufficiently small, set
\[
A_\delta=\frac{3\delta}{1-e^{-\lambda+\sqrt{\delta}}}<1,
\]
and take $\lambda>2\sqrt\delta$ and $\delta<1$.
The backward graph transform preserves the class of global
center-stable graphs of slope at most $A_\delta$ by \cite[Lemma 2.17]{ExpMixSRB}, since
$e^{-\lambda+\sqrt{\delta}}A_\delta+2\delta\leq A_\delta$.
Moreover, by \cite[Lemma 2.19]{ExpMixSRB}, on these graphs we have
\begin{equation}
\label{eqn:slow-growth in Charts}
|\widetilde f_{w_m}(v)-\widetilde f_{w_m}(v')|
\le e^{\sqrt\delta}|v-v'|,
\end{equation}
for any $v,v'$ in the same such fake center-stable leaf.
We first suppose that
\begin{equation}
    \label{eqn: Containment of Center Stables under iteration}
    f^m(G_l^{(n)})\subset h_{w_m}(B_{\tau_m/2}(0)),\ \text{for every}\  0\le m\le n,
\end{equation}
which implies that the behavior of points in $h_w^{-1}(G_l^{(n)})$ under $\tilde{f}$ corresponds to the behavior of points in $G_l^{(n)}$ under the actual dynamics $f$.
We will later verify \eqref{eqn: Containment of Center Stables under iteration}.

Let $x\in G_l^{(n)}$, $y\in F_i^{cs,n}(x)$ and define $\hat x:=h_w^{-1}(x)$, $\hat y:=h_w^{-1}(y)$, so that $f(x)=h_{f(w)}(\tilde{f}_w(\hat x))$ and $f(y)=h_{f(w)}(\tilde{f}_w(\hat y))$. 
Let $\hat x_m=h_{w_m}^{-1}(f^m(x))$, $\hat y_m=h_{w_m}^{-1}(f^m(y))$. Assumption \eqref{eqn: Containment of Center Stables under iteration} ensures that $\hat x_m$ and $\hat y_m$ are well-defined and satisfy $\hat x_{j+1}=\tilde f_{w_j}(\hat x_j)$, $\hat y_{j+1}=\tilde f_{w_j}(\hat y_j)$, $0\leq j<m$. 

Since $w_n,\bar z_j\in\bar B_j^{(n)}$, we have
$d(w_n,\bar z_j)\le C\tau(n)^{-1}\bar\xi(n)$.
With the charts chosen as in \condref{cond:L2},
Lemma \ref{lem: changecoordinates} and
\eqref{eqn: Ratio Bound by Min} give
\[
\|D(h_{w_n}^{-1}\circ h_{\bar z_j})-\mathrm{Id}\|
\le C\tau(n)^{-c_2-\alpha_2}\bar\xi(n)^{\alpha_2}=o(1).
\]
Hence, for sufficiently large $n$, any two points on the same vertical fiber of $\bar C_j^{(n)}$ lie on a common affine center-stable graph of slope at most $A_\delta$ in the $h_{w_n}$ chart.
By the backward graph transform and \eqref{eqn: Containment of Center Stables under iteration}, \eqref{eqn:slow-growth in Charts} therefore applies and, iterating it, we get 
\begin{equation*}
    |\hat x_m-\hat y_m|\leq e^{\sqrt\delta\cdot m}|\hat x-\hat y|.
\end{equation*}
Together with the bound $\mathrm{Lip}(h_{w_m})\leq \tau(n)^{-1}e^{\delta m}$, we have
\begin{align*}
    d(f^m(x),f^m(y))&\leq \mathrm{Lip}(h_{w_m})|\hat x_m-\hat y_m|\\
    &\leq  \mathrm{Lip}(h_{w_m})e^{\sqrt{\delta}\cdot m}|\hat x-\hat y|\\
    &\leq \mathrm{Lip}(h_{w_m})e^{\sqrt{\delta}\cdot m}\mathrm{Lip}(h_w^{-1})d(x,y)\\
    &\leq \tau(n)^{-2}e^{(\delta+\sqrt\delta)m}d(x,y)\leq\tau(n)^{-2}e^{2\sqrt\delta\cdot m}d(x,y).
\end{align*}

It remains to prove \eqref{eqn: Containment of Center Stables under iteration}.
Let
\[
D:=G_l^{(n)}\cap
\bigcap_{m=0}^n f^{-m}\left(h_{w_m}(B_{\tau_m/2}(0))\right).
\]
We will prove that $D=G_l^{(n)}$.
Since $D$ is relatively open in $G_l^{(n)}$ and contains $w$,
by connectedness of $G_l^{(n)}$, it suffices to show that $D$
is relatively closed in $G_l^{(n)}$.

Fix $x\in\overline{D}\cap G_l^{(n)}$. By continuity and
\eqref{eq:two-ended-radius}, the coordinates
\[
v_j=(v_j^u,v_j^{cs}):=h_{w_j}^{-1}(f^jx),
\qquad 0\le j\le n,
\]
are well-defined and satisfy $|v_j|\le\tau_j/2$.
In particular, $v_{j+1}=\widetilde f_{w_j}(v_j)$ for
$0\leq j<n$.
Since $\widetilde f_{w_j}(0)=0$, by Lemma \ref{Lem: LyapCharts}
\condref{cond: LyapCharts5}, we have
\[
|\widetilde f_{w_j}(v_j)-D_0\widetilde f_{w_j}v_j|
\le\delta|v_j|.
\]
Since $D_0\widetilde f_{w_j}$ preserves the splitting,
by Lemma \ref{Lem: LyapCharts}\condref{cond: LyapCharts4},
\begin{align*}
|v_{j+1}^u|
&\ge |D_0\widetilde f_{w_j}v_j^u|-\delta|v_j|\\
&\ge e^{\lambda-\delta}|v_j^u|-\delta|v_j|,\\
|v_{j+1}^{cs}|
&\le |D_0\widetilde f_{w_j}v_j^{cs}|+\delta|v_j|\\
&\le e^\delta|v_j^{cs}|+\delta|v_j|.
\end{align*}
Since $\delta$ is sufficiently small,
\[
e^{\lambda-\delta}-\sqrt{2}\delta
\ge e^{\lambda-\sqrt{\delta}}
>e^{\sqrt{\delta}}
\ge e^\delta+\sqrt{2}\delta.
\]
It follows that the cone
\[
\mathcal{C}^u
:=\{v=(v^u,v^{cs})\in\mathbb{R}^d:
|v^u|\ge|v^{cs}|\}
\]
is forward invariant. 
Indeed, if $v_j\in\mathcal{C}^u$, then
$|v_j^{cs}|\le |v_j^u|$ and $|v_j|\le\sqrt{2}|v_j^u|$.
Hence,
\begin{align*}
|v_{j+1}^u|
&\ge (e^{\lambda-\delta}-\sqrt{2}\delta)|v_j^u|\\
&\ge (e^\delta+\sqrt{2}\delta)|v_j^u|\\
&\ge e^\delta|v_j^{cs}|+\delta|v_j|\\
&\ge |v_{j+1}^{cs}|,
\end{align*}
and therefore $v_{j+1}\in\mathcal{C}^u$.

Fix $0\le m\le n$. If $v_m\in\mathcal{C}^u$, then
$v_j\in\mathcal{C}^u$ for every $m\le j\le n$, and hence
\[
|v_{j+1}^u|
\ge(e^{\lambda-\delta}-\sqrt{2}\delta)|v_j^u|
\ge e^{\lambda-\sqrt{\delta}}|v_j^u|.
\]
Consequently,
\[
|v_m|\le\sqrt{2}|v_m^u|
\le\sqrt{2}e^{-(\lambda-\sqrt{\delta})(n-m)}|v_n|.
\]
On the other hand, if $v_m\notin\mathcal{C}^u$, then
$v_j\notin\mathcal{C}^u$ for every $0\le j\le m$, and hence
\[
|v_{j+1}^{cs}|
\le(e^\delta+\sqrt{2}\delta)|v_j^{cs}|
\le e^{\sqrt{\delta}}|v_j^{cs}|.
\]
Consequently,
\[
|v_m|\le\sqrt{2}|v_m^{cs}|
\le\sqrt{2}e^{\sqrt{\delta}m}|v_0|.
\]
Combining both cases, we obtain
\begin{equation}\label{eq:F2 Intermediate Growth}
|v_m|\le C\left(e^{\sqrt\delta m}|v_0|
+e^{-(\lambda-\sqrt\delta)(n-m)}|v_n|\right),
\qquad 0\le m\le n.
\end{equation}

The source and target box diameters and Lemma
\ref{Lem: LyapCharts}\condref{cond: LyapCharts2} give
$|v_0|\le C\tau(n)^{-2}\xi(n)$ and
$|v_n|\le C\tau(n)^{-2}\bar\xi(n)$.
Hence, by \eqref{eq:two-ended-radius} and
\eqref{eq:F2 Intermediate Growth}, using
$\delta<\sqrt{\delta}<\lambda-\sqrt{\delta}$, we obtain
\begin{equation}\label{eq:F2 Diam}
\frac{|v_m|}{\tau_m}
\le C\tau(n)^{-3}
\left(e^{\sqrt\delta n}\xi(n)+\bar\xi(n)\right)=o(1).
\end{equation}
The last step uses
$e^{2\sqrt\delta n}\xi(n)\ll\bar\xi(n)^{1+\alpha_0}$
and $\bar\xi(n)\ll\tau(n)^4$.
Thus, for sufficiently large $n$, $|v_m|<\tau_m/2$
for every $0\le m\le n$, and therefore $x\in D$.
This proves that $D$ is relatively closed in $G_l^{(n)}$,
completing the proof of
\eqref{eqn: Containment of Center Stables under iteration}.
\end{proof}

\begin{sublemma}
\label{lem: Verify F3}
    Condition \condref{cond:F3} holds.
\end{sublemma}
\begin{proof}
     Let $W_1,W_2$ be any two $\tau(n)^3$-mostly horizontal submanifolds of $C_i^{(n)}$ in the chart $h_{z_i}$. Thus for $k=1,2$ there is a $C^1$ function $\eta_k$ such that
\[
 h_{z_i}^{-1}(W_k)=\operatorname{graph}(\eta_k),\qquad
 \eta_k\colon B_{\xi(n)}^u(c_i^u)\to B_{r(n)}^{cs}(c_i^{cs}),
 \qquad \|D\eta_k\|_{C^0}\le \tau(n)^3.
\]
As in the proof of \condref{cond:F2}, fix a component $G_l^{(n)}$ of $\mathcal{F}_i^{(n)}$, choose $w\in G_l^{(n)}\cap K_i^{(n)}$ and write $w_m=f^m w$. Let $j\in J(n)$ be the unique index such that $f^n(G_l^{(n)})\subset\overline C_j^{(n)}$.
We follow the argument of \cite[Section~4]{ExpMixSRB}. We begin by comparing the charts of $C_i^{(n)}$ and $\overline C_j^{(n)}$ with the Lyapunov charts at $w$ and $w_n$, respectively.

Using the indexing of $C_i^{(n)}$ for the boxes $B_i^{(n)}$ constructed in Section \ref{sec: Constructing Boxes B}, we have $w\in C_i^{(n)}\subset B_i^{(n)}$ and $z_i\in B_i^{(n)}$. Hence $d(w,z_i)\le\diam(B_i^{(n)})\le C\tau(n)^{-1}\xi(n)$.
The change from the chart of $C_i^{(n)}$ to the chart at $w$ is
\[
  h_w^{-1}\circ h_{z_i}\colon
  h_{z_i}^{-1}(C_i^{(n)})\longrightarrow h_w^{-1}(C_i^{(n)}).
\]
By Lemma~\ref{lem: changecoordinates},
\[
  \bigl\|D(h_w^{-1}\circ h_{z_i})-I\bigr\|
  \le C\tau(n)^{-c_2}d(w,z_i)^{\alpha_2}
  \le C\tau(n)^{-c_2-\alpha_2}\xi(n)^{\alpha_2}.
\]
The change from the chart of $\overline C_j^{(n)}$ to the chart at $w_n$ is
\[
  h_{w_n}^{-1}\circ h_{\overline z_j}\colon
  h_{\overline z_j}^{-1}(\overline C_j^{(n)})
  \longrightarrow h_{w_n}^{-1}(\overline C_j^{(n)}).
\]
Using $w_n,\overline z_j\in\overline B_j^{(n)}$ as in \condref{cond:F2}, the same lemma gives
\[
  \bigl\|D(h_{w_n}^{-1}\circ h_{\overline z_j})-I\bigr\|
  \le C\tau(n)^{-c_2}d(w_n,\overline z_j)^{\alpha_2}
  \le C\tau(n)^{-c_2-\alpha_2}\overline{\xi}(n)^{\alpha_2}.
\]

\emph{Domain of the holonomy.}
We first verify that the holonomy $\pi_{W_1,W_2}^{cs}$ is well defined
on $W_1\cap G_l^{(n)}$. To do so, we show that the pullback of each
vertical leaf in $\overline C_j^{(n)}$ fully crosses $C_i^{(n)}$
in the center-stable direction. We then show that each such leaf
meets $W_1$ and $W_2$ exactly once.

For the full crossing we use
\begin{equation}\label{eq:crossing-rates}
  \begin{aligned}
    r(n)+e^{-(\lambda-\sqrt\delta)n}\tau(n)^{-2}\overline{\xi}(n)
      &\ll \varepsilon_1(n)\xi(n),\\
    \overline{\xi}(n)^{1+\alpha_3}&\ll\overline{\ell}(n).
  \end{aligned}
\end{equation}
In the chart of $\overline C_j^{(n)}$ the unstable manifold through $w_n$ is a graph over the unstable base. By the unstable manifold theorem and the estimate for $h_{\bar z_j}^{-1}\circ h_{w_n}$, its center-stable coordinate varies by at most
\[
  C\bigl(\overline{\xi}(n)^{1+\alpha_3}
      +\tau(n)^{-c_2-\alpha_2}\overline{\xi}(n)^{1+\alpha_2}\bigr)
  =o(\overline{\ell}(n)).
\]
Since $w_n\in\overline C_j'$, this graph meets every
vertical leaf at distance at least $\overline{\ell}(n)/2$ from its center-stable boundary.

For each such intersection $y$, we have $d(y,w_n)\le C\tau(n)^{-1}\bar\xi(n)$. By \eqref{eqn: Backwards Contraction} and Lemma \ref{Lem: LyapCharts}\condref{cond: LyapCharts2},
\[
 |h_{z_i}^{-1}(f^{-n}y)-h_{z_i}^{-1}(w)|
 \le Ce^{-(\lambda-\sqrt\delta)n}\tau(n)^{-3}\bar\xi(n)=o(\ell(n)).
\]
The last step follows from the parameter choices in Section~\ref{sec: Parameter Choices}. In particular, use \eqref{eqn: Choice of delta}, \eqref{eqn: Choice of tau}--\eqref{eqn: Choice of box parameters} and \eqref{eqn: Choice of Barred box parameters}. By \eqref{eqn: Good interior points} and the proof of Sublemma \ref{lem: Verify U2}, the unstable and center-stable boundary margins of $h_{z_i}^{-1}(w)$ are at least $\varepsilon_1(n)\xi(n)$ and $\ell(n)/2$, respectively. Thus the pullback of the entire unstable graph lies in $C_i^{(n)}$ and, being connected and containing $w$, lies in $G_l^{(n)}$.

Fix such a $y$ and put $V=f^{-n}(\bar F_j^{cs}(y))\cap G_l^{(n)}$, so $f^{-n}y\in V$.
The argument following \eqref{eqn: Containment of Center Stables under iteration} applies to every pair of points in $V$. Since $A_\delta<1$, the change from $h_w$ to $h_{z_i}$ gives, for all sufficiently large $n$,
\[
 |u-u'|\le \tfrac{1+A_\delta}{2}|v-v'|,
 \qquad (u,v),(u',v')\in h_{z_i}^{-1}(V).
\]
Thus the center-stable projection is injective. Since $V$ is open in the pullback of the fiber, the same estimate on tangent vectors makes the projection a local diffeomorphism. Hence $h_{z_i}^{-1}(V)$ is a graph $u=\gamma(v)$ over a nonempty open subset of $B^{cs}_{r(n)}(c_i^{cs})$.

We claim that this subset is relatively closed. Comparing $x\in V$ with $f^{-n}y$ in the preceding estimate, then iterating \eqref{eqn:slow-growth in Charts} and applying two chart estimates, we obtain
\begin{align*}
 |\pi^u h_{z_i}^{-1}(x)-\pi^u h_{z_i}^{-1}(w)|
 &\le Cr(n)+o(\ell(n))=o(\varepsilon_1(n)\xi(n)),\\
 |h_{\bar z_j}^{-1}(f^nx)-h_{\bar z_j}^{-1}(y)|
 &\le Ce^{\sqrt\delta n}r(n)=o(\bar\ell(n)),
\end{align*}
by \eqref{eq:crossing-rates} and \eqref{eq:scale-compatibility}. If $v_k$ in the domain of $\gamma$ converges to a point of the base, then $\gamma(v_k)$ converges by the Lipschitz bound. The two estimates keep the limit away from the unstable boundary of $C_i^{(n)}$ and its image away from the center-stable boundary of $\overline C_j^{(n)}$.
Since every point of $f^n(V)$ has the same unstable coordinate, the limit lies in $C_i^{(n)}\cap f^{-n}\bar C_j^{(n)}$, in which $G_l^{(n)}$ is relatively closed. Thus the limit belongs to $V$. The domain is therefore the entire connected base, and $V$ is a single fake center-stable leaf.

For $k=1,2$, the map $u\mapsto\gamma(\eta_k(u))$ sends the closed ball of center $c_i^u$ and radius $(1-\varepsilon_1(n)/4)\xi(n)$ into itself and has Lipschitz constant at most $\tau(n)^3<1$.
Its unique fixed point gives the intersection. Transversality then gives a $C^1$ holonomy on $W_1\cap G_l^{(n)}$.

\emph{Jacobian of the holonomy.}
Now that the holonomy is well defined, we estimate its Jacobian.
At time $n$ the holonomy is vertical projection in the chart of
$\overline C_j^{(n)}$. To compare the two Jacobians, we follow the
tangent spaces of $W_1$ and $W_2$ along the orbits of corresponding points.

Fix $x\in W_1\cap G_l^{(n)}$ and let $y=\pi_{W_1,W_2}^{cs}(x)$.
For $0\le m\le n$, write the Lyapunov coordinates of $f^m x$ and $f^m y$ as
\[
  x_m=h_{w_m}^{-1}(f^m x),\qquad y_m=h_{w_m}^{-1}(f^m y).
\]
In the chart at $w$ write the two tangent spaces as
\[
  T_{x_0}(h_w^{-1}(W_1))=\operatorname{graph}(L_1),\qquad
  T_{y_0}(h_w^{-1}(W_2))=\operatorname{graph}(L_2).
\]
Since $W_1,W_2$ have slope at most $\tau(n)^3$ in the chart of $C_i^{(n)}$, the estimate for $h_w^{-1}\circ h_{z_i}$ gives
\[
  \|L_1\|+\|L_2\|
  \le C\bigl(\tau(n)^3+\tau(n)^{-c_2-\alpha_2}\xi(n)^{\alpha_2}\bigr).
\]
Let $\pi_m$ be the holonomy between $h_{w_m}^{-1}(f^m(W_1\cap G_l^{(n)}))$ and $h_{w_m}^{-1}(f^m(W_2\cap G_l^{(n)}))$ along the images of the fake center-stable leaves. The map
\[
 \widetilde f_w^{(n)}
 =\widetilde f_{w_{n-1}}\circ\cdots\circ\widetilde f_{w_0}
\]
sends the fake center-stable leaves at time zero to the corresponding leaves at time $n$.
Thus $\pi_n\circ\widetilde f_w^{(n)}=\widetilde f_w^{(n)}\circ\pi_0$
on $h_w^{-1}(W_1\cap G_l^{(n)})$. By the chain rule,
\[
  \operatorname{Jac}_{x_0}(\pi_0)
  =\operatorname{Jac}_{x_n}(\pi_n)
   \frac{\operatorname{Jac}_{x_0}
     \bigl(\widetilde f_w^{(n)}|_{h_w^{-1}(W_1)}\bigr)}
    {\operatorname{Jac}_{y_0}
     \bigl(\widetilde f_w^{(n)}|_{h_w^{-1}(W_2)}\bigr)}.
\]

We first compare the two Jacobians of the iterated map. We have
\[
  |x_m|+|y_m|\le C\tau(n)^{-2}\overline{\xi}(n),\qquad
  |x_m-y_m|\le C e^{\sqrt\delta m}\tau(n)^{-2}\xi(n).
\]
Indeed, the first bound follows from \eqref{eq:F2 Intermediate Growth}, the endpoint bounds preceding \eqref{eq:F2 Diam} and \eqref{eq:scale-compatibility}. The second follows by iterating \eqref{eqn:slow-growth in Charts}.
Let $0<\alpha_4\leq\alpha_2$ be sufficiently small that the conclusions of \cite[Lemma~A.10]{ExpMix} hold with exponent $\alpha_4$. Applying the distortion estimate in the proof of \cite[Lemma~2.21]{ExpMixSRB} and summing the resulting geometric series, we obtain
\begin{align*}
 &\left|\log
   \frac{\operatorname{Jac}_{x_0}
     \bigl(\widetilde f_w^{(n)}|_{h_w^{-1}(W_1)}\bigr)}
    {\operatorname{Jac}_{y_0}
     \bigl(\widetilde f_w^{(n)}|_{h_w^{-1}(W_2)}\bigr)}
   \right|\\
 &\qquad\le C\left(\|L_1-L_2\|+\sum_{m=0}^{n-1}|x_m-y_m|^{\alpha_4}\right)\\
 &\qquad\le C\left(\tau(n)^3+\tau(n)^{-c_2-\alpha_2}\xi(n)^{\alpha_2}
              +\bigl(\tau(n)^{-2}\overline{\xi}(n)\bigr)^{\alpha_4}\right).
\end{align*}
In the last step we used $e^{\sqrt\delta n}\xi(n)\ll\overline{\xi}(n)$.

It remains to estimate the Jacobian of $\pi_n$. By \cite[Lemma~A.10]{ExpMix}, the forward graph transform keeps both tangent spaces mostly horizontal. In the chart at $w_n$, their slopes are bounded by
\[
 C e^{-(\lambda-\sqrt\delta)n}
 \bigl(\tau(n)^3+\tau(n)^{-c_2-\alpha_2}\xi(n)^{\alpha_2}\bigr)
 +C\bigl(\tau(n)^{-2}\overline{\xi}(n)\bigr)^{\alpha_4},
\]
decreasing ${\alpha_4}$ if necessary. In the chart of $\overline C_j^{(n)}$ write the two tangent spaces as graphs of $\bar L_1,\bar L_2$. The estimate for $h_{w_n}^{-1}\circ h_{\overline z_j}$ and $\xi(n)\ll\overline{\xi}(n)$ give
\[
 \|\bar L_1\|+\|\bar L_2\|\le C\left(\tau(n)^3
  +\tau(n)^{-c_2-\alpha_2}\overline{\xi}(n)^{\alpha_2}
  +\bigl(\tau(n)^{-2}\overline{\xi}(n)\bigr)^{\alpha_4}\right).
\]
In this chart the holonomy preserves the unstable coordinate (since the fake center-stable leaves are exactly vertical), so
\[
 \operatorname{Jac}_{h_{\overline z_j}^{-1}(f^n x)}
 \bigl(h_{\overline z_j}^{-1}\circ h_{w_n}\circ\pi_n
          \circ h_{w_n}^{-1}\circ h_{\overline z_j}\bigr)
 =\frac{\sqrt{\det(I+\bar L_2^*\bar L_2)}}{\sqrt{\det(I+\bar L_1^*\bar L_1)}}.
\]
Changing back to the chart at $w_n$ contributes at most $C\tau(n)^{-c_2-\alpha_2}\overline{\xi}(n)^{\alpha_2}$ to the absolute log-Jacobian. The change $h_w^{-1}\circ h_{z_i}$ has the same bound.

Finally, on either horizontal tangent space in the chart of $C_i^{(n)}$, $h_{z_i}=\exp_{z_i}\circ L_{z_i}$ converts volume in the Lyapunov coordinates to Riemannian volume by the factor
\begin{equation}\label{eq:metric-factor}
 \operatorname{Jac}_u(L_{z_i}|_{\mathbb R^u})
 \left(1+O\bigl(\tau(n)+\tau(n)^{-3}\xi(n)\bigr)\right).
\end{equation}
Indeed, the slope contributes a relative error of order $\tau(n)$ under $L_{z_i}$, and the normal coordinates have norm $O(\tau(n)^{-3}\xi(n))$. The common factor cancels in the ratio. Combining the estimates gives
\begin{align*}
 \left|\log\operatorname{Jac}_x(\pi_{W_1,W_2}^{cs})\right|
 &\le C\left(\tau(n)+\tau(n)^{-3}\xi(n)\right.\\
 &\qquad\left.{}+\tau(n)^{-c_2-\alpha_2}\overline{\xi}(n)^{\alpha_2}
          +\bigl(\tau(n)^{-2}\overline{\xi}(n)\bigr)^{\alpha_4}\right).
\end{align*}
By our choice of parameters in Section \ref{sec: Parameter Choices}, each of the four terms on the right-hand side decays exponentially. Thus, choosing
\[
0<\varepsilon_H<
\min\left\{
\tau,\,
\xi-3\tau,\,
\alpha_2\bar\xi-(c_2+\alpha_2)\tau,\,
\alpha_4(\bar\xi-2\tau)
\right\},
\]
we obtain \condref{cond:F3} for all sufficiently large $n$.
\end{proof}
\begin{sublemma}
\label{lem: Verify M1}
    Condition \condref{cond:M1} holds.
\end{sublemma}
\begin{proof}
       Fix $i\in I'(n)$. The density estimate \eqref{eqn: Conditional Density Distortion} in Section~\ref{sec: Conditional Measures} and the bound
\[
\operatorname{diam}_{W_i(x)}W_i(x)
\le C\tau(n)^{-1}\xi(n)
\]
give, for almost every $x\in\mathcal W_i$,
\[
\frac{d\mu_{W_i(x)}}{dm_{W_i(x)}}
=
\frac{1+O\!\left(\tau(n)^{-(2+\alpha_3)}\xi(n)^{\alpha_3}\right)}
     {m_{W_i(x)}(W_i(x))}.
\]
Here normalization of the conditional measure does not change density ratios.

Moreover, the plaques are full graphs over the same unstable coordinate base.
Integrating \eqref{eq:metric-factor} over this base gives
\[
\frac{m_{W_i(x)}(W_i(x))}{m_{W_i(y)}(W_i(y))}
=1+O\!\left(
\tau(n)+\tau(n)^{-3}\xi(n)
\right)
=1+O(\varepsilon_H(n)).
\]

Fix such a reference plaque $W_i(x)$. By the full-crossing property established in Sublemma \ref{lem: Verify F3}, projection along the fake center-stable leaves restricts on $W_i(y)\cap\mathcal F_i^{(n)}$ to
\[
\pi^{cs}_{W_i(y),W_i(x)}:
W_i(y)\cap\mathcal F_i^{(n)}\longrightarrow W_i(x)\cap\mathcal F_i^{(n)}.
\]
Change of variables, \condref{cond:F3}, and the preceding density and volume comparisons therefore imply, for every bounded measurable
$\psi:W_i(x)\to\mathbb C$,
\begin{align*}
&\int_{W_i(y)\cap\mathcal F_i^{(n)}}
\psi\!\left(\pi^{cs}_{W_i(y),W_i(x)}(z)\right)
\,d\mu_{W_i(y)}(z)\\
&\qquad=
\int_{W_i(x)\cap\mathcal F_i^{(n)}}\psi\,d\mu_{W_i(x)}
+O\!\left(
\|\psi\|_\infty
\left[\varepsilon_H(n)+\tau(n)^{-(2+\alpha_3)}\xi(n)^{\alpha_3}\right]
\right).
\end{align*}
The constants are uniform in the plaques and in $\psi$.

By \condref{cond:U1} and \condref{cond:F1},
\[
\frac{\mu_{C_i^{(n)}}(\mathcal W_i)}
     {\mu_{C_i^{(n)}}(\mathcal F_i^{(n)})}
=1+O(\varepsilon(n)),
\qquad
\mu_{\mathcal F_i^{(n)}}\!\left(\mathcal F_i^{(n)}\setminus\mathcal W_i\right)
\le C\varepsilon(n).
\]
Disintegrating over the unstable plaques in $\mathcal W_i$, and using the definition of the quotient measure $\bar\mu_x=(\pi_x)_*\mu_{\mathcal{F}_i^{(n)}}$, where $\pi_x:\mathcal{F}_i^{(n)}\to\mathcal{F}_i^{(n)}\cap W_i(x)$ is the projection onto $W_i(x)$, we have
\begin{align*}
\int_{W_i(x)\cap\mathcal F_i^{(n)}}\psi\,d\bar\mu_x
&=
\frac{\mu_{C_i^{(n)}}(\mathcal W_i)}
     {\mu_{C_i^{(n)}}(\mathcal F_i^{(n)})}
\int_{W_i(x)\cap\mathcal F_i^{(n)}}\psi\,d\mu_{W_i(x)}
+O\!\left(\|\psi\|_\infty\varepsilon_M(n)\right)\\
&=
\int_{W_i(x)\cap\mathcal F_i^{(n)}}\psi\,d\mu_{W_i(x)}
+O\!\left(\|\psi\|_\infty\varepsilon_M(n)\right),
\end{align*}
where we choose
\[
0<\varepsilon_M<
\min\left\{
\varepsilon,\,
\varepsilon_H,\,
\alpha_3\xi-\left(2\alpha_3+\frac{\alpha_0}{2}\right)\tau
\right\},
\]
so that, for all sufficiently large $n$,
\[
\varepsilon(n)+\varepsilon_H(n)
+\tau(n)^{-\left(2\alpha_3+\frac{\alpha_0}{2}\right)}
\xi(n)^{\alpha_3}
\leq\varepsilon_M(n).
\]
The contribution from $\mathcal F_i^{(n)}\setminus\mathcal W_i$ is bounded using its measure, so no absolute continuity on that exceptional part is required.

Taking $\psi\equiv1$, and using that $\bar\mu_x$ is a probability measure, yields
\[
\mu_{W_i(x)}\!\left(W_i(x)\setminus\mathcal F_i^{(n)}\right)
\le C\varepsilon_M(n).
\]
Adding this missing part for general $\psi$, we obtain
\[
\left|
\int_{W_i(x)\cap\mathcal F_i^{(n)}}\psi\,d\bar\mu_x
-\int_{W_i(x)}\psi\,d\mu_{W_i(x)}
\right|
\le C\|\psi\|_\infty\varepsilon_M(n).
\]
This proves \condref{cond:M1} for almost every $x\in\mathcal W_i$, with the exceptional set
independent of $\psi$.
\end{proof}

\end{proof}

\section{Exponential Mixing implies Exponential Equidistribution}
\label{sec: Exp Mixing Implies ExpEq}

\begin{lemma}
\label{lem: Exp Mixing Implies Exp Equidistribution}
Suppose conditions of \cref{thm: Main Theorem} are satisfied and let $\mathcal{W}(n)$ be as in Theorem \ref{thm: Good Boxes}. There exists $n_0\in\mathbb{N}$, $C_1,\gamma_1>0$ such that, for $n>n_0$, almost every $x \in \mathcal{W}(n)$, and every $\varphi\in \mathrm{Lip}(M)$, denoting $W_n(x)=W_i(x)$, we have
	\begin{equation*}
		\left|\int_{W_n(x)} \varphi \circ f^n\ d\mu_{W_n(x)}
	- \int \varphi\ d\mu \right|
	\leq C_1 \|\varphi\|_{\mathrm{Lip}} e^{-\gamma_1 n}
	\end{equation*}
\end{lemma}
\begin{proof}
Let $\{C_i^{(n)}\}_{i\in I(n)}$ be the collection of boxes constructed in Theorem \ref{thm: Good Boxes}.
Let $x \in \mathcal{W}(n)$ and $\varphi \in \text{Lip}(M)$.
Then $x \in C_i^{(n)}$ for some $i \in I(n)$.
Let $\psi_i^{(n)} \in \text{Lip}(M)$ be an approximation of $\mathbbm{1}_{C_i^{(n)}}$ satisfying  $0 \leq \psi^{(n)}_i \leq \mathbbm{1}_{C_i^{(n)}}$, $\|\psi_i^{(n)}\|_{\mathrm{Lip}} \leq \frac{2}{\tau(n)\ell(n)}$ 
and
\begin{equation}
\label{eqn: Indicator Approx Box}
    \int \psi_i^{(n)}\ d\mu=\mu(C_i^{(n)})+O(\varepsilon(n)\mu(C_i^{(n)}))
\end{equation}
(see Proposition 3.5 of \cite{ExpMixSRB}).
Then,
\begin{equation}\label{approx1}
\begin{aligned}
    \int_{C_i^{(n)}} \varphi \circ f^n d\mu 
	= &  \int\varphi \circ f^n \psi_i^{(n)} d\mu
	+ \int \varphi \circ f^n (\mathbbm{1}_{C_i^{(n)}} - \psi_i^{(n)}) d\mu \\
	=& \int\varphi \circ f^n \psi_i^{(n)} d\mu + O(\|\varphi\|_{\infty}\varepsilon(n)\mu(C_i^{(n)})).
\end{aligned}
\end{equation}
On the other hand, by exponential mixing,
\begin{equation}
\label{eqn: Exp Mixing on Box Approx}
	\int \varphi \circ f^n \psi_i^{(n)} d\mu
	= \int\varphi d\mu \int \psi_i^{(n)} d\mu 
	+ O\left(\frac{\|\varphi\|_{\mathrm{Lip}}}{\tau(n)\ell(n)}e^{-\beta n}\right).
\end{equation}
Substituting \eqref{eqn: Indicator Approx Box} in \eqref{eqn: Exp Mixing on Box Approx},
\begin{equation}\label{byEM}
	\int \varphi \circ f^n \psi_i^{(n)} d\mu 
	= \mu(C_i^{(n)})\int\varphi d\mu 
	+ O(\|\varphi\|_{\infty}\varepsilon(n)\mu(C_i^{(n)}))
	+ O\left(\frac{\|\varphi\|_{\mathrm{Lip}}}{\tau(n)\ell(n)}e^{-\beta n}\right).
\end{equation} 
Combining \eqref{approx1}, \eqref{byEM} and using \condref{cond:C3} of \cref{thm: Good Boxes},
\begin{equation}
\label{intbox}
	\frac{1}{\mu(C_i^{(n)})}\int_{C_i^{(n)}} \varphi \circ f^n d\mu 
	= \int \varphi d\mu
	+ O\left(\frac{\|\varphi\|_{\mathrm{Lip}}}{\varepsilon(n)^2r(n)^{d}\tau(n)^{d+1}\ell(n)}e^{-\beta n}
	+ \|\varphi\|_{\infty}\varepsilon(n)\right).
\end{equation}
On the left hand side of \eqref{intbox}, 
we split the integral into the fake center stable foliated part and the non foliated part, giving us
\begin{equation*}
	\frac{1}{\mu(C_i^{(n)})}\int_{C_i^{(n)}} \varphi \circ f^n d\mu
	= \frac{1}{\mu(C_i^{(n)})}\int_{\mathcal{F}_i^{(n)}} \varphi \circ f^n d\mu 
	+ \frac{1}{\mu(C_i^{(n)})}\int_{C_i^{(n)}\setminus \mathcal{F}_i^{(n)}} \varphi \circ f^n d\mu.
\end{equation*}
By \condref{cond:F1} of \cref{thm: Good Boxes},
\begin{equation*}
	\frac{1}{\mu(C_i^{(n)})}\int_{C_i^{(n)}} \varphi \circ f^n d\mu
	= \frac{1}{\mu(\mathcal{F}_i^{(n)})}\int_{\mathcal{F}_i^{(n)}} \varphi \circ f^n d\mu 
	+ O (\|\varphi\|_{\infty}\varepsilon(n)).
\end{equation*}
Substituting in \eqref{intbox},
\begin{equation}
\label{intfol}
	\frac{1}{\mu(\mathcal{F}_i^{(n)})}\int_{\mathcal{F}_i^{(n)}} \varphi \circ f^n d\mu 
	= \int \varphi d\mu
	+ O\left(\|\varphi\|_{\mathrm{Lip}}\frac{e^{-\beta n}}{\varepsilon(n)^2r(n)^d\tau(n)^{d+1}\ell(n)}
	+ \|\varphi\|_{\infty}\varepsilon(n)\right).
\end{equation}

We now shift our focus to the left hand side of \eqref{intfol}.
Note that it is an integral with respect to the probability measure $\mu_{\mathcal{F}_i^{(n)}}$.
Disintegrating the measure $\mu_{\mathcal{F}_i^{(n)}}$ along the $F_i^{cs,n}$ foliation gives us
\begin{equation}
\label{disintegratecs}
	\frac{1}{\mu(\mathcal{F}_i^{(n)})}
	\int_{\mathcal{F}_i^{(n)}} \varphi \circ f^n d\mu 
	= \int_{W_n(x)\cap \mathcal{F}_i^{(n)}}\int_{F_i^{cs,n}(y)}
	 (\varphi \circ f^n)(z) d\mu_{F_i^{cs,n}(y)}(z)d\bar{\mu}_x(y),
\end{equation}
where $\bar{\mu}_x$ is the quotient measure on $W_n(x)\cap \mathcal{F}_i^{(n)}$.
By \condref{cond:F2} of  \cref{thm: Good Boxes},
for $z \in F_i^{cs,n}(y)$,
\begin{equation*}
	d(f^ny,f^nz) \leq 
	\frac{1}{\tau(n)^2} e^{2\sqrt{\delta} n}d(y,z)
	\leq \frac{2(r(n)+\xi(n))}{\tau(n)^3} e^{2\sqrt{\delta }n},
\end{equation*}
where we used $\text{diam}(C_i^{(n)}) \leq \frac{2(r(n)+\xi(n))}{\tau(n)}$.
In particular, using that $\varphi$ is Lipschitz and $r(n)<\xi(n)$, for $z \in F_i^{cs,n}(y)$,
\begin{equation*}
	\varphi(f^nz) = \varphi(f^ny) 
	+ O\left(\frac{\|\varphi\|_{\mathrm{Lip}}\xi(n)}{\tau(n)^3}e^{2\sqrt{\delta}n}\right).
\end{equation*}
Since $\mu_{F_i^{cs,n}(y)}$ is a probability measure on $F_i^{cs,n}(y)$, we integrate over $F_i^{cs,n}(y)$ to obtain
\begin{equation*}
    \int_{F_i^{cs,n}(y)}\varphi(f^nz) d\mu_{F_i^{cs,n}(y)}(z) = \varphi(f^ny) + O\left(\frac{\|\varphi\|_{\mathrm{Lip}}\xi(n)}{\tau(n)^3}e^{2\sqrt{\delta}n}\right).
\end{equation*}
Substituting in \eqref{disintegratecs} and using that $\bar\mu_x$ is a probability measure, we obtain
\begin{equation*}
	\frac{1}{\mu(\mathcal{F}_i^{(n)})}
	\int_{\mathcal{F}_i^{(n)}} \varphi \circ f^n d\mu 
= \int_{W_n(x)\cap\mathcal{F}_i^{(n)}} (\varphi \circ f^n)(y) d\bar{\mu}_x(y)
+O\left(\frac{\|\varphi\|_{\mathrm{Lip}}\xi(n)}{\tau(n)^3}e^{2\sqrt{\delta}n}\right).
\end{equation*}
Using \condref{cond:M1} of \cref{thm: Good Boxes} in the above equation,
\begin{equation*}
	\frac{1}{\mu(\mathcal{F}_i^{(n)})}
	\int_{\mathcal{F}_i^{(n)}} \varphi \circ f^n d\mu 
= \int_{W_n(x)} (\varphi \circ f^n)(y) d\mu_{W_n(x)}(y)
+O\left(\|\varphi\|_{\mathrm{Lip}}\frac{\xi(n)}{\tau(n)^3}e^{2\sqrt{\delta}n}
+ \|\varphi\|_{\infty}\varepsilon_M(n)\right).
\end{equation*}
Substituting in \eqref{intfol},
\begin{equation*}
	\int_{W_n(x)} \varphi \circ f^n d\mu_{W_n(x)}= \int \varphi d\mu
	+ O\left(\|\varphi\|_{\mathrm{Lip}}
	\left(\frac{e^{-\beta n}}{\varepsilon(n)^2r(n)^d\tau(n)^{d+1}\ell(n)}
	+ \frac{\xi(n)e^{2\sqrt{\delta}n}}{\tau(n)^3}\right) 
	+ \|\varphi\|_{\infty}(\varepsilon(n) + \varepsilon_M(n)) \right),
\end{equation*}
which proves the lemma by choosing
\[
0<\gamma_1<\min\left\{\beta-2\varepsilon-dr-(d+1)\tau-\ell,\xi-3\tau-2\sqrt{\delta},\varepsilon,\varepsilon_M\right\}.
\]
Such a choice is possible by the choices of parameters
in Section \ref{sec: Parameter Choices}.
\end{proof}

\section{Exponential Equidistribution implies Exponential Equidistribution of All Orders}
\label{sec: Exponential Equidistribution of All Orders}

We will next pass from exponential equidistribution of unstable manifolds to higher order exponential equidistribution of unstable manifolds. The approach is inspired by Dolgopyat \cite[Theorem 2]{Dolgopyat_Limit_Laws}. Let $k \geq 1$, $n_1 <\cdots< n_k$, and set $\mathbf{n}:=(n_1,\cdots,n_k)$. The main difficulty is nailing the precise definition of the set of points which have good equidistribution properties with respect to the sequence of iterates encoded by $\mathbf{n}$.
The construction will be by induction on $k$.

For each $n$, let $\mathcal{D}(n)$ be the union of the $\ell(n)$-neighborhoods of boundaries inside of the $\{C_i^{(n)}\}_{i \in I(n)}$ boxes, that is,
\[
\mathcal D(n)=\bigcup_{i\in I(n)}
  \left(C_i^{(n)}\setminus
    h_{z_i}\!\left(B_{(\xi(n)-\ell(n),\,r(n)-\ell(n))}(c_i)\right)\right).
\]
By \condref{cond:C2} of \cref{thm: Good Boxes},
\begin{equation}
    \label{eqn:D(n)mass}
    \mu(\mathcal{D}(n)) \leq 2 \varepsilon(n).
\end{equation}
For $\mathbf{n}=(n_1,\cdots,n_k)$, write
\[
  q(\mathbf{n})=\min\{n_1,n_2-n_1,\ldots,n_k-n_{k-1}\}.
\]
We next define the analog of the set $\mathcal{W}(n)$ for the sequence of iterates $\mathbf n$. Note that $\mathcal{W}(n)$ was only defined in Theorem \ref{thm: Good Boxes} for $n>n_0$, for some $n_0\in\mathbb{N}$. The equivalent condition for $\mathbf n$ is to require $q(\mathbf{n})>n_0$.
We therefore fix $n_0\in\mathbb{N}$ (which will be specified in the proof of Lemma \ref{lem:good-plaque-decomposition}).
If $q(\mathbf n)\le n_0$, we set $\mathcal W(\mathbf n)=\varnothing$.
\begin{definition}
\label{def:good-times}
Suppose $q(\mathbf n)> n_0$. For $k=1$ take $\mathcal W(n_1)$ as in Section \ref{sec: Good boxes}.
For $k\geq 1$, let $\varepsilon_k(n) = \varepsilon(n)^{2^{1-k}}$ and $n'=(n_2-n_1,\ldots,n_k-n_1)$.
Define $\mathcal W(\mathbf n)$ to be the union of the atoms $W$ of $\mathcal W(n_1)$ for which
\begin{equation}
\label{eq:good-times-source}
  \mu_W\bigl(\{z\in M\setminus\mathcal D(n_1): f^{n_1}(z)\in\mathcal W(\mathbf n')\}\bigr)
  \ge 1-\varepsilon_k(q).
\end{equation}
\end{definition}
Since $W \mapsto \mu_W\bigl(\{z\in M\setminus\mathcal D(n_1): f^{n_1}(z)\in\mathcal W(\mathbf n')\}\bigr)$ is measurable, the family of chosen atoms defines a measurable partition of $\mathcal{W}(\textbf{n})$.
The next lemma says that when the entries of $\mathbf n$ are sufficiently spaced apart, $\mathcal{W}(\mathbf n)$ has large measure.

\begin{lemma}
\label{lem: Size of k order equidistribution set}
For each $k\ge1$ there is a constant $C_k>0$ such that
\begin{equation}\label{eq:mass}
  \mu(\mathcal W(\mathbf n)^c)\le C_k\varepsilon_k(q(\mathbf n)).
\end{equation}
\end{lemma}
\begin{proof}
Let $q=q(\mathbf n)$.
The case $q\le n_0$ follows by enlarging $C_k$, and the case $k=1$ follows conditions \condref{cond:C1} and \condref{cond:U1} of Theorem \ref{thm: Good Boxes}. 
For $k\ge2$, put $A=\mathcal D(n_1)\cup f^{-n_1}(\mathcal W(\mathbf n')^c)$. We can rewrite condition \eqref{eq:good-times-source} in terms of $A$ as follows:
For any unstable plaque $W$ of $\mathcal W(n_1)$, we have
\[
W\setminus A
=\{z\in W\setminus\mathcal D(n_1):
f^{n_1}z\in\mathcal W(\mathbf n')\}.
\]
Consequently, by Definition \ref{def:good-times},
\begin{align*}
W\subset\mathcal W(\mathbf n)
&\iff \mu_W(W\setminus A)\geq 1-\varepsilon_k(q)\\
&\iff \mu_W(A)\leq\varepsilon_k(q).
\end{align*}
Therefore, the complement of $\mathcal W(\mathbf n)$ decomposes as
\begin{align*}
\mathcal W(\mathbf n)^c
={}&\mathcal W(n_1)^c
\sqcup\left\{x\in\mathcal W(n_1):
\mu_{W_{n_1}(x)}(A)>\varepsilon_k(q)\right\}.
\end{align*}
Applying Markov's inequality
\begin{align}
    \nonumber \mu(\mathcal{W}(\mathbf n)^c)&=\mu(\mathcal{W}(n_1)^c)+\mu(\left\{x\in\mathcal W(n_1):
\mu_{W_{n_1}(x)}(A)>\varepsilon_k(q)\right\})\\
    \label{eqn: Complement bound by Markov}&\leq C_1\varepsilon(n_1)+\frac{1}{\varepsilon_k(q)}\int_{\mathcal{W}(n_1)}\mu_{W_{n_1}(x)}(A)\ d\mu(x).
\end{align}
By disintegration and invariance,
\begin{align*}
  \int_{\mathcal W(n_1)}\mu_{W_{n_1}(x)}(A)\,d\mu(x)
  &=\mu(A\cap\mathcal{W}(n_1))\leq\mu(A)\\
  &\leq\mu(\mathcal D(n_1))+\mu(\mathcal W(\mathbf n')^c)\\
  &\le 2\varepsilon(n_1)+C_{k-1}\varepsilon_{k-1}(q(\mathbf n')).
\end{align*}
Observe that $q(\mathbf n')\geq q(\mathbf n)=q$, $n_1\geq q$, and since $\varepsilon_{k-1}(\cdot)$ is decreasing, we have $\varepsilon_{k-1}(q(\mathbf n'))\leq\varepsilon_{k-1}(q)=\varepsilon_k(q)^2$, and $\varepsilon(n_1)\leq\varepsilon(q)\leq\varepsilon(q)^{2^{2-k}}=\varepsilon_k(q)^2$. Therefore
\begin{equation}
\label{eqn: Bound on A mass}
    \int_{\mathcal W(n_1)}\mu_{W_{n_1}(x)}(A)\,d\mu(x)\leq (2+C_{k-1})\varepsilon_k(q)^2.
\end{equation}
Substituting \eqref{eqn: Bound on A mass} into \eqref{eqn: Complement bound by Markov}, we have
\begin{equation*}
     \mu(\mathcal{W}(\mathbf n)^c)\leq C_1\varepsilon(n_1)+(2+C_{k-1})\varepsilon_k(q)\leq (2+C_1+C_{k-1})\varepsilon_k(q).
\end{equation*}
This proves the induction with $C_k=2+C_1+C_{k-1}$.
\end{proof}

\begin{lemma}[Decomposition of $f^{n_1}(W)$]
\label{lem:good-plaque-decomposition}
For $k\ge2$ and almost every atom $W$ of $\mathcal W(\mathbf n)$, we can write
\[
  f^{n_1}(W)=\left(\bigsqcup_j Q_j\right)\sqcup R_W,\qquad
  \mu_W(f^{-n_1}R_W)\le\varepsilon_k(q),
\]
where the $Q_j$ are atoms of $\mathcal W(\mathbf n')$.
Moreover, writing $\nu_W=(f^{n_1})_*\mu_W$, we have
\[
  \nu_W=\sum_j\nu_W(Q_j)\mu_{Q_j}+\nu_W|_{R_W}.
\]
\end{lemma}
\begin{proof}
Take $z\in W\setminus\mathcal D(n_1)$ with $f^{n_1}(z)\in\mathcal W(\mathbf n')$.
We claim that the entire plaque $Q$ through $f^{n_1}(z)$ lies in $f^{n_1}(W)$.

Indeed, put $m=n_2-n_1$. The diameter bound on the $C_i^{(m)}$ boxes gives
$\diam Q\le C\xi(m)/\tau(m)\le D_u e^{-\sigma m}$ for some $\sigma>0$.
Applying the backward contraction estimate \eqref{eqn: Backwards Contraction} from a point of $Q\cap\mathcal P_{\tau(m)}$, we get
\begin{equation}
    \label{eqn: Diameter bound on pullback unstable}
  \diam(f^{-n_1}Q)
  \le C\frac{\xi(m)}{\tau(m)^2}e^{-(\lambda-\sqrt{\delta})n_1}
  < \tau(n_1)\ell(n_1)
  \le d(z,M\setminus C_i^{(n_1)}).
\end{equation}
The second inequality in \eqref{eqn: Diameter bound on pullback unstable} follows from the choices of parameters in Section \ref{sec: Parameter Choices} (after possibly increasing $n_0$), and the last inequality (where $C_i^{(n_1)}$ is the box containing $W$) follows since $z\notin\mathcal{D}(n_1)$. Indeed, 
\begin{align*}
    d(z,M\setminus C_i^{(n_1)})&=d(z,\partial C_i^{(n_1)})\\
    &\geq \tau(n_1)d(h_{z_i}^{-1}(z),\partial B_{\xi(n_1),r(n_1)}(c_i))\\
    &\geq\tau(n_1)\ell(n_1).
\end{align*}
Thus $f^{-n_1}(Q)$ is a connected subset of the unstable leaf through $z$ inside the same box, so $f^{-n_1}(Q)\subset W$.

Let $\{Q_j\}_j$ be the collection of distinct unstable plaques of $\mathcal W(\mathbf n')$ intersecting $f^{n_1}(W\setminus\mathcal D(n_1))$.
By the preceding argument, $Q_j\subset f^{n_1}(W)$ for every $j$. Since the $Q_j$ are pairwise disjoint, relatively open subsets of the separable manifold $f^{n_1}(W)$, this collection is at most countable. Since $W$ is a plaque in $\mathcal{W}(\mathbf n)$ \eqref{eq:good-times-source} holds, and by the preceding argument, we have
\begin{equation*}
    \{z\in W\setminus\mathcal D(n_1): f^{n_1}(z)\in\mathcal W(\mathbf n')\}\subset f^{-n_1}\left(\bigsqcup_j Q_j\right),
\end{equation*}
so by \eqref{eq:good-times-source},
\begin{equation*}
    \nu_W\left(\bigsqcup_j Q_j\right)
    = \mu_W\left(f^{-n_1}\left(\bigsqcup_j Q_j\right)\right)
    \geq1-\varepsilon_k(q).
\end{equation*}
Setting $R_W:=f^{n_1}(W)\setminus\bigsqcup_j Q_j$ immediately yields the bound $\nu_W(R_W)\leq\varepsilon_k(q)$.

By $f$-invariance of $\mu$, the conditional probability on $f^{n_1}(W)$ is $\nu_W$. On $f^{n_1}\left(\mathcal W(n_1)\right)\cap\mathcal W(\mathbf n')$, disintegrate along
the intersections of the two families of plaques. For each $Q_j$ of positive $\nu_W$-mass, the intersection $f^{n_1}(W)\cap Q_j$ is all of $Q_j$.
Conditioning first on $f^{n_1}(W)$ therefore gives $\nu_W|_{Q_j}/\nu_W(Q_j)$, while conditioning first on $Q_j$ gives $\mu_{Q_j}$. Uniqueness of disintegration identifies the two for almost every $W$, as required.
\end{proof}

\begin{theorem}
\label{thm: Exp Equidistribution of All Orders}
    Let $f:M\rightarrow M$ be a $C^{1+\alpha_0}$ diffeomorphism
    which is exponentially mixing with respect to an SRB measure $\mu$ satisfying the exponential tails assumption.
    For any $k\geq1$, there exist $C_k>0$ and $\gamma_k>0$
    such that for any $\mathbf n=(n_1,\ldots,n_k)$ with $0<n_1<\cdots<n_k$, almost every 
    $x\in\mathcal{W}(n_1,\ldots,n_k)$, and any Lipschitz
    $\varphi_1,\ldots,\varphi_k\in\text{Lip}(M)$ we have
    \begin{equation}
        \left|
        \int_{W_{n_1}(x)}
        \left(\prod_{i=1}^k\varphi_i\circ f^{n_i}\right)
        d\mu_{W_{n_1}(x)}
        -
        \prod_{i=1}^k\int\varphi_i\,d\mu
        \right|
        \leq
        C_k\prod_{i=1}^k\|\varphi_i\|_{\mathrm{Lip}}
        e^{-\gamma_k{q(\mathbf n)}}.
    \end{equation}
\end{theorem}

\begin{proof}
    Our approach is based off of \cite{Dolgopyat_Limit_Laws}.
    By homogeneity assume $\|\varphi_i\|_{\rm Lip}\le1$ for all $i$.
    The case $k=1$ is exactly Lemma \ref{lem: Exp Mixing Implies Exp Equidistribution}.
    Suppose the result holds for $k-1$. Write $q=q(\mathbf n)$, $\mathbf n'=(n_2-n_1,\ldots,n_k-n_1)$ and set
    \[
      \gamma_k=\min\{\gamma_1,\gamma_{k-1},\sigma,2^{1-k}\varepsilon\}.
    \]
    Let $W=W_{n_1}(x)$ and $\nu_W=(f^{n_1})_*\mu_W$. Since $\varphi_1$ is Lipschitz, it differs from its average over any of the plaques $Q_j$ from \cref{lem:good-plaque-decomposition} by at most $\diam Q_j=O(e^{-\sigma q})$. Since $Q_j$ belongs to $\mathcal W(\mathbf n')$ and $q(\mathbf n')\ge q$, the induction hypothesis gives
    \begin{align*}
      &\int_{Q_j}\varphi_1(y)\prod_{i=2}^k\varphi_i(f^{n_i-n_1}y)\,d\mu_{Q_j}(y)\\
      &\quad=\left(\int_{Q_j}\varphi_1\,d\mu_{Q_j}\right)
        \int_{Q_j}\prod_{i=2}^k\varphi_i(f^{n_i-n_1}y)\,d\mu_{Q_j}(y)
        +O(e^{-\sigma q})\\
      &\quad=\left(\int_{Q_j}\varphi_1\,d\mu_{Q_j}\right)
        \prod_{i=2}^k\int\varphi_i\,d\mu+O(e^{-\gamma_k q}).
    \end{align*}

    By \cref{lem:good-plaque-decomposition},
    \[
      1-\varepsilon_k(q)\le \sum_j \nu_W(Q_j)=1-\nu_W(R_W)\le 1.
    \]
    The error above is uniform in $j$, so its weighted sum is $O(e^{-\gamma_k q})$; that is,
    \begin{align*}
         \sum_j& \nu_W(Q_j)\int_{Q_j}\varphi_1(y)\prod_{i=2}^k\varphi_i(f^{n_i-n_1}y)\,d\mu_{Q_j}(y)\\
         &=\left(\sum_j\nu_W(Q_j)\int_{Q_j}\varphi_1\,d\mu_{Q_j}\right)
        \prod_{i=2}^k\int\varphi_i\,d\mu+\sum_j \nu_W(Q_j)O(e^{-\gamma_k q})\\
        &=\left(\sum_j\nu_W(Q_j)\int_{Q_j}\varphi_1\,d\mu_{Q_j}\right)
        \prod_{i=2}^k\int\varphi_i\,d\mu+O(e^{-\gamma_k q})
    \end{align*}
    
    Pushing $\mu_W$ forward by $f^{n_1}$ and summing over the plaques gives
    \begin{align*}
      &\int_W\prod_{i=1}^k\varphi_i(f^{n_i}z)\,d\mu_W(z)\\
      &\quad=\sum_j\int_{f^{-n_1}Q_j}\prod_{i=1}^k\varphi_i(f^{n_i}z)\,d\mu_W(z)+\int_{f^{-n_1}(R_W)}\prod_{i=1}^k\varphi_i(f^{n_i}z)\,d\mu_W(z)\\
      &\quad=\sum_j \nu_W(Q_j)\int_{Q_j}\varphi_1(y)
          \prod_{i=2}^k\varphi_i(f^{n_i-n_1}y)\,d\mu_{Q_j}(y)
          +O(\varepsilon_k(q))\\
      &\quad=\left(\sum_j \nu_W(Q_j)\int_{Q_j}\varphi_1\,d\mu_{Q_j}\right)
          \prod_{i=2}^k\int\varphi_i\,d\mu+O(e^{-\gamma_k q}).
    \end{align*}
    Here the integral over $R_W$ is bounded by $\nu_W(R_W)\le\varepsilon_k(q)$.
    Applying the same decomposition to $\varphi_1$ alone and using Lemma \ref{lem: Exp Mixing Implies Exp Equidistribution} on $W$, we obtain
    \begin{align*}
      \sum_j \nu_W(Q_j)\int_{Q_j}\varphi_1\,d\mu_{Q_j}
      &=\int_W\varphi_1\circ f^{n_1}\,d\mu_W+O(\varepsilon_k(q))\\
      &=\int\varphi_1\,d\mu+O(e^{-\gamma_k q}),
    \end{align*}
    since $n_1\ge q$ and $\varepsilon_k(q)\le e^{-\gamma_k q}$. Substituting into the preceding computation yields
    \[
      \int_W\prod_{i=1}^k\varphi_i(f^{n_i}z)\,d\mu_W(z)
      =\prod_{i=1}^k\int\varphi_i\,d\mu+O(e^{-\gamma_k q}).
      \qedhere
    \]
\end{proof}

\section{Exponential Equidistribution of All Orders implies Exponential Mixing of All Orders}
\label{sec: ExpMixing of All Orders}

\begin{proof}[Proof of Theorem \ref{thm: Main Theorem}]
We begin by rewriting the multiple correlation function as follows:
\begin{align*}
&\int_M\varphi_0\cdot(\varphi_1\circ f^{n_1})\cdots
 (\varphi_k\circ f^{n_k})\,d\mu
 -\prod_{i=0}^k\int_M\varphi_i\,d\mu\\
&\quad=\int_M\varphi_0\cdot(\varphi_1\circ f^{n_1})\cdots
 (\varphi_k\circ f^{n_k})\,d\mu
 -\int_M\varphi_0\left(\prod_{i=1}^k\int_M\varphi_i\,d\mu\right)d\mu\\
&\quad=\int_M\varphi_0\left[
 (\varphi_1\circ f^{n_1})\cdots(\varphi_k\circ f^{n_k})
 -\prod_{i=1}^k\int_M\varphi_i\,d\mu\right]d\mu.
\end{align*}

Write $\mathbf n=(n_1,\ldots,n_k)$, with
$0<n_1<\cdots<n_k$, and set
\[
q=q(\mathbf n)=\min\{n_1,n_2-n_1,\ldots,n_k-n_{k-1}\},
\]
and let $\mathcal W(\mathbf n)$ be as in Section \ref{sec: Exponential Equidistribution of All Orders}.
We first assume $q\ge n_0$, as in Section \ref{sec: Exponential Equidistribution of All Orders}.
By Theorem \ref{thm: Exp Equidistribution of All Orders}, this is a set of points whose unstable manifolds  $W_{n_1}(x)$ exponentially equidistribute on the sequence of iterates $\mathbf n$. By Lemma \ref{lem: Size of k order equidistribution set},
\[
\mu(\mathcal W(\mathbf n)^c)
\le C_k\varepsilon_k(q)
=C_k e^{-2^{1-k}\varepsilon q}.
\]
Then we have
\begin{equation}\label{eq:section9_split}
\begin{aligned}
&\int_M\varphi_0\left[
 (\varphi_1\circ f^{n_1})\cdots(\varphi_k\circ f^{n_k})
 -\prod_{i=1}^k\int_M\varphi_i\,d\mu\right]d\mu\\
&\quad=\int_{\mathcal W(\mathbf n)}\varphi_0\left[
 (\varphi_1\circ f^{n_1})\cdots(\varphi_k\circ f^{n_k})
 -\prod_{i=1}^k\int_M\varphi_i\,d\mu\right]d\mu\\
&\qquad+\int_{\mathcal W(\mathbf n)^c}\varphi_0\left[
 (\varphi_1\circ f^{n_1})\cdots(\varphi_k\circ f^{n_k})
 -\prod_{i=1}^k\int_M\varphi_i\,d\mu\right]d\mu.
\end{aligned}
\end{equation}
We first handle the second term, which covers the points with poor
equidistribution properties.
\begin{equation}\label{eq:Final Bad Bound}
\begin{aligned}
&\left|\int_{\mathcal W(\mathbf n)^c}\varphi_0\left[
 (\varphi_1\circ f^{n_1})\cdots(\varphi_k\circ f^{n_k})
 -\prod_{i=1}^k\int_M\varphi_i\,d\mu\right]d\mu\right|\\
&\quad\le 2\prod_{i=0}^k\|\varphi_i\|_\infty\,
 \mu(\mathcal W(\mathbf n)^c)
 \le 2C_k\prod_{i=0}^k\|\varphi_i\|_{\mathrm{Lip}}
 e^{-2^{1-k}\varepsilon q}.
\end{aligned}
\end{equation}

For the first term, we first recall that Definition \ref{def:good-times} retains whole unstable plaques, with their original conditional probabilities. Disintegration therefore gives
\begin{align*}
&\int_{\mathcal W(\mathbf n)}\varphi_0\left[
 (\varphi_1\circ f^{n_1})\cdots(\varphi_k\circ f^{n_k})
 -\prod_{i=1}^k\int_M\varphi_i\,d\mu\right]d\mu\\
&\quad=\int_{\mathcal W(\mathbf n)}\int_{W_{n_1}(x)}
 \varphi_0(y)\left[
 \prod_{i=1}^k\varphi_i(f^{n_i}y)
 -\prod_{i=1}^k\int_M\varphi_i\,d\mu\right]
 d\mu_{W_{n_1}(x)}(y)\,d\mu(x).
\end{align*}

As in the proof of Theorem \ref{thm: Exp Equidistribution of All Orders}, the next step is to pull out the $\varphi_0$ using the Lipschitz property, and to then apply Theorem \ref{thm: Exp Equidistribution of All Orders} to each conditional measure. To be precise, fix $x\in\mathcal W(\mathbf n)$. The box-size estimate used in Lemma \ref{lem:good-plaque-decomposition} gives, uniformly in $x$,
\[
\operatorname{diam}W_{n_1}(x)
\le C\frac{\xi(n_1)}{\tau(n_1)}
\le D_u e^{-\sigma n_1}
\]
for some $D_u,\sigma>0$. Hence, for $y\in W_{n_1}(x)$,
\[
|\varphi_0(y)-\varphi_0(x)|
\le D_u\|\varphi_0\|_{\mathrm{Lip}}e^{-\sigma n_1}.
\]
Replacing $\varphi_0(y)$ by $\varphi_0(x)$ and applying
Theorem \ref{thm: Exp Equidistribution of All Orders}, we obtain
\begin{align*}
&\left|\int_{W_{n_1}(x)}\varphi_0(y)\left[
 \prod_{i=1}^k\varphi_i(f^{n_i}y)
 -\prod_{i=1}^k\int_M\varphi_i\,d\mu\right]
 d\mu_{W_{n_1}(x)}(y)\right|\\
&\quad\le |\varphi_0(x)|\left|
 \int_{W_{n_1}(x)}\left[
 \prod_{i=1}^k\varphi_i(f^{n_i}y)
 -\prod_{i=1}^k\int_M\varphi_i\,d\mu\right]
 d\mu_{W_{n_1}(x)}(y)\right|\\
&\qquad\quad+2D_u\|\varphi_0\|_{\mathrm{Lip}}
 e^{-\sigma n_1}\prod_{i=1}^k\|\varphi_i\|_\infty\\
&\quad\le
 \left(C_k e^{-\gamma_k q}+2D_u e^{-\sigma n_1}\right)
 \prod_{i=0}^k\|\varphi_i\|_{\mathrm{Lip}}.
\end{align*}
Integrating over $\mathcal W(\mathbf n)$, whose measure is at most
$1$, and combining \eqref{eq:section9_split} and
\eqref{eq:Final Bad Bound}, we conclude that
\begin{align*}
&\left|\int_M\varphi_0\cdot(\varphi_1\circ f^{n_1})\cdots
 (\varphi_k\circ f^{n_k})\,d\mu
 -\prod_{i=0}^k\int_M\varphi_i\,d\mu\right|\\
&\quad\le \widetilde C_{k+1}
 \prod_{i=0}^k\|\varphi_i\|_{\mathrm{Lip}}
 e^{-\beta_{k+1}q},
\end{align*}
where, since $n_1\ge q$, we may take
\[
\beta_{k+1}=\min\{\gamma_k,\sigma,2^{1-k}\varepsilon\}>0.
\]
For $q<n_0$, the same estimate follows from the trivial bound
$2\prod_{i=0}^k\|\varphi_i\|_\infty$ after enlarging
$\widetilde C_{k+1}$. Since $k\ge1$ was arbitrary, this proves
exponential mixing of all orders.
\end{proof}

\section{Appendix}
\label{sec: Appendix}
Here we prove property \condref{cond:L2} of Lemma \ref{Lem: LyapCharts}. While the statement is easily found in the literature (see for instance \cite[Lemma 2.4]{ExpMix}), we could not find a proof in the literature with an explicit bound on the H\"older constant in terms of the hyperbolicity parameter $\tau$.

It will be convenient to change the underlying Riemannian metric so that the unstable and center-stable bundles are orthogonal. We define Lyapunov metric as follows:
\begin{align*}
    \|v_x^s\|^2_{\mathrm{Ly},cs,x}&:=\sum_{n=0}^\infty\|D_xf^nv_x^s\|_{f^n(x)}^2e^{-2\delta n},\ v_x^s\in E^{cs}(x);\\
        \|v_x^u\|^2_{\mathrm{Ly},u,x}&:=\sum_{n=0}^\infty\|D_xf^{-n}v_x^u\|_{f^{-n}(x)}^2e^{2(\lambda-\delta)n},\ v_x^u\in E^u(x);\\
        \|v_x\|^2_{\mathrm{Ly},x}&:=\|\pi_x^sv_x\|^2_{\mathrm{Ly},cs,x}+\|\pi_x^uv_x\|^2_{\mathrm{Ly},u,x},\ v_x\in T_xM.
\end{align*}

When restricted to Pesin sets, the Lyapunov metric is H\"older continuous
\begin{proposition}
\label{prop: Non Uniform Lyapunov Metric regularity}
    Let $f\colon M\to M$ be a $C^{1+\alpha_0}$ non-uniformly partially hyperbolic diffeomorphism. Then the Lyapunov metric $\langle\cdot,\cdot\rangle_x$ restricted to every Pesin set $P_\tau$ is $\alpha_5$-H\"older continuous for some $0<\alpha_5\leq1$, with H\"older norm 
    \begin{equation*}
        \|\langle\cdot,\cdot\rangle\|_{\alpha_5}\leq C_{\alpha_5}\tau^{-c_3},
    \end{equation*}
    for some uniform $C_{\alpha_5},c_3>0$.
\end{proposition}
\begin{proof}
    Suppose that $x,y\in P_\tau$ are distinct and sufficiently close.
We first prove that there exists $0<\alpha_6\le1$ and $C_{\alpha_6}>0$ such that
\begin{equation}\label{eq:stable-goal}
 \left|\|\pi_x^s v_x\|_{\mathrm{Ly},cs,x}^2
 -\|\pi_y^sP_{x,y}v_x\|_{\mathrm{Ly},cs,y}^2\right|
 \le C_{\alpha_6}(\tau)d(x,y)^{\alpha_6},\qquad \|v_x\|=1.
\end{equation}
This comes down to estimating
\begin{equation}\label{eq:stable-series}
 \sum_{n=0}^\infty
 \left|\|D_x f^n\pi_x^s v_x\|^2-\|D_y f^n\pi_y^s P_{x,y}v_x\|^2\right|
 e^{-2\delta n}.
\end{equation}
We split the sum at
$N=N(d(x,y))=\lfloor-\kappa\log d(x,y)\rfloor$,
where $\kappa>0$ will be determined below. This gives the two terms
\begin{align}
 &\sum_{n=0}^{N-1}
 \left|\|D_x f^n\pi_x^s v_x\|^2-\|D_y f^n\pi_y^s P_{x,y}v_x\|^2\right|
 e^{-2\delta n}\label{eq:stable-finite}\\
 &\quad+\sum_{n=N}^{\infty}
 \left|\|D_x f^n\pi_x^s v_x\|^2-\|D_y f^n\pi_y^s P_{x,y}v_x\|^2\right|
 e^{-2\delta n}.\label{eq:stable-tail}
\end{align}

We begin by estimating the tail. By invariance of $E^{cs}$ and the definition of the Lyapunov norm,
\begin{align*}
 &\sum_{n=N}^{\infty}
 \left|\|D_x f^n\pi_x^s v_x\|^2-\|D_y f^n\pi_y^s P_{x,y}v_x\|^2\right|
 e^{-2\delta n}\\
 &\quad\le e^{-2\delta N}\left(
 \|D_x f^N\pi_x^s v_x\|_{\mathrm{Ly},cs,f^N(x)}^2
 +\|D_y f^N\pi_y^s P_{x,y}v_x\|_{\mathrm{Ly},cs,f^N(y)}^2\right).
\end{align*}
Put $\eta=\alpha_0\delta/4$. We apply the regularity estimates at $\eta$
and keep $\delta$ in the Lyapunov weights. For $z\in P_\tau$, the definition
of $\mathfrak r_\delta$ gives
\[
 \mathcal{R}_\eta(z)\le C_0(\tau):=
 \left(\frac{\alpha_0\delta\sqrt{1-e^{-\alpha_0\delta}}}{2^{(1+\alpha_0)/2}C_1}
 \right)^{1/2}\tau^{-\alpha_0/4}.
\]
Since $\mathcal{R}_\eta(f^{\pm n}z)\le C_0(\tau)e^{\eta n}$, we have
\begin{equation}\label{eq:raw-growth}
 \|D_zf^n|_{E^{cs}(z)}\|\le C_0(\tau)e^{2\eta n},\qquad
 \|D_zf^{-n}|_{E^u(z)}\|\le C_0(\tau)e^{(-\lambda+2\eta)n}.
\end{equation}
Moreover, the sine of the angle between $E^{cs}(z)$ and $E^u(z)$ is at
least $K(\tau):=2/(\pi C_0(\tau))$. Consequently,
\begin{equation}\label{eq:angle}
 \|\pi_z^s\|,\ \|\pi_z^u\|\le K(\tau)^{-1}=O(\tau^{-\alpha_0/4}).
\end{equation}

For any regular point $p$ and $w\in E^{cs}(p)$ we have
\[
 \|w\|_{\mathrm{Ly},cs,p}^2
 \le \mathcal{R}_\eta(p)^2\|w\|^2
       \sum_{m=0}^\infty e^{4\eta m}e^{-2\delta m}
 =\frac{\mathcal{R}_\eta(p)^2}{1-e^{-2(\delta-2\eta)}}\|w\|^2 .
\]
The same bound holds for $w\in E^u(p)$, since
$e^{2(-\lambda+2\eta)m}e^{2(\lambda-\delta)m}=e^{-2(\delta-2\eta)m}$.
In particular, for $z\in P_\tau$,
\begin{equation}\label{eq:comparison}
 \|v_z\|_{\mathrm{Ly},z}\le C_2(\tau)\|v_z\|,\qquad
 C_2(\tau):=\frac{\sqrt2\,C_0(\tau)}
 {K(\tau)\sqrt{1-e^{-2(\delta-2\eta)}}}=O(\tau^{-\alpha_0/2}).
\end{equation}
The point $f^N(z)$ need not lie in $P_\tau$. Since
$\mathcal{R}_\eta(f^Nz)\le C_0(\tau)e^{\eta N}$, for
$w\in E^{cs}(f^Nz)$ we obtain
\[
 \|w\|_{\mathrm{Ly},cs,f^N(z)}
 \le \frac{C_0(\tau)e^{\eta N}}{\sqrt{1-e^{-2(\delta-2\eta)}}}\|w\|.
\]
Applying this to $w=D_zf^N\pi_z^s v_z$ and using
\eqref{eq:raw-growth}--\eqref{eq:angle}, we bound \eqref{eq:stable-tail} by
\begin{align}
 \frac{2C_0(\tau)^2 e^{2\eta N}}{1-e^{-2(\delta-2\eta)}}
 \frac{C_0(\tau)^2}{K(\tau)^2} e^{4\eta N}e^{-2\delta N}
 &= C_0(\tau)^2 C_2(\tau)^2 e^{-2\varepsilon N}\notag\\
 &\le e^{2\varepsilon} C_0(\tau)^2 C_2(\tau)^2
 d(x,y)^{2\varepsilon\kappa},\label{eq:tail-result}
\end{align}
where $\varepsilon=\delta-3\eta=(1-3\alpha_0/4)\delta>0$.
Here we used $N\ge-\kappa\log d(x,y)-1$. Thus the tail is
$O(\tau^{-3\alpha_0/2})d(x,y)^{2\varepsilon\kappa}$ for every $\kappa>0$.

Next we estimate the finite sum \eqref{eq:stable-finite}. Factoring
the difference of squares gives
\begin{align*}
 &\sum_{n=0}^{N-1}
 \left|\|D_xf^n\pi_x^sv_x\|^2-\|D_yf^n\pi_y^sP_{x,y}v_x\|^2\right|e^{-2\delta n}\\
 &=\sum_{n=0}^{N-1}
 \left|\|D_xf^n\pi_x^sv_x\|-\|D_yf^n\pi_y^sP_{x,y}v_x\|\right|\\
 &\hspace{3.6em}\cdot
 \left(\|D_xf^n\pi_x^sv_x\|+\|D_yf^n\pi_y^sP_{x,y}v_x\|\right)e^{-2\delta n}\\
 &\le\frac{2C_0(\tau)}{K(\tau)}
 \sum_{n=0}^{N-1}
 \left|\|D_xf^n\pi_x^sv_x\|-\|D_yf^n\pi_y^sP_{x,y}v_x\|\right| e^{(2\eta-2\delta)n}.
\end{align*}
To apply the reverse triangle inequality, we first transport the vector
$D_xf^n\pi_x^sv_x$ from $T_{f^n(x)}M$ to $T_{f^n(y)}M$.
Taking $\kappa<1/\chi$ ensures that for $0\le n\le N$,
\[
 d(f^{\pm n}x,f^{\pm n}y)\le C_1e^{\chi n}d(x,y)
 \le C_1d(x,y)^{1-\kappa\chi}.
\]
Thus all the transports are defined for $d(x,y)$ sufficiently small,
independently of $\tau$. Since $P_{f^n(x),f^n(y)}$ is an isometry,
\begin{align*}
 &\left|\|D_xf^n\pi_x^sv_x\|-\|D_yf^n\pi_y^sP_{x,y}v_x\|\right|\\
 &\qquad\le
 \|(P_{f^n(x),f^n(y)}D_xf^n\pi_x^s-D_yf^n\pi_y^sP_{x,y})v_x\|.
\end{align*}
Let
\[
 \Delta_n(x,y):=P_{f^n(x),f^n(y)}D_xf^n\pi_x^s-D_yf^n\pi_y^sP_{x,y}.
\]
Adding and subtracting $D_yf^nP_{x,y}\pi_x^s$, we obtain
\begin{align}
 \Delta_n(x,y)
 &=(P_{f^n(x),f^n(y)}D_xf^n-D_yf^nP_{x,y})\circ\pi_x^s
 \label{eq:derivative-term}\\
 &\quad+D_yf^n\circ(P_{x,y}\pi_x^s-\pi_y^sP_{x,y}).
 \label{eq:projection-term}
\end{align}

We first estimate \eqref{eq:projection-term}. Let $v_x^s\in E^{cs}(x)$. Since $\pi_y^u$ vanishes on $E^{cs}(y)$, Lemma~\ref{lem: Bound on Holder norm of distributions} gives
\begin{align*}
 \|\pi_y^uP_{x,y}v_x^s\|
 &\le K(\tau)^{-1}\operatorname{dist}(P_{x,y}v_x^s,E^{cs}(y))\\
 &\le \frac{C_{\alpha_1}\tau^{-2}}{K(\tau)}
 d(x,y)^{\alpha_1}\|v_x^s\|.
\end{align*}
Interchanging $s$ and $u$ gives the corresponding estimate for
$\pi_y^sP_{x,y}v_x^u$. Since
\[
 P_{x,y}\pi_x^s-\pi_y^sP_{x,y}
 =\pi_y^uP_{x,y}\pi_x^s-\pi_y^sP_{x,y}\pi_x^u,
\]
another application of \eqref{eq:angle} yields
\begin{equation}\label{eq:projection-holder}
 \|P_{x,y}\pi_x^s-\pi_y^sP_{x,y}\|
 \le\frac{2C_{\alpha_1}\tau^{-2}}{K(\tau)^2}d(x,y)^{\alpha_1}.
\end{equation}
The same bound holds for the unstable projections, since
$\pi_z^u=I-\pi_z^s$. We therefore have
\begin{align*}
 \|D_yf^n\circ(P_{x,y}\pi_x^s-\pi_y^sP_{x,y})\|
 &\le\|D_yf^n\|\,\|P_{x,y}\pi_x^s-\pi_y^sP_{x,y}\|\\
 &\le \frac{2C_1C_{\alpha_1}\tau^{-2}}{K(\tau)^2}
 e^{\chi n}d(x,y)^{\alpha_1}.
\end{align*}

Thus the contribution of \eqref{eq:projection-term} to
\eqref{eq:stable-finite} is bounded by
\begin{align}
 &\frac{2C_0(\tau)}{K(\tau)}\sum_{n=0}^{N-1}
 \|D_yf^n\circ(P_{x,y}\pi_x^s-\pi_y^sP_{x,y})\|e^{(2\eta-2\delta)n}
 \notag\\
 &\quad\le\frac{4C_0(\tau)C_1 C_{\alpha_1}\tau^{-2}}{K(\tau)^3}
 d(x,y)^{\alpha_1}\sum_{n=0}^{N-1}e^{(\chi+2\eta-2\delta)n}
 \notag\\
 &\quad\le\frac{4C_0(\tau)C_1 C_{\alpha_1}\tau^{-2}}
 {K(\tau)^3(e^{\chi+2\eta-2\delta}-1)}
 d(x,y)^{\alpha_1}e^{(\chi+2\eta-2\delta)N}
 \notag\\
 &\quad\le\frac{4C_0(\tau)C_1 C_{\alpha_1}\tau^{-2}}
 {K(\tau)^3(e^{\chi+2\eta-2\delta}-1)}
 d(x,y)^{\alpha_1-\kappa(\chi+2\eta-2\delta)}.
 \label{eq:stable-projection}
\end{align}
The coefficient is $O(\tau^{-(2+\alpha_0)})$, and we have H\"older
control over this term provided
\[
 0<\kappa<\frac{\alpha_1}{\chi+2\eta-2\delta}.
\]

It remains to bound the contribution of \eqref{eq:derivative-term},
\[
 \frac{2C_0(\tau)}{K(\tau)}
 \sum_{n=0}^{N-1}\|\widetilde\Delta_n(x,y)\circ\pi_x^s\|
 e^{(2\eta-2\delta)n},
\]
where
\[
 \widetilde\Delta_n(x,y):=P_{f^n(x),f^n(y)}D_xf^n-D_yf^nP_{x,y}.
\]
We will use the following telescoping identity.

\begin{lemma}\label{lem:telescoping}
For $1\le n\le N$,
\begin{equation}\label{eq:telescoping}
 \widetilde\Delta_n(x,y)=\sum_{k=0}^{n-1}
 D_{f^{k+1}(y)}f^{n-k-1}\circ
 \widetilde\Delta_1(f^k(x),f^k(y))\circ D_xf^k,
\end{equation}
where
\[
 \widetilde\Delta_1(f^k(x),f^k(y))
 =P_{f^{k+1}(x),f^{k+1}(y)}D_{f^k(x)}f
 -D_{f^k(y)}f\,P_{f^k(x),f^k(y)}.
\]
\end{lemma}
\begin{proof}
We rewrite
\[
 P_{f^n(x),f^n(y)}D_xf^n
 =P_{f^n(x),f^n(y)}D_{f^{n-1}(x)}f\circ D_xf^{n-1}.
\]
Adding and subtracting $D_{f^{n-1}(y)}f\,P_{f^{n-1}(x),f^{n-1}(y)}$
in the first two factors, we have
\begin{align*}
 P_{f^n(x),f^n(y)}D_xf^n
 &=\widetilde\Delta_1(f^{n-1}(x),f^{n-1}(y))\circ D_xf^{n-1}\\
 &\quad+D_{f^{n-1}(y)}f\circ P_{f^{n-1}(x),f^{n-1}(y)}\circ D_xf^{n-1}.
\end{align*}
Since $D_yf^n=D_{f^{n-1}(y)}f\circ D_yf^{n-1}$, subtracting
$D_yf^nP_{x,y}$ gives
\begin{align}
 \widetilde\Delta_n(x,y)
 &=\widetilde\Delta_1(f^{n-1}(x),f^{n-1}(y))\circ D_xf^{n-1}\notag\\
 &\quad+D_{f^{n-1}(y)}f\circ\widetilde\Delta_{n-1}(x,y).
 \label{eq:recurrence}
\end{align}
Iterating \eqref{eq:recurrence} yields
\[
 \widetilde\Delta_n(x,y)=
 \sum_{k=0}^{n-1}D_{f^{k+1}(y)}f^{n-k-1}\circ
 \widetilde\Delta_1(f^k(x),f^k(y))\circ D_xf^k
 +D_yf^n\circ\widetilde\Delta_0(x,y).
\]
The last term vanishes since $\widetilde\Delta_0(x,y)=P_{x,y}-P_{x,y}=0$.
\end{proof}

Let $\|Df\|_{\alpha_0}$ denote a constant such that $\|\widetilde\Delta_1(p,q)\|\le\|Df\|_{\alpha_0} d(p,q)^{\alpha_0}$ for all sufficiently close $p,q$. Such a constant exists since $f$ is $C^{1+\alpha_0}$ and parallel transport depends smoothly on nearby endpoints.
By \eqref{eq:telescoping},
\begin{align*}
 \|\widetilde\Delta_n(x,y)\circ\pi_x^s\|
 &\le\sum_{k=0}^{n-1}\|D_{f^{k+1}(y)}f^{n-k-1}\|\,
 \|\widetilde\Delta_1(f^k(x),f^k(y))\|\,\|D_xf^k\pi_x^s\|\\
 &\le\frac{C_0(\tau)C_1}{K(\tau)}
 \sum_{k=0}^{n-1}e^{\chi(n-k-1)}
 \|Df\|_{\alpha_0} d(f^k(x),f^k(y))^{\alpha_0} e^{2\eta k}\\
 &\le \frac{C_0(\tau)C_1^{1+\alpha_0}\|Df\|_{\alpha_0}}{K(\tau)e^\chi}
 e^{\chi n}d(x,y)^{\alpha_0}\sum_{k=0}^{n-1}e^{(\alpha_0\chi-\chi+2\eta)k}.
\end{align*}
For the center-stable bundle the last sum may grow with $n$. Since
$\alpha_0\le1$, we have
\[
 \sum_{k=0}^{n-1}e^{(\alpha_0\chi-\chi+2\eta)k}
 \le\sum_{k=0}^{n-1}e^{2\eta k}
 \le\frac{e^{2\eta n}}{e^{2\eta}-1}.
\]
Consequently,
\begin{align}
 &\frac{2C_0(\tau)}{K(\tau)}
 \sum_{n=0}^{N-1}\|\widetilde\Delta_n(x,y)\circ\pi_x^s\|
 e^{(2\eta-2\delta)n}\notag\\
 &\quad\le\frac{2C_0(\tau)^2 C_1^{1+\alpha_0}\|Df\|_{\alpha_0}}
 {K(\tau)^2 e^\chi(e^{2\eta}-1)}d(x,y)^{\alpha_0}
 \sum_{n=0}^{N-1}e^{(\chi+4\eta-2\delta)n}\notag\\
 &\quad\le\frac{2C_0(\tau)^2 C_1^{1+\alpha_0}\|Df\|_{\alpha_0}}
 {K(\tau)^2 e^\chi(e^{2\eta}-1)(e^{\chi+4\eta-2\delta}-1)}
 d(x,y)^{\alpha_0-\kappa(\chi+4\eta-2\delta)}.
 \label{eq:stable-derivative}
\end{align}
Here the coefficient is $O(\tau^{-\alpha_0})$. This proves
\eqref{eq:stable-goal} provided
\[
 0<\kappa<\min\left\{\frac1\chi,
 \frac{\alpha_1}{\chi+2\eta-2\delta},
 \frac{\alpha_0}{\chi+4\eta-2\delta}\right\}.
\]

We now estimate the unstable part of the Lyapunov norm. For
$\|v_x\|=1$, we have
\begin{align}
 &\left|\|\pi_x^uv_x\|_{\mathrm{Ly},u,x}^2
 -\|\pi_y^uP_{x,y}v_x\|_{\mathrm{Ly},u,y}^2\right|\notag\\
 &\quad\le\sum_{n=0}^{N-1}
 \left|\|D_xf^{-n}\pi_x^uv_x\|^2-\|D_yf^{-n}\pi_y^uP_{x,y}v_x\|^2\right|
 e^{2(\lambda-\delta)n}\label{eq:unstable-finite}\\
 &\qquad+\sum_{n=N}^{\infty}
 \left|\|D_xf^{-n}\pi_x^uv_x\|^2-\|D_yf^{-n}\pi_y^uP_{x,y}v_x\|^2\right|
 e^{2(\lambda-\delta)n}.\label{eq:unstable-tail}
\end{align}
By invariance of $E^u$, the tail \eqref{eq:unstable-tail} is at most
\begin{align*}
 &e^{2(\lambda-\delta)N}\left(
 \|D_xf^{-N}\pi_x^uv_x\|_{\mathrm{Ly},u,f^{-N}(x)}^2
 +\|D_yf^{-N}\pi_y^uP_{x,y}v_x\|_{\mathrm{Ly},u,f^{-N}(y)}^2\right)\\
 &\quad\le\frac{2C_0(\tau)^2e^{2\eta N}}{1-e^{-2(\delta-2\eta)}}
 \frac{C_0(\tau)^2}{K(\tau)^2}e^{2(-\lambda+2\eta)N}e^{2(\lambda-\delta)N}\\
 &\quad=C_0(\tau)^2C_2(\tau)^2e^{-2\varepsilon N}
 \le e^{2\varepsilon}C_0(\tau)^2C_2(\tau)^2d(x,y)^{2\varepsilon\kappa},
\end{align*}
where we used $\mathcal{R}_\eta(f^{-N}z)\le C_0(\tau)e^{\eta N}$
for $z=x,y$.

Factoring the difference of squares in \eqref{eq:unstable-finite} and
using \eqref{eq:raw-growth} gives the bound
\begin{align*}
 &\frac{2C_0(\tau)}{K(\tau)}
 \sum_{n=0}^{N-1}\left|\|D_xf^{-n}\pi_x^uv_x\|
 -\|D_yf^{-n}\pi_y^uP_{x,y}v_x\|\right|e^{(\lambda+2\eta-2\delta)n}\\
 &\qquad\le\frac{2C_0(\tau)}{K(\tau)}
 \sum_{n=0}^{N-1}\|\Delta_n^u(x,y)\|e^{(\lambda+2\eta-2\delta)n},
\end{align*}
where we used the isometry $P_{f^{-n}(x),f^{-n}(y)}$ and the reverse
triangle inequality. Here
\begin{align*}
 \Delta_n^u(x,y)
 &:=P_{f^{-n}(x),f^{-n}(y)}D_xf^{-n}\pi_x^u-D_yf^{-n}\pi_y^uP_{x,y}\\
 &=\underbrace{(P_{f^{-n}(x),f^{-n}(y)}D_xf^{-n}-D_yf^{-n}P_{x,y})}
 _{\widetilde\Delta_n^u(x,y)}\circ\pi_x^u\\
 &\quad+D_yf^{-n}\circ(P_{x,y}\pi_x^u-\pi_y^uP_{x,y}).
\end{align*}
By \eqref{eq:projection-holder}, the contribution of the last term is
bounded by
\begin{align}
 &\frac{4C_0(\tau)C_1 C_{\alpha_1}\tau^{-2}}{K(\tau)^3}
 d(x,y)^{\alpha_1}\sum_{n=0}^{N-1}e^{(\chi+\lambda+2\eta-2\delta)n}
 \notag\\
 &\quad\le\frac{4C_0(\tau)C_1 C_{\alpha_1}\tau^{-2}}
 {K(\tau)^3(e^{\chi+\lambda+2\eta-2\delta}-1)}
 d(x,y)^{\alpha_1-\kappa(\chi+\lambda+2\eta-2\delta)}.
 \label{eq:unstable-projection}
\end{align}

Applying Lemma~\ref{lem:telescoping} to $f^{-1}$ gives
\[
 \widetilde\Delta_n^u(x,y)=
 \sum_{k=0}^{n-1}D_{f^{-(k+1)}(y)}f^{-(n-k-1)}
 \circ\widetilde\Delta_1^u(f^{-k}(x),f^{-k}(y))\circ D_xf^{-k}.
\]
Thus, using the $\alpha_0$-H\"older constant $\|Df^{-1}\|_{\alpha_0}$,
\begin{align*}
 &\|\widetilde\Delta_n^u(x,y)\circ\pi_x^u\|\\
 &\quad\le\frac{C_0(\tau)C_1}{K(\tau)}
 \sum_{k=0}^{n-1}e^{\chi(n-k-1)}
 \|Df^{-1}\|_{\alpha_0} d(f^{-k}(x),f^{-k}(y))^{\alpha_0} e^{(-\lambda+2\eta)k}\\
 &\quad\le\frac{C_0(\tau)C_1^{1+\alpha_0}\|Df^{-1}\|_{\alpha_0}}
 {K(\tau)e^\chi}e^{\chi n}d(x,y)^{\alpha_0}
 \sum_{k=0}^{n-1}e^{(\alpha_0\chi-\chi-\lambda+2\eta)k}\\
 &\quad\le\frac{C_0(\tau)C_1^{1+\alpha_0}\|Df^{-1}\|_{\alpha_0}}
 {K(\tau)e^\chi(1-e^{\alpha_0\chi-\chi-\lambda+2\eta})}
 e^{\chi n}d(x,y)^{\alpha_0},
\end{align*}
since $\alpha_0\chi-\chi-\lambda+2\eta<0$. Finally,
\begin{align}
 &\frac{2C_0(\tau)}{K(\tau)}
 \sum_{n=0}^{N-1}\|\widetilde\Delta_n^u(x,y)\circ\pi_x^u\|
 e^{(\lambda+2\eta-2\delta)n}\notag\\
 &\quad\le\frac{2C_0(\tau)^2 C_1^{1+\alpha_0}\|Df^{-1}\|_{\alpha_0}}
 {K(\tau)^2 e^\chi(1-e^{\alpha_0\chi-\chi-\lambda+2\eta})}
 d(x,y)^{\alpha_0}\sum_{n=0}^{N-1}e^{(\chi+\lambda+2\eta-2\delta)n}\notag\\
 &\quad\le\frac{2C_0(\tau)^2 C_1^{1+\alpha_0}\|Df^{-1}\|_{\alpha_0}}
 {K(\tau)^2 e^\chi(1-e^{\alpha_0\chi-\chi-\lambda+2\eta})
 (e^{\chi+\lambda+2\eta-2\delta}-1)}\,
 d(x,y)^{\alpha_0-\kappa(\chi+\lambda+2\eta-2\delta)}.
 \label{eq:unstable-derivative}
\end{align}

Since $2\eta<\lambda$, we have
\[
 \chi+2\eta-2\delta<\chi+4\eta-2\delta<\chi+\lambda+2\eta-2\delta .
\]
We may therefore satisfy all the restrictions on $\kappa$ by taking
\begin{equation}\label{eq:kappa}
 0<\kappa<\min\left\{\frac1\chi,\,
 \frac{\min\{\alpha_0,\alpha_1\}}{\chi+\lambda+2\eta-2\delta}\right\}.
\end{equation}
It follows that for both $\sigma=s,u$ we have
\[
 \left|\|\pi_x^\sigma v_x\|_{\mathrm{Ly},\sigma,x}^2
 -\|\pi_y^\sigma P_{x,y}v_x\|_{\mathrm{Ly},\sigma,y}^2\right|
 \le C_{\alpha_6}(\tau)d(x,y)^{\alpha_6},\qquad \|v_x\|=1,
\]
where
\begin{equation}\label{eq:beta}
 {\alpha_6}=\min\{2\varepsilon\kappa,\,
 \alpha_1-\kappa(\chi+\lambda+2\eta-2\delta),\,
 \alpha_0-\kappa(\chi+\lambda+2\eta-2\delta)\}>0.
\end{equation}
To give a common H\"older constant for both estimates, put
\begin{align*}
 H_s&=\frac{\|Df\|_{\alpha_0}}{(e^{2\eta}-1)(e^{\chi+4\eta-2\delta}-1)},\\
 H_u&=\frac{\|Df^{-1}\|_{\alpha_0}}
 {(1-e^{\alpha_0\chi-\chi-\lambda+2\eta})(e^{\chi+\lambda+2\eta-2\delta}-1)}.
\end{align*}
Collecting the estimates for the tail, the projections and the
derivatives, respectively, we may take
\[
 C_{\alpha_6}(\tau)=3\max\left\{
 e^{2\varepsilon}C_0(\tau)^2 C_2(\tau)^2,\,
 \frac{4C_0(\tau)C_1C_{\alpha_1}\tau^{-2}}
 {K(\tau)^3(e^{\chi+2\eta-2\delta}-1)},\,
 \frac{2C_0(\tau)^2 C_1^{1+\alpha_0}\max\{H_s,H_u\}}
 {K(\tau)^2e^\chi}\right\}.
\]
Since $C_1$, $C_{\alpha_1}$, $H_s$ and $H_u$ are independent of $\tau$,
\begin{align}
 C_{\alpha_6}(\tau)
 &\le C\left(C_0(\tau)^2C_2(\tau)^2+
 \frac{C_0(\tau)}{K(\tau)^3}\tau^{-2}+
 \frac{C_0(\tau)^2}{K(\tau)^2}\right)\notag\\
 &\le C'\left(\tau^{-3\alpha_0/2}+
 \tau^{-(2+\alpha_0)}+\tau^{-\alpha_0}\right)
 \le C''\tau^{-(2+\alpha_0)}.\label{eq:constant}
\end{align}
Here $C,C',C''$ are independent of $\tau$, and we used that $\tau$ is bounded above whenever $P_\tau$ is nonempty.

Adding the two estimates and using homogeneity, we obtain
\[
 \left|\|v_x\|_{\mathrm{Ly},x}^2-\|P_{x,y}v_x\|_{\mathrm{Ly},y}^2\right|
 \le 2C_{\alpha_6}(\tau)d(x,y)^{\alpha_6}\|v_x\|^2.
\]
Taking square roots gives a $\alpha_6/2$-H\"older estimate for the Lyapunov norm. For the inner product we use the polarization identity
\[
 \langle v_x,w_x\rangle_x=\tfrac12\left(
 \|v_x\|_{\mathrm{Ly},x}^2+\|w_x\|_{\mathrm{Ly},x}^2
 -\|v_x-w_x\|_{\mathrm{Ly},x}^2\right).
\]
Thus, for $\|v_x\|=\|w_x\|=1$,
\begin{align*}
 &|\langle v_x,w_x\rangle_x-
 \langle P_{x,y}v_x,P_{x,y}w_x\rangle_y|\\
 &\qquad\le C_{\alpha_6}(\tau)d(x,y)^{\alpha_6}
 \left(\|v_x\|^2+\|w_x\|^2+\|v_x-w_x\|^2\right)
 \le 6C_{\alpha_6}(\tau)d(x,y)^{\alpha_6} .
\end{align*}
By \eqref{eq:comparison}, the supremum norm of the metric is bounded by $C_2(\tau)^2=O(\tau^{-\alpha_0})$. This also bounds the H\"older quotient up to a uniform factor when $d(x,y)$ is bounded away from zero. Together with \eqref{eq:constant}, this proves the proposition with $c_3=2+\alpha_0$.

We can also take $c_3=2+\alpha_0/4$ by decreasing the H\"older exponent.
Indeed, the last two bounds give
\begin{align*}
 &|\langle v_x,w_x\rangle_x-
 \langle P_{x,y}v_x,P_{x,y}w_x\rangle_y|\\
 &\qquad\le C\tau^{-\alpha_0}\min\{1,\tau^{-2}d(x,y)^{\alpha_6}\}
 \le C\tau^{-(2+\alpha_0/4)}d(x,y)^{(1-3\alpha_0/8)\alpha_6},
\end{align*}
where we used $\min\{1,t\}\le t^{1-3\alpha_0/8}$ for $t\ge0$, proving the proposition for $\alpha_5:=(1-3\alpha_0/8)\alpha_6.$
\end{proof}

We now want to apply Proposition \ref{prop: Non Uniform Lyapunov Metric regularity} to prove Lemma \ref{Lem: LyapCharts} \condref{cond:L2}. Before doing so, recall that given an open cover $\mathcal{U}$ of a compact metric space $(X,d)$, a Lebesgue number $\delta_\mathcal{U}>0$ is any positive number such that any set of diameter at most $\delta_\mathcal{U}$ is contained entirely within some $U_i\in\mathcal{U}$.

\begin{proof}[Proof of \condref{cond:L2}]
    The goal is to show that for some $\upsilon(\tau)>0$ sufficiently small and $x\in P_\tau$, we have a H\"older continuous mapping $E^u_{\On}:B_\tau(x,\upsilon(\tau))\to\On(TM,u,Ly)$, where $B_\tau(x,\upsilon(\tau)):=B(x,\upsilon(\tau))\cap P_\tau$ is the Lyapunov ball centered at $x$ of radius $\upsilon(\tau)>0$, and $\On(TM,u,Ly)$ is the space of orthonormal (with respect to the Lyapunov metric) $u$-dimensional frames, such that $E^u_{\On}(y)$ is a Lyapunov orthonormal frame of $E^u(y)$. For simplicity, we will assume $\dim(E^u)=2$ and will explain the necessary adjustments for the general case at the end of the proof. This case captures all the difficulties of the general case, while also simplifying the notation.

    Fix $x\in P_{\tau}$ and let $\{v_1(x),v_2(x)\}$ be a Lyapunov orthonormal basis of $E^u(x)$. We can parallel transport these vectors to any $y\in B(x,\upsilon(\tau))$ (for $\upsilon(\tau)$ to be determined) and project the resultant vectors onto $E^u(y)$ to get a basis $\{v_1'(y),v_2'(y)\}$, however the resulting basis will not in general be Lyapunov orthonormal. However, by H\"older continuity of the unstable bundle and the Lyapunov metric, we have
    \begin{align}
        &\left|\|v'_i(y)\|_{\mathrm{Ly},y}-1 \right|=\left|\|v'_i(y)\|_{\mathrm{Ly},y}-\|v_i(x)\|_{\mathrm{Ly},x} \right|\leq C_{\alpha_5}(\tau)d(x,y)^{\alpha_5}\leq C_{\alpha_5}(\tau)\upsilon(\tau)^{\alpha_5}\\
        &\left|\langle v_i'(y),v'_j(y)\rangle_{\mathrm{Ly},y} \right|=\left|\langle v_i'(y),v'_j(y)\rangle_{\mathrm{Ly},y}-\langle v_i(x),v_j(x)\rangle_{\mathrm{Ly},x} \right|
        \leq C_{\alpha_5}(\tau)\upsilon(\tau)^{\alpha_5}, \ i\neq j
    \end{align}
    By Proposition \ref{prop: Non Uniform Lyapunov Metric regularity}, we have 
    $C_{\alpha_5}(\tau)\leq C_{\alpha_5}\tau^{-(2+\alpha_0/4)}$ for some uniform $C_{\alpha_5}>0$. We therefore take
    \begin{equation}
    \label{eqn: Holder radius choice}
        \upsilon(\tau)=(3C_{\alpha_5})^{-\frac{1}{{\alpha_5}}}\tau^{\frac{1}{{\alpha_5}}(2+\alpha_0/4)},
    \end{equation}
    so that 
    \begin{equation*}
        C_{\alpha_5}(\tau)\upsilon(\tau)^{\alpha_5}\leq\frac{1}{3}.
    \end{equation*}
    In particular, we have the bounds 
    \begin{align}
        \label{eqn: Parallel Transport Vector Size}&\|v_i'(y)\|_{\mathrm{Ly},y}\geq\frac{2}{3}\\
        \label{eqn: Parallel Transport Vector Angle}&\left|\langle v_i'(y),v_j'(y)\rangle_{\mathrm{Ly},y} \right|\leq\frac{1}{3}
    \end{align}
    for all $y\in B_\tau(x,\upsilon(\tau))$ and $i\neq j$. We claim that this is enough to control the regularity of the Gram-Schmidt process in $B_\tau(x,\upsilon(\tau))$. To begin, the first step is to simply renormalize $v_1'(y)$:
    \begin{equation*}
        v_1(y):=\frac{v_1'(y)}{\|v_1'(y)\|_{\mathrm{Ly},y}}=\|v_1'(y)\|^{-1}_{\mathrm{Ly},y}\cdot v_1'(y)
    \end{equation*}
    $v_1'(y)$ varies $\alpha_1$-H\"older continuously, with H\"older constant $C_{\alpha_1}(\tau)\leq C_{\alpha_1}\tau^{-2}$ and $\|v_1'(y)\|^{-1}_{\mathrm{Ly},y}$ is the composition of the ${\alpha_5}/2$-H\"older map $y\to\|v_1'(y)\|_{\mathrm{Ly},y}$ with H\"older constant $C_{\alpha_5}(\tau)\leq C_{\alpha_5}\tau^{-(2+\alpha_0/4)}$ and the $C^1$ map $f:[\frac{1}{3},\infty)\to (0,3]$ given by $f(x)=x^{-1}$, which has Lipschitz constant $\max_{[\frac{1}{3},\infty)}|f'(x)|=9$, we have 
    $\left|\|v_1'(y)\|^{-1}_{\mathrm{Ly},y} \right|_{{\alpha_5}/2}\leq 9C_{\alpha_5}\tau^{-(2+\alpha_0/4)}$, and thus (noting that $\min\{\alpha_1,{\alpha_5}/2\}={\alpha_5}/2$),
    \begin{equation*}
        \left|\|v_1'(y)\|^{-1}_{\mathrm{Ly},y}\cdot v_1'(y)\right|_{{\alpha_5}/2}\leq 9C_{\alpha_1}C_{\alpha_5}\tau^{-(4+\alpha_0/4)}.
    \end{equation*}

    The next step of the Gram-Schmidt process is similar, though it now involves a projection term:
    \begin{equation*}
        \hat{v}_2(y):=v'_2(y)-\langle v'_2(y),v_1(y)\rangle_{\mathrm{Ly},y}\cdot v_{1}(y).
    \end{equation*}
    The key difference here is the term $\langle v'_2(y),v_1(y)\rangle_{\mathrm{Ly},y}$. We have
    \begin{equation*}
        \langle v'_2(y),v_1(y)\rangle_{\mathrm{Ly},y}=\frac{\|v_1'(y)\|_{\mathrm{Ly},y}}{\|v_1'(y)\|_{\mathrm{Ly},y}}\langle v'_2(y),v_1(y)\rangle_{\mathrm{Ly},y}=\|v_1'(y)\|^{-1}_{\mathrm{Ly},y}\langle v'_2(y),v'_1(y)\rangle_{\mathrm{Ly},y},
    \end{equation*}
    and from our previous computations together we see that this term is ${\alpha_5}/2$-H\"older with H\"older constant at most $4C_{\alpha_5}^2\tau^{-(4+\alpha_0/2)}$, and 
    $$\left|\langle v'_2(y),v_1(y)\rangle_{\mathrm{Ly},y}\right|=\left|\|v_1'(y)\|^{-1}_{\mathrm{Ly},y}\langle v'_2(y),v'_1(y)\rangle_{\mathrm{Ly},y}\right|\leq \frac{\frac{1}{3}}{1-\frac{1}{3}}=\frac{1}{2}.$$ 
    To finish we must normalize $\hat{v}_2(y)$:
    \begin{equation*}
        v_2(y):=\frac{\hat{v}_2(y)}{\|\hat{v}_2(y)\|_{\mathrm{Ly},y}}.
    \end{equation*}
    Regularity will follow if we have bounds from below on $\|\hat{v}_2(y)\|_{\mathrm{Ly},y}$. We compute
    \begin{align*}
        \|\hat{v}_2(y)\|_{\mathrm{Ly},y}^2&=\|v'_2(y)-\langle v'_2(y),v_1(y)\rangle_{\mathrm{Ly},y}\cdot v_{1}(y)\|_{\mathrm{Ly},y}^2\\
        &=\|v_2'(y)\|^2_{\mathrm{Ly},y}+\|v_1(y)\|_{\mathrm{Ly},y}\langle v'_2(y),v_1(y)\rangle_{\mathrm{Ly},y}^2-2\langle v'_2(y),v_1(y)\rangle_{\mathrm{Ly},y}^2\\
        &=\|v_2'(y)\|^2_{\mathrm{Ly},y}-\langle v'_2(y),v_1(y)\rangle_{\mathrm{Ly},y}^2\geq \frac{4}{9}-\frac{1}{4}=\frac{7}{36}.
    \end{align*}
    Thus, up to increasing the power of $\tau$ more, we get that $v_2(y)$ varies H\"older continuously on $y\in B_\tau(x,\upsilon(\tau))$. 
    The same computation can be done with $\dim(E^u)\ge3$, though we may need to decrease $\upsilon(\tau)$ by some constant amount depending on the dimension to ensure that \eqref{eqn: Parallel Transport Vector Size} is sufficiently close to $1$ so that our renormalization process is regular.

    Up to decreasing $\upsilon(\tau)$ by another constant value, we get that the analogous center-stable Lyapunov orthogonal frame map
    $E^{cs}_{\On}: B_\tau(x,\upsilon(\tau))\to\On(TM,cs,Ly)$ is H\"older regular. Finally, the mapping $y\to L_{y,\delta}:\mathbb{R}^d\to T_yM$ is defined by 
    \begin{equation*}
        L_{y,\delta}(e_i)=v_i(y),
    \end{equation*}
    where $\langle v_1(y),\cdots,v_u(y)\rangle$ is the orthonormal basis for $E^u(y)$ and $\langle v_{u+1}(y),\cdots,v_{d}(y)\rangle$ is the orthonormal basis for $E^{cs}(y)$.

    Finally, we can take $\upsilon(\tau)=\tau^{b_1}$ for any $b_1>\frac{2+\alpha_0/4}{{\alpha_5}}$. For sufficiently small $\tau>0$, this absorbs the constant factor in \eqref{eqn: Holder radius choice}.
\end{proof}

\printbibliography

@article{Dolgopyat_Limit_Laws,
 ISSN = {00029947},
 author = {D. Dolgopyat},
 journal = {Transactions of the American Mathematical Society},
 number = {4},
 pages = {1637--1689},
 publisher = {American Mathematical Society},
 title = {Limit Theorems for Partially Hyperbolic Systems},
 volume = {356},
 year = {2004}
}

@article{ExpMixSRB,
      title={Exponentially mixing SRB measures are Bernoulli}, 
      author={A. Maldonado},
      year={2025},
      journal = {arXiv:2504.04044},
      }

@article {ExpMix,
    AUTHOR = {Dolgopyat, D. and Kanigowski, A. and Rodriguez Hertz, F.},
     TITLE = {Exponential mixing implies {B}ernoulli},
   JOURNAL = {Ann. of Math. (2)},
  FJOURNAL = {Annals of Mathematics. Second Series},
    VOLUME = {199},
      YEAR = {2024},
    NUMBER = {3},
     PAGES = {1225--1292},
      ISSN = {0003-486X,1939-8980},
   MRCLASS = {37A25 (37A35 37D25)},
  MRNUMBER = {4740539},
MRREVIEWER = {M\'ario\ Bessa},
       DOI = {10.4007/annals.2024.199.3.5},
       URL = {https://doi.org/10.4007/annals.2024.199.3.5},
}

@article{Rokhlin_Mixing49,
    author = {Rohlin, V. A.},
    title = {On endomorphisms of compact commutative groups},
    journal = {Izv. Akad. Nauk SSSR Ser. Mat.},
    year = {1949},
    volume ={13},
    pages = {329 - 340},
}

@misc{OpenAI_Rokhlin,
  author = {{OpenAI}},
  title = {{Rokhlin's multiple-mixing problem for one transformation}},
  howpublished = {OpenAI Math Release preprint
                  \href{https://github.com/openai/math/blob/main/preprints/Rokhlins-multiple-mixing-problem-for-one-transformation-September-23-2026/paper.pdf}{OAI:Rokhlins-multiple-mixing-problem-for-one-transformation-September-23-2026}},
  year = {2026}
}

@article{Finite_Order_ExpMix,
      title={Finite-order exponential mixing does not imply the central limit theorem}, 
      author={Bassols Cornudella, B. and Castro, M. M.},
      year={2026},
      journal = {arXiv:2610.17162},
      }

@article{BK87,
  author  = {Brin, M. and Kifer, Yu.},
  title   = {Dynamics of {Markov} chains and stable manifolds for random diffeomorphisms},
  journal = {Ergodic Theory and Dynamical Systems},
  volume  = {7},
  number  = {3},
  pages   = {351--374},
  year    = {1987},
  doi     = {10.1017/S0143385700004107}
}

@article {BG20,
    AUTHOR = {Bj\"orklund, M. and Gorodnik, A.},
     TITLE = {Central limit theorems for group actions which are
              exponentially mixing of all orders},
   JOURNAL = {J. Anal. Math.},
  FJOURNAL = {Journal d'Analyse Math\'ematique},
    VOLUME = {141},
      YEAR = {2020},
    NUMBER = {2},
     PAGES = {457--482},
      ISSN = {0021-7670,1565-8538},
   MRCLASS = {37A25 (37D40 60F05)},
  MRNUMBER = {4179768},
MRREVIEWER = {Hasan\ Ak\i n},
       DOI = {10.1007/s11854-020-0106-7},
       URL = {https://doi.org/10.1007/s11854-020-0106-7},
}

@article {GS19,
    AUTHOR = {Gou\"ezel, S. and Stoyanov, L.},
     TITLE = {Quantitative {P}esin theory for {A}nosov diffeomorphisms and
              flows},
   JOURNAL = {Ergodic Theory Dynam. Systems},
  FJOURNAL = {Ergodic Theory and Dynamical Systems},
    VOLUME = {39},
      YEAR = {2019},
    NUMBER = {1},
     PAGES = {159--200},
      ISSN = {0143-3857,1469-4417},
   MRCLASS = {37D30 (37E30 37H15)},
  MRNUMBER = {3881129},
MRREVIEWER = {Rafael\ Potrie},
       DOI = {10.1017/etds.2017.25},
       URL = {https://doi.org/10.1017/etds.2017.25},
}

@article {GS14,
    AUTHOR = {Gorodnik, A. and Spatzier, R.},
     TITLE = {Exponential mixing of nilmanifold automorphisms},
   JOURNAL = {J. Anal. Math.},
  FJOURNAL = {Journal d'Analyse Math\'ematique},
    VOLUME = {123},
      YEAR = {2014},
     PAGES = {355--396},
      ISSN = {0021-7670,1565-8538},
   MRCLASS = {37D30 (37C40 60F05 60F17)},
  MRNUMBER = {3233585},
       DOI = {10.1007/s11854-014-0024-7},
       URL = {https://doi.org/10.1007/s11854-014-0024-7},
}

@article {Ose68,
    AUTHOR = {Oseledec, V. I.},
     TITLE = {A multiplicative ergodic theorem. {C}haracteristic {L}japunov,
              exponents of dynamical systems},
   JOURNAL = {Trudy Moskov. Mat. Ob\v s\v c.},
  FJOURNAL = {Trudy Moskovskogo Matemati\v ceskogo Ob\v s\v cestva},
    VOLUME = {19},
      YEAR = {1968},
     PAGES = {179--210},
      ISSN = {0134-8663},
   MRCLASS = {28.70 (34.00)},
  MRNUMBER = {240280},
MRREVIEWER = {J\'ozsef\ Sz\H ucs},
}

@article {OW98,
    AUTHOR = {Ornstein, D. and Weiss, B.},
     TITLE = {On the {B}ernoulli nature of systems with some hyperbolic
              structure},
   JOURNAL = {Ergodic Theory Dynam. Systems},
  FJOURNAL = {Ergodic Theory and Dynamical Systems},
    VOLUME = {18},
      YEAR = {1998},
    NUMBER = {2},
     PAGES = {441--456},
      ISSN = {0143-3857,1469-4417},
   MRCLASS = {58F11 (58F15)},
  MRNUMBER = {1619567},
MRREVIEWER = {J\'er\^ome\ Buzzi},
       DOI = {10.1017/S0143385798100354},
       URL = {https://doi.org/10.1017/S0143385798100354},
}

@article {CP23,
    AUTHOR = {Call, B. and Park, K.},
     TITLE = {Bernoulli property of subadditive equilibrium states},
   JOURNAL = {Math. Z.},
  FJOURNAL = {Mathematische Zeitschrift},
    VOLUME = {305},
      YEAR = {2023},
    NUMBER = {4},
     PAGES = {Paper No. 56, 31},
      ISSN = {0025-5874,1432-1823},
   MRCLASS = {37D35 (37A20 37B10)},
  MRNUMBER = {4660279},
MRREVIEWER = {Zhiming\ Li},
       DOI = {10.1007/s00209-023-03371-x},
       URL = {https://doi.org/10.1007/s00209-023-03371-x},
}

@article{Cas26a,
Author = {M. M. Castro},
Title = {Finite-order exponential mixing does not imply the central limit theorem for unique equilibrium states},
Year = {2026},
Journal = {arXiv:2611.20966},
}

@article{Cas26b,
Author = {M. M. Castro},
Title = {Exponentially mixing SRB measures satisfy the weak invariance principle: a renormalisation approach},
Year = {2026},
Journal = {arXiv:2612.13991},
}

@book {BarPes,
    AUTHOR = {Barreira, L. and Pesin, Y.},
     TITLE = {Nonuniform hyperbolicity},
    SERIES = {Encyclopedia of Mathematics and its Applications},
    VOLUME = {115},
      NOTE = {Dynamics of systems with nonzero Lyapunov exponents},
 PUBLISHER = {Cambridge University Press, Cambridge},
      YEAR = {2007},
     PAGES = {xiv+513},
      ISBN = {978-0-521-83258-8; 0-521-83258-6},
   MRCLASS = {37D25 (34D08 37A25 37C40 37D10)},
  MRNUMBER = {2348606},
MRREVIEWER = {Ian\ Melbourne},
       DOI = {10.1017/CBO9781107326026},
       URL = {https://doi.org/10.1017/CBO9781107326026},
}

@article {LY85a,
    AUTHOR = {Ledrappier, F. and Young, L.-S.},
     TITLE = {The metric entropy of diffeomorphisms. {I}. {C}haracterization
              of measures satisfying {P}esin's entropy formula},
   JOURNAL = {Ann. of Math. (2)},
  FJOURNAL = {Annals of Mathematics. Second Series},
    VOLUME = {122},
      YEAR = {1985},
    NUMBER = {3},
     PAGES = {509--539},
      ISSN = {0003-486X,1939-8980},
   MRCLASS = {58F11 (58F15)},
  MRNUMBER = {819556},
MRREVIEWER = {D.\ Newton},
       DOI = {10.2307/1971328},
       URL = {https://doi.org/10.2307/1971328},
}

@book {BrownNotes,
    AUTHOR = {Brown, A.},
     TITLE = {Entropy, {L}yapunov exponents, and rigidity of group actions},
    SERIES = {Ensaios Matem\'aticos [Mathematical Surveys]},
    VOLUME = {33},
    EDITOR = {Triestino, Michele},
      NOTE = {With appendices by Dominique Malicet, Davi Obata, Bruno
              Santiago, Michele Triestino, S\'ebastien Alvarez and Mario
              Rold\'an},
 PUBLISHER = {Sociedade Brasileira de Matem\'atica, Rio de Janeiro},
      YEAR = {2019},
     PAGES = {197},
      ISBN = {978-85-8337-159-5},
   MRCLASS = {37-02 (22F50 37C85 37D25 60B10)},
  MRNUMBER = {4398236},
}

@article {LS82,
    AUTHOR = {Ledrappier, F. and Strelcyn, J.-M.},
     TITLE = {A proof of the estimation from below in {P}esin's entropy
              formula},
   JOURNAL = {Ergodic Theory Dynam. Systems},
  FJOURNAL = {Ergodic Theory and Dynamical Systems},
    VOLUME = {2},
      YEAR = {1982},
    NUMBER = {2},
     PAGES = {203--219},
      ISSN = {0143-3857,1469-4417},
   MRCLASS = {58F11 (28D20 34C35)},
  MRNUMBER = {693976},
MRREVIEWER = {M.\ I.\ Brin},
       DOI = {10.1017/S0143385700001528},
       URL = {https://doi.org/10.1017/S0143385700001528},
}

@inproceedings{Baladi01,
  author    = {Baladi, V.},
  title     = {Spectrum and Statistical Properties of Chaotic Dynamics},
  booktitle = {European Congress of Mathematics},
  editor    = {Casacuberta, Carles and Mir{\'o}-Roig, Rosa Maria
               and Verdera, Joan and Xamb{\'o}-Descamps, Sebasti{\`a}},
  series    = {Progress in Mathematics},
  volume    = {201},
  pages     = {203--223},
  year      = {2001},
  publisher = {Birkh{\"a}user},
  address   = {Basel},
  doi       = {10.1007/978-3-0348-8268-2_11}
}

@incollection{Pollicott19,
  author    = {Pollicott, M.},
  title     = {Exponential Mixing: Lectures from {Mumbai}},
  booktitle = {Geometric and Ergodic Aspects of Group Actions},
  editor    = {Dani, S. G. and Ghosh, Anish},
  series    = {Infosys Science Foundation Series},
  pages     = {135--167},
  year      = {2019},
  publisher = {Springer},
  address   = {Singapore},
  doi       = {10.1007/978-981-15-0683-3_4}
}

@inproceedings{Kanigowski26,
  author    = {Kanigowski, A.},
  title     = {Ergodic and Statistical Properties of Smooth Systems},
  booktitle = {Proceedings of the International Congress of
               Mathematicians 2026},
  editor    = {Friedlander, Susan and Tschinkel, Yuri},
  volume    = {5},
  pages     = {156--167},
  year      = {2026},
  publisher = {Society for Industrial and Applied Mathematics},
  address   = {Philadelphia},
  doi       = {10.1137/25M1804315}
}

@article {Orn73,
    AUTHOR = {Ornstein, D. S.},
     TITLE = {An example of a {K}olmogorov automorphism that is not a
              {B}ernoulli shift},
   JOURNAL = {Advances in Math.},
  FJOURNAL = {Advances in Mathematics},
    VOLUME = {10},
      YEAR = {1973},
     PAGES = {49--62},
      ISSN = {0001-8708},
   MRCLASS = {28A65 (60G10)},
  MRNUMBER = {316682},
MRREVIEWER = {R.\ L.\ Adler},
       DOI = {10.1016/0001-8708(73)90097-2},
       URL = {https://doi.org/10.1016/0001-8708(73)90097-2},
}

@article {Kat80,
    AUTHOR = {Katok, A.},
     TITLE = {Smooth non-{B}ernoulli {$K$}-automorphisms},
   JOURNAL = {Invent. Math.},
  FJOURNAL = {Inventiones Mathematicae},
    VOLUME = {61},
      YEAR = {1980},
    NUMBER = {3},
     PAGES = {291--299},
      ISSN = {0020-9910,1432-1297},
   MRCLASS = {58F25 (28D10)},
  MRNUMBER = {592695},
MRREVIEWER = {Peter\ Walters},
       DOI = {10.1007/BF01390069},
       URL = {https://doi.org/10.1007/BF01390069},
}

@article {Rok67,
    AUTHOR = {Rohlin, V. A.},
     TITLE = {Lectures on the entropy theory of transformations with
              invariant measure},
   JOURNAL = {Uspehi Mat. Nauk},
  FJOURNAL = {Akademija Nauk SSSR i Moskovskoe Matemati\v ceskoe Ob\v s\v
              cestvo. Uspehi Matemati\v ceskih Nauk},
    VOLUME = {22},
      YEAR = {1967},
    NUMBER = {5(137)},
     PAGES = {3--56},
      ISSN = {0042-1316},
   MRCLASS = {28.70},
  MRNUMBER = {217258},
MRREVIEWER = {D.\ Newton},
}

@article {Gur61,
    AUTHOR = {Gurevi\v c, B. M.},
     TITLE = {The entropy of horocycle flows},
   JOURNAL = {Dokl. Akad. Nauk SSSR},
  FJOURNAL = {Doklady Akademii Nauk SSSR},
    VOLUME = {136},
      YEAR = {1961},
     PAGES = {768--770},
      ISSN = {0002-3264},
   MRCLASS = {46.90 (53.72)},
  MRNUMBER = {132410},
MRREVIEWER = {Y.\ N.\ Dowker},
}

@article {Mar78,
    AUTHOR = {Marcus, B.},
     TITLE = {The horocycle flow is mixing of all degrees},
   JOURNAL = {Invent. Math.},
  FJOURNAL = {Inventiones Mathematicae},
    VOLUME = {46},
      YEAR = {1978},
    NUMBER = {3},
     PAGES = {201--209},
      ISSN = {0020-9910,1432-1297},
   MRCLASS = {58F15 (22D40 22E40 28A65)},
  MRNUMBER = {488168},
MRREVIEWER = {Gustav\ A.\ Hedlund},
       DOI = {10.1007/BF01390274},
       URL = {https://doi.org/10.1007/BF01390274},

}

@article {Cha69,
    AUTHOR = {Chacon, R. V.},
     TITLE = {Weakly mixing transformations which are not strongly mixing},
   JOURNAL = {Proc. Amer. Math. Soc.},
  FJOURNAL = {Proceedings of the American Mathematical Society},
    VOLUME = {22},
      YEAR = {1969},
     PAGES = {559--562},
      ISSN = {0002-9939,1088-6826},
   MRCLASS = {28.70},
  MRNUMBER = {247028},
MRREVIEWER = {J.\ E.\ Marsden},
       DOI = {10.2307/2037431},
       URL = {https://doi.org/10.2307/2037431},
}

@article {Shk67,
    AUTHOR = {\v Sklover, M. D.},
     TITLE = {Classical dynamical systems on the torus with continuous
              spectrum},
   JOURNAL = {Izv. Vys\v s. U\v cebn. Zaved. Matematika},
  FJOURNAL = {Izvestija Vys\v sih U\v cebnyh Zavedeni\u i\ Matematika},
    VOLUME = {1967},
      YEAR = {1967},
    NUMBER = {10(65)},
     PAGES = {113--124},
      ISSN = {0021-3446},
   MRCLASS = {34.65},
  MRNUMBER = {226147},
MRREVIEWER = {O.\ H\'ajek},
}

@article {Hal44,
    AUTHOR = {Halmos, P. R.},
     TITLE = {In general a measure preserving transformation is mixing},
   JOURNAL = {Ann. of Math. (2)},
  FJOURNAL = {Annals of Mathematics. Second Series},
    VOLUME = {45},
      YEAR = {1944},
     PAGES = {786--792},
      ISSN = {0003-486X},
   MRCLASS = {46.0X},
  MRNUMBER = {11173},
MRREVIEWER = {Gustav\ A.\ Hedlund},
       DOI = {10.2307/1969304},
       URL = {https://doi.org/10.2307/1969304},
}

@article {Rok48,
    AUTHOR = {Rohlin, V.},
     TITLE = {A ``general'' measure-preserving transformation is not mixing},
   JOURNAL = {Doklady Akad. Nauk SSSR (N.S.)},
  FJOURNAL = {Doklady Akad. Nauk SSSR (N.S.)},
    VOLUME = {60},
      YEAR = {1948},
     PAGES = {349--351},
   MRCLASS = {27.2X},
  MRNUMBER = {24503},
MRREVIEWER = {P.\ R.\ Halmos},
}

@article {Sin72,
    AUTHOR = {Sina\u i, Ja.\ G.},
     TITLE = {Gibbs measures in ergodic theory},
   JOURNAL = {Uspehi Mat. Nauk},
  FJOURNAL = {Akademija Nauk SSSR i Moskovskoe Matemati\v ceskoe Ob\v s\v
              cestvo. Uspehi Matemati\v ceskih Nauk},
    VOLUME = {27},
      YEAR = {1972},
    NUMBER = {4(166)},
     PAGES = {21--64},
      ISSN = {0042-1316},
   MRCLASS = {28A65 (58F15)},
  MRNUMBER = {399421},
MRREVIEWER = {L.\ A.\ Bunimovich},
}

@book {Bow75,
    AUTHOR = {Bowen, R.},
     TITLE = {Equilibrium states and the ergodic theory of {A}nosov
              diffeomorphisms},
    SERIES = {Lecture Notes in Mathematics},
    VOLUME = {Vol. 470},
 PUBLISHER = {Springer-Verlag, Berlin-New York},
      YEAR = {1975},
     PAGES = {i+108},
   MRCLASS = {58F10 (28A65)},
  MRNUMBER = {442989},
MRREVIEWER = {L.\ A.\ Bunimovich},
}

@article {Rue76,
    AUTHOR = {Ruelle, D.},
     TITLE = {A measure associated with axiom-{A} attractors},
   JOURNAL = {Amer. J. Math.},
  FJOURNAL = {American Journal of Mathematics},
    VOLUME = {98},
      YEAR = {1976},
    NUMBER = {3},
     PAGES = {619--654},
      ISSN = {0002-9327,1080-6377},
   MRCLASS = {58F15},
  MRNUMBER = {415683},
MRREVIEWER = {Peter\ Walters},
       DOI = {10.2307/2373810},
       URL = {https://doi.org/10.2307/2373810},
}

@article {You98,
    AUTHOR = {Young, L.-S.},
     TITLE = {Statistical properties of dynamical systems with some
              hyperbolicity},
   JOURNAL = {Ann. of Math. (2)},
  FJOURNAL = {Annals of Mathematics. Second Series},
    VOLUME = {147},
      YEAR = {1998},
    NUMBER = {3},
     PAGES = {585--650},
      ISSN = {0003-486X,1939-8980},
   MRCLASS = {58F15 (58F11)},
  MRNUMBER = {1637655},
MRREVIEWER = {Nikolai\ Chernov},
       DOI = {10.2307/120960},
       URL = {https://doi.org/10.2307/120960},
}

@article {Liv04,
    AUTHOR = {Liverani, C.},
     TITLE = {On contact {A}nosov flows},
   JOURNAL = {Ann. of Math. (2)},
  FJOURNAL = {Annals of Mathematics. Second Series},
    VOLUME = {159},
      YEAR = {2004},
    NUMBER = {3},
     PAGES = {1275--1312},
      ISSN = {0003-486X,1939-8980},
   MRCLASS = {37D20 (37A99 37D40 37J60)},
  MRNUMBER = {2113022},
MRREVIEWER = {M.\ L.\ Blank},
       DOI = {10.4007/annals.2004.159.1275},
       URL = {https://doi.org/10.4007/annals.2004.159.1275},
}

@article {Dol00,
    AUTHOR = {Dolgopyat, D.},
     TITLE = {On dynamics of mostly contracting diffeomorphisms},
   JOURNAL = {Comm. Math. Phys.},
  FJOURNAL = {Communications in Mathematical Physics},
    VOLUME = {213},
      YEAR = {2000},
    NUMBER = {1},
     PAGES = {181--201},
      ISSN = {0010-3616,1432-0916},
   MRCLASS = {37D30 (37C40)},
  MRNUMBER = {1782146},
MRREVIEWER = {Lorenzo\ J.\ D\'iaz},
       DOI = {10.1007/s002200000238},
       URL = {https://doi.org/10.1007/s002200000238},
}

@article {Dol98,
    AUTHOR = {Dolgopyat, D.},
     TITLE = {On decay of correlations in {A}nosov flows},
   JOURNAL = {Ann. of Math. (2)},
  FJOURNAL = {Annals of Mathematics. Second Series},
    VOLUME = {147},
      YEAR = {1998},
    NUMBER = {2},
     PAGES = {357--390},
      ISSN = {0003-486X,1939-8980},
   MRCLASS = {58F11 (58F15)},
  MRNUMBER = {1626749},
MRREVIEWER = {Luis\ M.\ Barreira},
       DOI = {10.2307/121012},
       URL = {https://doi.org/10.2307/121012},
}

@article {Rat87,
    AUTHOR = {Ratner, M.},
     TITLE = {The rate of mixing for geodesic and horocycle flows},
   JOURNAL = {Ergodic Theory Dynam. Systems},
  FJOURNAL = {Ergodic Theory and Dynamical Systems},
    VOLUME = {7},
      YEAR = {1987},
    NUMBER = {2},
     PAGES = {267--288},
      ISSN = {0143-3857,1469-4417},
   MRCLASS = {58F17 (22E40)},
  MRNUMBER = {896798},
MRREVIEWER = {M.\ Rees},
       DOI = {10.1017/S0143385700004004},
       URL = {https://doi.org/10.1017/S0143385700004004},
}

@incollection {Moo87,
    AUTHOR = {Moore, C. C.},
     TITLE = {Exponential decay of correlation coefficients for geodesic
              flows},
 BOOKTITLE = {Group representations, ergodic theory, operator algebras, and
              mathematical physics ({B}erkeley, {C}alif., 1984)},
    SERIES = {Math. Sci. Res. Inst. Publ.},
    VOLUME = {6},
     PAGES = {163--181},
 PUBLISHER = {Springer, New York},
      YEAR = {1987},
      ISBN = {0-387-96471-1},
   MRCLASS = {58F17 (22E45)},
  MRNUMBER = {880376},
       DOI = {10.1007/978-1-4612-4722-7\_6},
       URL = {https://doi.org/10.1007/978-1-4612-4722-7_6},
}

@article {KS94,
    AUTHOR = {Katok, A. and Spatzier, R. J.},
     TITLE = {First cohomology of {A}nosov actions of higher rank abelian
              groups and applications to rigidity},
   JOURNAL = {Inst. Hautes \'Etudes Sci. Publ. Math.},
  FJOURNAL = {Institut des Hautes \'Etudes Scientifiques. Publications
              Math\'ematiques},
    NUMBER = {79},
      YEAR = {1994},
     PAGES = {131--156},
      ISSN = {0073-8301,1618-1913},
   MRCLASS = {58F15 (22E40)},
  MRNUMBER = {1307298},
MRREVIEWER = {Alexander\ Starkov},
       URL = {http://www.numdam.org/item?id=PMIHES_1994__79__131_0},
}

@incollection {KM96,
    AUTHOR = {Kleinbock, D. Y. and Margulis, G. A.},
     TITLE = {Bounded orbits of nonquasiunipotent flows on homogeneous
              spaces},
 BOOKTITLE = {Sina\u i's {M}oscow {S}eminar on {D}ynamical {S}ystems},
    SERIES = {Amer. Math. Soc. Transl. Ser. 2},
    VOLUME = {171},
     PAGES = {141--172},
 PUBLISHER = {Amer. Math. Soc., Providence, RI},
      YEAR = {1996},
      ISBN = {0-8218-0456-1},
   MRCLASS = {22E40 (58F15)},
  MRNUMBER = {1359098},
MRREVIEWER = {Alexander\ Starkov},
       DOI = {10.1090/trans2/171/11},
       URL = {https://doi.org/10.1090/trans2/171/11},
}

@article {Lind82,
    AUTHOR = {Lind, D. A.},
     TITLE = {Dynamical properties of quasihyperbolic toral automorphisms},
   JOURNAL = {Ergodic Theory Dynam. Systems},
  FJOURNAL = {Ergodic Theory and Dynamical Systems},
    VOLUME = {2},
      YEAR = {1982},
    NUMBER = {1},
     PAGES = {49--68},
      ISSN = {0143-3857,1469-4417},
   MRCLASS = {28D05 (58F11)},
  MRNUMBER = {684244},
MRREVIEWER = {V.\ Drobot},
       DOI = {10.1017/s0143385700009573},
       URL = {https://doi.org/10.1017/s0143385700009573},
}

@article {Kat67,
    AUTHOR = {Katok, A. B.},
     TITLE = {Spectral properties of dynamical systems with an integral
              invariant on the torus},
   JOURNAL = {Funkcional. Anal. i Prilo\v zen.},
  FJOURNAL = {Akademija Nauk SSSR. Funkcional\cprime nyi Analiz i ego
              Prilo\v zenija},
    VOLUME = {1},
      YEAR = {1967},
    NUMBER = {4},
     PAGES = {46--56},
      ISSN = {0374-1990},
   MRCLASS = {34.65},
  MRNUMBER = {237903},
MRREVIEWER = {Ya.\ G.\ Sina\u i},
}

@article{KanigBern,
      TITLE={Bernoulli property for homogeneous systems}, 
      AUTHOR={Kanigowski, A.},
      YEAR={2018},
      JOURNAL={arXiv:1812.03209},
}

\end{document}